\documentclass{article}
\usepackage{graphicx}
\usepackage{amsmath}
\usepackage{amssymb}
\usepackage{amsthm}
\usepackage[margin=1in]{geometry}
\usepackage{hyperref}
\usepackage[capitalise]{cleveref}
\crefformat{equation}{(#2#1#3)}\Crefformat{equation}{(#2#1#3)}
\crefrangeformat{equation}{(#3#1#4)--(#5#2#6)}\Crefrangeformat{equation}{(#3#1#4)--(#5#2#6)}
\crefmultiformat{equation}{(#2#1#3)}{ and~(#2#1#3)}{, (#2#1#3)}{ and~(#2#1#3)}\Crefmultiformat{equation}{(#2#1#3)}{ and~(#2#1#3)}{, (#2#1#3)}{ and~(#2#1#3)}
\usepackage{appendix}
\usepackage{booktabs,multirow}
\usepackage{tikz}
\definecolor{bilocA}{RGB}{29,158,117}
\definecolor{bilocB}{RGB}{127,119,221}
\definecolor{baseC}{RGB}{136,135,128}
\newtheorem{lemma}{Lemma}
\newtheorem{prop}{Proposition}
\newtheorem{remark}{Remark}
\newtheorem{theorem}{Theorem}
\title{Double scaling limit of Liouville CFT to Virasoro orbital measure}
\author{Yang Xiao\\ {\small Aix Marseille Universit\'e, CNRS, Institut de Math\'ematiques de Marseille, Marseille, France}}
\date{\today}

\begin{document}

\maketitle
\begin{abstract}
We study hyperbolic Virasoro orbital measures through a double scaling limit of probabilistic Liouville conformal field theory on a thin annulus. As $\gamma\to0$, the width of the annulus shrinks like $\gamma^2$, and the boundary cosmological constants are kept fixed. We prove that the Liouville correlations converge to Laplace transforms of correlations of the orbital measure. We also prove that the boundary conformal bootstrap formula converges to an explicit integral formula, whose kernel is the limit of the boundary three-point structure constant. As an application, we compute correlations of non-crossing bilocals and of two crossing bilocals. The crossing formula involves the Wilson function, which also appears in the crossing kernel of Mertens--Turiaci--Verlinde. The proof relies on continuous dual Hahn polynomials and an integral identity for Wilson functions.
\end{abstract}
\tableofcontents
\section{Introduction}\label{sec_intro}
Virasoro orbital measures are measures on circle reparametrizations.
We use the probabilistic formulation of Bauerschmidt--Losev--Wildemann \cite{bauerschmidt2024probabilistic}, which builds on the approach to Schwarzian field theory in \cite{belokurov2017exact}.
Formally, the measure is written, up to normalization, as
\begin{equation}\label{eq_intro_formal_orbital_measure}
    \exp\!\left\{
        \frac{1}{\sigma^2}\int_0^1
        \left(\{f,t\}+2\alpha^2f'(t)^2\right)\,\mathrm{d}t
    \right\}
    \frac{\displaystyle\prod_{t\in[0,1]}\frac{\mathrm{d}f(t)}{f'(t)}}{G_\alpha},
\end{equation}
where $\sigma>0$, $\alpha\in[0,\pi]\cup i\mathbb R_{>0}$, and $f$ is an orientation-preserving circle reparametrization; see \cite[Sections~2.1--2.2]{stanford2017fermionic} and \cite[Section~2]{alekseev2024bosonization}.
Here $G_\alpha=\mathrm{U}(1)$ for $\alpha^2<\pi^2$, while $G_\pi=\mathrm{PSL}(2,\mathbb R)$.
The notation
\begin{equation}\label{eq_intro_schwarzian_derivative}
    \{f,t\}:=\frac{f'''(t)}{f'(t)}
    -\frac32\left(\frac{f''(t)}{f'(t)}\right)^2
\end{equation}
denotes the Schwarzian derivative.
We call the family $\alpha^2<0$ hyperbolic.
For $\alpha=\pi$, the corresponding quotient measure is the Schwarzian field theory; see \cite[Section~1.3]{bauerschmidt2024probabilistic}.
The Schwarzian field theory arises from physics, in the Sachdev--Ye--Kitaev model \cite[Section~1]{kitaev2019statistical} and in Jackiw--Teitelboim gravity \cite[Section~3]{maldacena2016conformal}.
For further background and references, we refer to \cite[Section~1]{bauerschmidt2024probabilistic}.

In physics, exact Schwarzian correlations can be computed from Liouville conformal field theory (CFT). Mertens--Turiaci--Verlinde compute these correlations in the closed channel on an annulus with two ZZ branes \cite[Section~4.1 and eq.~(3.21)]{mertens2017solving}. At the level of the path integral, Mertens obtains the Schwarzian field theory from Liouville CFT between two ZZ branes, in a limit where the boundary circles shrink \cite[Section~2.2]{mertens2018schwarzian}. In the hyperbolic case, one ZZ brane is replaced by an FZZT brane \cite[Section~3.4]{mertens2019defects}. To our knowledge, ZZ branes do not yet have a probabilistic construction.

In this paper, we study hyperbolic Virasoro orbital measures through the double scaling limit of Liouville CFT on a thin annulus with FZZT branes on both boundaries.
Our limit is similar to that of \cite{mertens2018schwarzian}, but we keep the boundary circles and shrink the width of the annulus.
We prove convergence of the probabilistically defined correlations and of the corresponding conformal bootstrap formulas.
We thus compute orbital correlations through an open-channel bootstrap.
As an application, we derive bilocal correlation formulas. For two crossing bilocals, the formula involves the crossing kernel of \cite[Section 5.2]{mertens2017solving}. To our knowledge, this is the first rigorous formula for crossing bilocals.

Liouville CFT was introduced in the study of random two-dimensional geometries arising in string theory \cite{polyakov1981quantum}.
On a Riemann surface $\Sigma$ with boundary and metric $g$, its formal action is
\begin{equation}\label{eq_intro_liouville_action}
    S_{\mathrm L}(\phi,g)
    =\frac1{4\pi}\int_\Sigma
    \left(|d\phi|_g^2+QK_g\phi+4\pi\mu e^{\gamma\phi}\right)\mathrm{d}v_g
    +\frac1{2\pi}\int_{\partial\Sigma}
    \left(Qk_g\phi+2\pi\mu^{\mathrm b}e^{\gamma\phi/2}\right)\mathrm{d}\ell_g,
\end{equation}
where $\gamma\in(0,2)$, $Q=\gamma/2+2/\gamma$, and $\mu,\mu^{\mathrm b}$ are the bulk and boundary cosmological constants.
Here $K_g$ and $k_g$ denote the scalar and geodesic curvatures, respectively, while $\mathrm{d}v_g$ and $\mathrm{d}\ell_g$ are the area and boundary length forms.

The probabilistic construction gives a rigorous meaning to the Liouville path integral using the Gaussian free field and Gaussian multiplicative chaos~\cite{david2016liouville}.
For constructions in the closed setting and on surfaces with boundary, we refer to \cite{guillarmou2019polyakov} and \cite{wu2022boundary}, respectively.
This approach has also established exact formulas and the conformal bootstrap.
These developments include the proof of the DOZZ formula \cite{kupiainen2020integrability} and the proofs of the conformal bootstrap and Segal axioms for closed surfaces \cite{guillarmou2021segal}. For surfaces with boundary, the structure constants were computed in \cite{ang2023derivation} and the bootstrap was proved in \cite{guillarmou2026bootstrapI,guillarmou2026bootstrapII}. These results provide the probabilistic and bootstrap descriptions used in our analysis.

We work on the flat annulus $\mathbb A_\delta=(\mathbb R/\mathbb Z)\times[0,\pi\delta]$, with boundary components $\mathbb T_t=(\mathbb R/\mathbb Z)\times\{t\}$ for $t\in\{0,\pi\delta\}$.
Both curvature terms in \cref{eq_intro_liouville_action} vanish.
Let $X_\delta$ be the Neumann Gaussian free field with zero average, as defined in \cref{sec_app_GFF}.
Write $M_\gamma$ and $L_\gamma$ for the bulk and boundary Gaussian multiplicative chaos measures defined in \cref{eq_defn_GMC}.
Put a piecewise constant function $\mu^{\mathrm b}\geq0$ on $\mathbb T_0$ and a constant $\mu^{\mathrm b'}\geq0$ on $\mathbb T_{\pi\delta}$. For $\mu>0$, the probabilistic Liouville path integral, as in \cite[eq.~(3.2)]{guillarmou2026bootstrapII}, is
\begin{equation}\label{eq_defn_LCFT_Adelta}
\begin{aligned}
    \langle F\rangle^{\mathrm{LCFT}}_{\mathbb A_\delta}
    :=C_\delta\int_{\mathbb R}\mathbb E\Big[&F(c+X_\delta)\exp\Big\{
    -\mu M_\gamma(c+X_\delta,\mathbb A_\delta)\\
    &-\int_{\mathbb T_0}\mu^{\mathrm b}\,\mathrm dL_\gamma(c+X_\delta,\cdot)
    -\mu^{\mathrm b'}L_\gamma(c+X_\delta,\mathbb T_{\pi\delta})
    \Big\}\Big]\,\mathrm{d}c,
\end{aligned}
\end{equation}
where $c\in\mathbb R$ is the zero mode and
\begin{equation}\label{eq_intro_LCFT_normalization}
    C_\delta=
    \left(\frac{\pi\delta}{\det'(\Delta_{\mathbb A_\delta,\mathrm N})}\right)^{1/2}.
\end{equation}
Here $\det'(\Delta_{\mathbb A_\delta,\mathrm N})$ is the zeta-regularized determinant of the Neumann Laplacian with the zero eigenvalue omitted.

We identify $\mathbb T_0$ with $\mathbb R/\mathbb Z$ through $\tau\mapsto\tau+i0$. For finitely many distinct points $\tau_j\in\mathbb T_0$ and charges $\beta_j\in\mathbb R$, we set
\begin{equation}\label{eq_intro_defn_vertex}
    \Big\langle F\prod_{j} V_{\beta_j}(\tau_j)\Big\rangle^{\mathrm{LCFT}}_{\mathbb A_\delta}
    :=\lim_{\epsilon\downarrow0}\Big\langle F\prod_{j} \epsilon^{\frac{\beta_j^2}{4}}e^{\frac{\beta_j}{2}(c+X_{\delta,\epsilon}(\tau_j))}\Big\rangle^{\mathrm{LCFT}}_{\mathbb A_\delta},
\end{equation}
where $X_{\delta,\epsilon}(\tau_j)$ is the average of $X_\delta$ over the half-circle of radius $\epsilon$ about $\tau_j$, as in \cref{eq_circle_average}.
This definition agrees with \cite[eq.~(3.3)]{guillarmou2026bootstrapII}.
For $F=1$, the limit exists under the Seiberg bounds for the annulus \cite[eqs.~(3.4)--(3.5)]{guillarmou2026bootstrapII}, namely $\sum_j\beta_j>0$ and $\beta_j<Q$ for all $j$.

For the orbital measure, let $B$ be a standard Brownian bridge on $[0,1]$ and set
\begin{equation}\label{eq_intro_Brownian_reparametrization}
    f(t)=\frac{\int_0^t e^{\sigma B(r)}\,\mathrm{d}r}
    {\int_0^1 e^{\sigma B(r)}\,\mathrm{d}r}.
\end{equation}
For $\ell>0$, we define the unnormalized hyperbolic Virasoro orbital measure with parameter $\alpha=i\ell/2$ by
\begin{equation}\label{eq_defn_orbital_measure}
    \langle F\rangle_{i\ell/2}^{\mathrm{VO}}
    :=\mathbb E\left[
    F(f')\exp\left\{-\frac{\ell^2}{2\sigma^2}
    \int_0^1f'(t)^2\,\mathrm{d}t\right\}
    \right].
\end{equation}

{
Fix $\sigma>0$. We let $\gamma\downarrow0$ with
\[
  \delta=\frac{\gamma^2}{2\sigma^2},\qquad \mu=\frac1{\pi\gamma^2}.
\]

\begin{figure}[ht]
\centering
\begin{tikzpicture}[color=black,font=\small,line cap=round]
  \fill[black!14] (0,0) rectangle (4.8,1);
  \draw[->,>=stealth] (-.22,0) -- (5.35,0) node[right] {$\tau$};
  \draw[->,>=stealth] (0,-.17) -- (0,1.52);
  \draw (0,1) -- (4.8,1) -- (4.8,0);
  \foreach \x in {0,4.8}{
    \begin{scope}[shift={(\x,.5)}]
      \draw[semithick] (-.105,-.095) -- (.035,.095);
      \draw[semithick] (-.035,-.095) -- (.105,.095);
    \end{scope}
  }
  \draw (-.06,1) -- (0,1) node[left=3pt] {$\pi\delta$};
  \node[below left] at (0,0) {$0$};
  \draw (4.8,0) -- (4.8,-.06) node[below] {$1$};
  \foreach \x/\lab in {.6/\tau_1,1.8/\tau_2,3.0/\tau_3,4.2/\tau_4}{
    \fill (\x,0) circle[radius=1.5pt] node[below=2pt] {$\lab$};
  }
  \begin{scope}[shift={(8.4,.52)}]
  \draw (0,0) circle[radius=1.65cm];
  \coordinate (s1) at (135:1.65);
  \coordinate (s2) at (45:1.65);
  \coordinate (t1) at (-45:1.65);
  \coordinate (t2) at (-135:1.65);
  \draw[bilocA!75!black,thick] (s1) -- (t1);
  \node[bilocA!75!black] at (-0.92,0.29) {$\eta_1$};
  \draw[bilocB!80!black,thick,dashed] (s2) -- (t2);
  \node[bilocB!80!black] at (0.92,0.29) {$\eta_2$};
  \foreach \p/\a/\lab in {s1/135/s_1,s2/45/s_2,t1/-45/t_1,t2/-135/t_2}{
    \fill (\p) circle[radius=1.4pt];
    \node at (\a:1.94) {$\lab$};
  }
  \foreach \a/\j in {180/0,90/1,0/2,-90/3}
    \node at (\a:1.95) {$k_{\j}$};
  \end{scope}
\end{tikzpicture}

\caption{Left: the annulus $\mathbb A_\delta$ with insertions $\tau_1,\ldots,\tau_4$ on $\mathbb T_0$. Right: the limiting circle, with $(s_1,s_2,t_1,t_2)=(\tau_1,\ldots,\tau_4)$; $k_j$ is the momentum on each arc.}\label{fig_intro}
\end{figure}
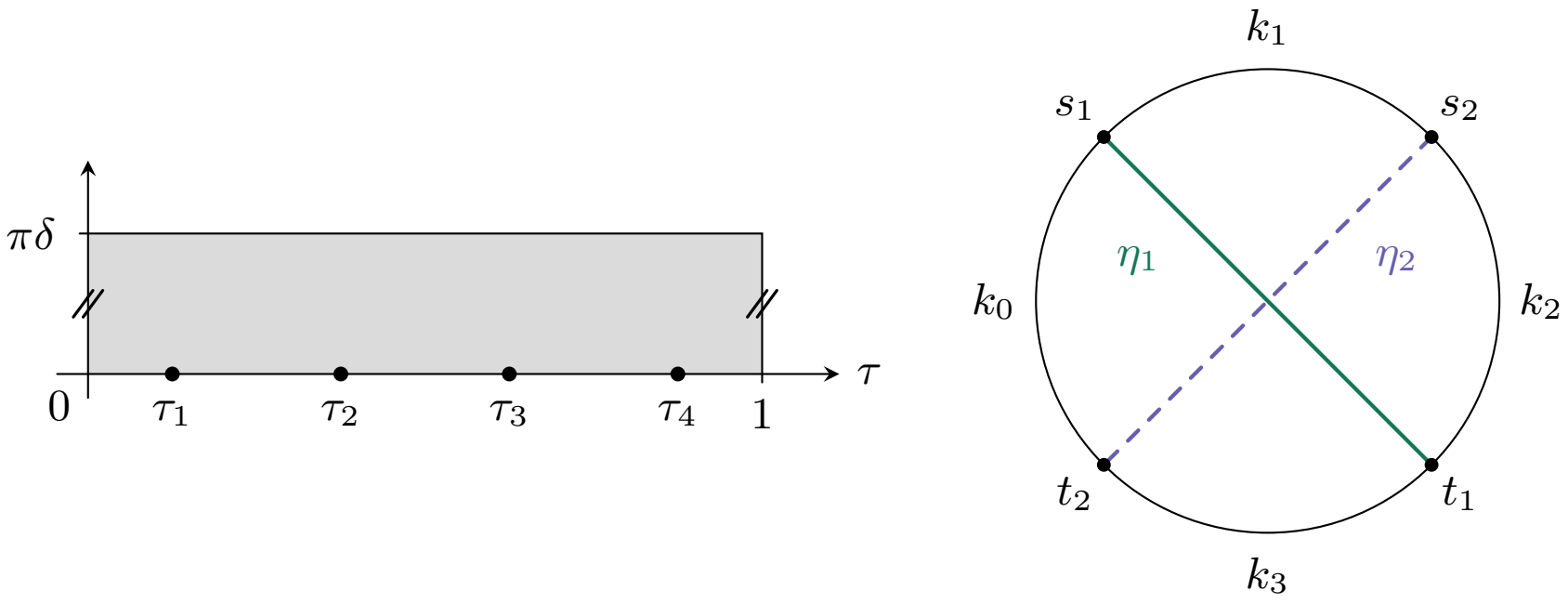
\begin{theorem}[Convergence of the Liouville path integral]\label{thm_intro_path}
Let $\tau_j\in\mathbb T_0$ be finitely many distinct points and $\eta_j\in\mathbb R$ with $\sum_j\eta_j>0$. Set $\beta_j:=\gamma\eta_j$.
Assume that $\mu^{\mathrm b}>0$ is constant.
Let $F$ be a bounded measurable function on the finite Borel measures on $\mathbb R/\mathbb Z$.
Assume that $F$ is continuous for the weak topology at every measure without atoms.
Then the left-hand side below is well defined for $\gamma$ small enough, and
\begin{equation}{\label{eq_correspondence}}
\begin{aligned}
 &\lim_{\gamma\downarrow0}{e^{-1/(24\delta)}}
 \left\langle F\big(L_\gamma(c+X_\delta,\cdot)|_{\mathbb T_0}\big)
 \prod_j V_{\beta_j}(\tau_j)\right\rangle^{\mathrm{LCFT}}_{\mathbb A_\delta}\\
 &\qquad=\frac{\sqrt{2\pi}}{\sigma}\int_0^\infty \ell^{\sum_j\eta_j}e^{-(\mu^{\mathrm b}+\mu^{\mathrm b'})\ell}
 \left\langle F\big(\ell f'(\tau)\,\mathrm d\tau\big)\prod_j f'(\tau_j)^{\eta_j}\right\rangle^{\mathrm{VO}}_{i\ell/2}
 \frac{\mathrm d\ell}{\ell},
\end{aligned}
\end{equation}
where $L_\gamma(c+X_\delta,\cdot)|_{\mathbb T_0}$ is the boundary measure \cref{eq_defn_GMC} restricted to $\mathbb T_0$, and $f$ is given by \cref{eq_intro_Brownian_reparametrization}. The right-hand side converges absolutely.
\end{theorem}

{Averaging $\gamma X_\delta/2$ across the width of the annulus and subtracting the value of this average at $\tau=0$ gives exactly $\sigma B$,} where $B$ is the Brownian bridge in \cref{eq_intro_Brownian_reparametrization}. \Cref{lem_main} controls the contribution of the remaining modes to the multiplicative chaos as $\gamma\downarrow0$.
The proof is given in \cref{sec_bg_GFF_GMC}.
\cref{thm_intro_path} is a semiclassical limit of Liouville CFT in which the annulus also degenerates. On a fixed surface, the semiclassical limit $\gamma\to0$ was studied for closed surfaces in \cite{lacoin2022semiclassical} and for surfaces with boundary in \cite{cercle2025semiclassical}.

\begin{theorem}[Convergence of the boundary conformal bootstrap formula]\label{thm_intro_bootstrap}
Fix $N^{\mathrm b}\geq2$ points $0\leq\tau_1<\cdots<\tau_{N^{\mathrm b}}<1$ on $\mathbb T_0$ and weights $\eta_j>0$.
Let $\mu^{\mathrm b'}>0$ be constant on $\mathbb T_{\pi\delta}$, and let $\mu^{\mathrm b}$ equal a constant $\mu^{\mathrm b}_j>0$ on $(\tau_j,\tau_{j+1})$.
Here $\tau_{N^{\mathrm b}+1}:=\tau_1+1$, and the other indices are cyclic: $\mu^{\mathrm b}_0:=\mu^{\mathrm b}_{N^{\mathrm b}}$ and $k_0:=k_{N^{\mathrm b}}$.
Set
\begin{equation*}
\Delta\tau_j:=\tau_{j+1}-\tau_j,\quad u_j^-:=\mu^{\mathrm b'}+\mu^{\mathrm b}_{j-1},\quad u_j^+:=\mu^{\mathrm b'}+\mu^{\mathrm b}_j,\quad \nu(\mathrm dk):=2k\sinh(2\pi k)\,\mathrm dk.
\end{equation*}
Then
\begin{equation}{\label{eq_conv_corr2integral}}
\begin{aligned}
 \lim_{\gamma\downarrow0}e^{-1/(24\delta)}
 \Big\langle\prod_{j=1}^{N^{\mathrm b}}V_{\gamma\eta_j}(\tau_j)\Big\rangle^{\mathrm{LCFT}}_{\mathbb A_\delta}
 =\frac{2\pi(\sigma^2/2)^{\sum_j\eta_j}}{(2\pi^2)^{N^{\mathrm b}}}
 \int_{\mathbb R_+^{N^{\mathrm b}}}\prod_{j=1}^{N^{\mathrm b}}\!
 \left[e^{-\sigma^2\Delta\tau_j k_j^2/2}
 \mathcal V^{(\eta_j)}_{u_j^-,u_j^+}(k_{j-1},k_j)
 \,\nu(\mathrm dk_j)\right],
\end{aligned}
\end{equation}
where $\mathcal V$ is the limiting boundary three-point kernel, given for $\eta>0$, $u,v\geq0$ and $0<d<\min(\eta,\frac12)$ by
\begin{equation}\label{eq_defn_V}
  \mathcal V^{(\eta)}_{u,v}(k,k'):=\frac{|\Gamma(u+\frac12+ik)|}{|\Gamma(v+\frac12+ik')|}\int_{d+i\mathbb R}\frac{\Gamma(w\pm ik')\Gamma(\eta-w\pm ik)\Gamma(\frac12+v-w)}{\Gamma(\frac12+\eta+u-w)}\,\frac{\mathrm{d} w}{2\pi i}.
\end{equation}
\end{theorem}

Formally, the right-hand side of \cref{eq_conv_corr2integral} is proportional to the trace of the product of the operators $e^{-\Delta\tau_j H_{u_j^+}}$ and $e^{\eta_j x}$, where
\begin{equation}\label{eq_intro_Morse}
 H_u=-\frac{\sigma^2}{2}\frac{\mathrm d^2}{\mathrm dx^2}
       +\frac{e^{2x}}{2\sigma^2}+u e^x
\end{equation}
is the Morse Hamiltonian.
Morse matrix elements appear in the minisuperspace limit of the boundary three-point function \cite[eqs.~(30), (37)--(41)]{apresyan2017minisuperspace}.
{We prove \cref{thm_intro_bootstrap} by taking} the limit of the bootstrap formula.

Bilocals are the standard observables of the Schwarzian field theory. Their correlations are computed in physics in \cite[Sections~4 and~5]{mertens2017solving} and studied rigorously in \cite[Theorem~1]{losev2024correlation}. For motivation, we refer to \cite[Section~1.1]{mertens2017solving} and \cite[Section~1.1]{losev2024correlation}.

For $\alpha\in\mathbb C$ and $0\leq s<t\leq1$, we define the bilocal by the following formula wherever the denominator is nonzero, with the value at $\alpha=0$ understood by continuity,
\begin{equation}\label{eq_defn_bilocal}
 \mathcal O_{\alpha}(f;s,t):=\frac{\alpha\sqrt{f'(s)f'(t)}}{\sin(\alpha(f(t)-f(s)))}.
\end{equation}
For $\alpha\in(0,\pi]$, this is the regularized observable of \cite[eq.~(37)]{losev2024correlation}. For $\alpha=i\ell/2$ with $\ell>0$, this is the hyperbolic bilocal
\[
 \mathcal O_{i\ell/2}(f;s,t)=
 \frac{\ell\sqrt{f'(s)f'(t)}}{2\sinh(\frac\ell2(f(t)-f(s)))}.
\]
For $\eta>0$, the binomial expansion gives
\[
 \mathcal O_{i\ell/2}(f;s,t)^{2\eta}=\ell^{2\eta}(f'(s)f'(t))^{\eta}\sum_{n\geq0}\frac{(2\eta)_n}{n!}e^{-(\eta+n)\ell\int_s^t\mathrm df},
\]
where $(a)_n:=\Gamma(a+n)/\Gamma(a)$.
By \cref{thm_intro_path}, the prefactor $\ell^{2\eta}(f'(s)f'(t))^\eta$ corresponds to the insertions $V_{\gamma\eta}(s)V_{\gamma\eta}(t)$ on the Liouville side. After taking the orbital expectation and integrating in $\ell$, each term becomes the left-hand side of \cref{eq_correspondence}, with $\mu^{\mathrm b}$ raised by $\eta+n$ on $(s,t)$. We can therefore apply \cref{thm_intro_bootstrap} term by term.

We now state the result for two crossing bilocals, whose endpoints alternate on the circle; see \cref{fig_intro} (right).
\begin{theorem}[Two crossing bilocals]\label{thm_intro_crossing}
Fix $\ell>0$, $\eta_1,\eta_2>0$ and $0<s_1<s_2<t_1<t_2<1$ on $\mathbb R/\mathbb Z$.
For $k_0,\ldots,k_3\geq0$, let $k(\tau)$ equal $k_1,k_2,k_3$ on $(s_1,s_2),(s_2,t_1),(t_1,t_2)$, respectively, and $k_0$ on the complementary arc.
Let $\nu$ be as in \cref{thm_intro_bootstrap}.
Then
\begin{equation*}
\begin{aligned}
 &\left\langle\prod_{j=1}^2\mathcal O_{i\ell/2}(f;s_j,t_j)^{2\eta_j}\right\rangle^{\mathrm{VO}}_{i\ell/2}
 =\frac{\sigma}{\sqrt{2\pi}}\frac{\ell}{\sinh(\ell/2)}
 \frac{(\sigma^2/2)^{2\eta_1+2\eta_2}}{(2\pi^2)^3\Gamma(2\eta_1)\Gamma(2\eta_2)}\\
 &\quad\times\int_{\mathbb R_+^4}\cos(k_0\ell)e^{-\frac{\sigma^2}{2}\int_0^1 k(\tau)^2\,\mathrm d\tau}
 \Gamma(\eta_1\pm ik_0\pm ik_1)\Gamma(\eta_1\pm ik_2\pm ik_3)
 \Gamma(\eta_2\pm ik_1\pm ik_2)\\
 &\quad\times\Gamma(\eta_2\pm ik_3\pm ik_0)\,\mathbb W(k_1,k_3;\eta_1+ik_2,\eta_2+ik_0,\eta_2-ik_0,\eta_1-ik_2)
 \,\mathrm dk_0\prod_{j=1}^3\nu(\mathrm dk_j),
\end{aligned}
\end{equation*}
where $\Gamma(a\pm ib\pm ic)$ denotes the product over all four choices of signs and $\mathbb W$ is the Wilson function defined in \cref{eq_defn_Wilson_func}.
\end{theorem}

{To prove \cref{thm_intro_crossing}, we first add an auxiliary insertion $V_{\gamma\eta_0}(0)$ with $\eta_0>0$. Then \cref{thm_intro_path,thm_intro_bootstrap} express the Laplace transform in $\ell$ of the correlation with this extra insertion as a series involving continuous dual Hahn polynomials.} The crossing identity in \cref{prop_C=Cx_F} exchanges the middle vertices, which allows us to sum this series. We derive this identity from \cite[Theorem~7.8]{groenevelt2006wilson}. We then invert the Laplace transform and let $\eta_0\downarrow0$. For non-crossing bilocals, the series can be summed directly, without the crossing identity. This gives the correlation of any number of non-crossing bilocals that do not cover the whole circle, in \cref{prop_noncrossing}.

{The} crossing kernel is identified with a $6j$-symbol given by a Wilson function in \cite[eqs.~(1.31) and (5.13)]{mertens2017solving}. For Schwarzian field theory, \cite[Theorem~1]{losev2024correlation} gives the non-crossing correlations, and a $6j$-symbol is expected for each crossing \cite[Remark~10]{losev2024correlation}. \Cref{thm_intro_crossing} gives such a formula for two crossing bilocals in the hyperbolic case.

The same method should apply to more than two crossing bilocals, by using the crossing identity in \cref{prop_C=Cx_F} repeatedly. The Schwarzian correlations are obtained as a renormalized limit $\alpha\uparrow\pi$ of correlations for orbital measures \cite[Section~3]{losev2024correlation}. It would be interesting to extend \cref{thm_intro_crossing} to $0<\alpha^2<\pi^2$ and to take this limit. This might give the Schwarzian correlation of two crossing bilocals.

Based on \cref{thm_intro_path,thm_intro_bootstrap}, it would be interesting to study the degenerate weights $\eta\in-\frac12\mathbb N$ considered in \cite{mertens2021degenerate}.
One can also study the thin-annulus limit with heavy boundary insertions, whose charges are of order $1/\gamma$. For a related semiclassical limit of probabilistic conformal blocks on the one-punctured torus, see \cite{desiraju2024proof}.
We would also like to investigate analogous limits in boundary Toda CFT, which has a probabilistic construction \cite{cercle2024boundary}. This may require a finer understanding of the underlying $\mathrm{SL}(N)$ structure.

Our results may also be related to the geometry of Schwarzian bilocals \cite[Section~4]{vargas2025epstein}, to the SLE loop measure and its welding homeomorphism \cite{baverez2024cft,baverez2025welding}, and to probabilistic moduli spaces \cite{goncharov2026mellin}.
}
\paragraph{Acknowledgement.} We would like to thank G. Baverez and R. Rhodes for introducing the problem, and H. Desiraju, Yulai Huang, N. Huguenin, R. Rhodes, and B. Wu for important discussions. We thank T. Mertens for helpful comments on a first version of this paper. This project has received funding from the European Union's Horizon 2020 research and innovation programme under the Marie Sk\l odowska-Curie grant agreement No 101126554, as well as the support of ANR-21-CE40-0003. This work was funded by a Simons Foundation International grant administered by the Simons Foundation [SFI-MPS-PP-00012621-04, R.R.].
\paragraph{AI disclosure.} AI assisted with the writing throughout the paper. The author supplied the main idea for \cref{sec_bg_GFF_GMC} and some of the ideas for \cref{sec_app_GFF}. AI helped polish the proofs. The author developed the bilocal expansion in discussion with ChatGPT. Claude, with some assistance from ChatGPT, developed much of the proof strategy for the convergence of the bootstrap formula and for the bilocal formulas. The author contributed suggestions, organized the arguments and verified the proofs. ChatGPT identified two key ingredients, the continuous dual Hahn polynomials and \cite[Theorem~7.8]{groenevelt2006wilson}. The author proposed the idea in \cref{remark_liouville_fusion2crossing} concerning the limit of the Liouville fusion kernel. The author considers the AI contributions comparable in scope to those of a coauthor and takes full responsibility for the paper.
{
\section{Convergence of the path integral}\label{sec_bg_GFF_GMC}
\subsection{Convergence of GMC}
{Fix $\delta>0$, which sets the width of the annulus} $\mathbb A_{\delta}:=(\mathbb R/\mathbb Z)\times[0,\pi\delta]$. We write its points as $z=\tau+is$, and let $\mathbb T_t:=(\mathbb R/\mathbb Z)\times\{t\}$, so that $\partial\mathbb A_{\delta}=\mathbb T_0\cup\mathbb T_{\pi\delta}$. {Let $X_\delta$ be the Neumann GFF on $\mathbb A_\delta$ with the metric $|\mathrm dz|^2$, given by its eigenfunction expansion in \cref{sec_app_GFF}. We split $X_\delta=\sqrt{\frac2\delta}X^{(0)}+X^{>0}_\delta$ into the modes that are constant in $s$ and the others. By \cref{lem_GFF_cov}, $X^{(0)}$ and $X^{>0}_\delta$ are independent centered Gaussian fields}{, and}
\begin{equation}\label{eq_cov_centerBB}
   \mathbb E[X^{(0)}(\tau)X^{(0)}(\tau')]=\frac{1}{12}-\frac{|\tau-\tau'|}{2}+\frac{(\tau-\tau')^2}{2}{,\ \ \ \tau,\tau'\in[0,1]}.
\end{equation}
{We denote by ${K_\delta}(z,z'):=\mathbb E[X^{>0}_\delta(z)X^{>0}_\delta(z')]$ the covariance of $X^{>0}_\delta$. The estimates on ${K_\delta}$ that we use are in \cref{lem_Neumann_estimate}.} Define $B(\tau):=X^{(0)}(\tau)-X^{(0)}(0)$. Then
\begin{equation*}
    \mathbb E[B(\tau)B(\tau')]=\min(\tau,\tau')-\tau\tau',\ \ \ \tau,\tau'\in[0,1],
\end{equation*}
which is the covariance of a standard Brownian bridge on $[0,1]$. Thus $\sigma B$ is a Brownian bridge with variance $\sigma^2$.

Next, we define and study GMC. {Let $\phi$ be a random distribution on $\mathbb A_\delta$. For $\epsilon>0$, we average over the part of the circle of radius $\epsilon$ about $z$ that lies in $\mathbb A_\delta$, so that}
\begin{equation}\label{eq_circle_average}
    \phi_\epsilon(z):=
    \left(\int_{\{\theta\in[0,2\pi):\,z+\epsilon e^{i\theta}\in\mathbb A_\delta\}}
    \mathrm d\theta\right)^{-1}
    \int_{\{\theta\in[0,2\pi):\,z+\epsilon e^{i\theta}\in\mathbb A_\delta\}}
    \phi(z+\epsilon e^{i\theta})\,\mathrm d\theta.
\end{equation}
Let $\gamma>0$. Then the bulk and boundary GMC are defined as
\begin{equation}\label{eq_defn_GMC}
    M_\gamma(\phi,|\mathrm dz|^2):=\lim_{\epsilon\to0}\epsilon^{\frac{\gamma^2}{2}}e^{\gamma \phi_\epsilon(z)}\,|\mathrm dz|^2,\qquad {L_\gamma(\phi,|\mathrm dz|):=\lim_{\epsilon\to0}\epsilon^{\frac{\gamma^2}{4}}e^{\frac\gamma2 \phi_\epsilon(z)}\,|\mathrm dz|},
\end{equation}
{whenever the limits exist in probability for the weak topology.} {Here $M_\gamma$ is a measure on the interior of $\mathbb A_\delta$, and $L_\gamma$ is a measure on $\partial\mathbb A_\delta$.} {For $\phi=X_\delta$, the limits exist for $0<\gamma<2$; see \cite{rhodes2014gaussian} for a review of GMC.} {These measures also agree with the ones in \cite[eq.~(2.7)]{guillarmou2026bootstrapII} with the metric $|\mathrm dz|^2$.}

{Fix $\sigma>0$ and set $\delta=\frac{\gamma^2}{2\sigma^2}$. The decomposition of $X_\delta$ gives}
\begin{equation}\label{eq_emergence_BB}
    \frac\gamma2 X_\delta-\sigma X^{(0)}(0)=\sigma B+\frac\gamma2 X^{>0}_\delta.
\end{equation}
{The average in $s$ of the left-hand side is exactly $\sigma B$, since every mode of $X^{>0}_\delta$ has zero average in $s$.}
{Intuitively, as $\gamma\to0$, the field $\frac\gamma2X_\delta-\sigma X^{(0)}(0)$ on $\mathbb T_0$ ``converges'' to $\sigma B$. \Cref{lem_main} below makes this precise for GMC.}

}

\begin{lemma}\label{lem_main}
Fix $\sigma>0$ and let $\delta=\gamma^2/(2\sigma^2)$. {For finitely many distinct points $\tau_j\in\mathbb R/\mathbb Z$ with weights $\eta_j\in\mathbb R$}, define
\[
\begin{aligned}
 \overline{L^\ast_\gamma}(\mathrm d\tau)
 &:=\frac1{\pi\delta}\int_0^{\pi\delta}
 e^{\frac{\gamma^2}{2}\sum_j\eta_j K_\delta(\tau_j,\tau+is)}
 M_\gamma(X_\delta^{>0},\mathrm d\tau\,\mathrm ds),\\
 L_{\gamma,t}^\ast(\mathrm d\tau)
 &:=e^{\frac{\gamma^2}{4}\sum_j\eta_j K_\delta(\tau_j,\tau+it)}
 {L_\gamma\!\left(X_\delta^{>0}\big|_{\mathbb T_t},\mathrm d\tau\right)},\qquad t\in\{0,\pi\delta\}.
\end{aligned}
\]
\begin{enumerate}
\item Write ${(\rho_1,\rho_2,\rho_3)}=(\overline{L^\ast_\gamma},L_{\gamma,0}^\ast,L_{\gamma,\pi\delta}^\ast)$. {For ${m}=1,2,3$},
\[
 \sup_{\|h\|_\infty\le1}\mathbb E\left|\int h\,\mathrm d{\rho_m}-
 \int_0^1 h(\tau)\,\mathrm d\tau\right|^2\longrightarrow0
 \qquad(\gamma\to0),
\]
where $h$ ranges over deterministic measurable functions on $\mathbb R/\mathbb Z$.
\item {There exists $0<\gamma_0<2$ such that for every interval $I$ of positive length and every $p>0$,
\[
 \sup_{0<\gamma<\gamma_0}\mathbb E\!\left(L_{\gamma,0}^\ast(I)^{-p}\right)<\infty .
\]}
\end{enumerate}
\end{lemma}
\begin{proof}
{Fix ${m}$} and write $\mathbb E{(}{\rho_m}(\mathrm d\tau){)}={q_{\gamma,m}}(\tau)\,\mathrm d\tau$. For the covariance of $X_\delta^{>0}$, set
\[
 W(z):=\begin{cases}
 \displaystyle\lim_{z'\to z}\bigl(K_\delta(z,z')+\log|z-z'|\bigr),
       &0<\operatorname{Im}z<\pi\delta,\\[4pt]
 \displaystyle\lim_{z'\to z}\bigl(K_\delta(z,z')+2\log|z-z'|\bigr),
       &\text{otherwise}.
 \end{cases}
\]
{Taking $z'\to z$ in \cref{lem_Neumann_estimate}, item 1, gives
\begin{equation}\label{eq_gmc_W_estimate}
\begin{aligned}
 W(\tau+i\pi\delta u)&=\log\delta-\log(u\wedge(1-u))+O(1), &&0<u<1,\\
 W(\tau+it)&=2\log\delta+O(1), &&t\in\{0,\pi\delta\}.
\end{aligned}
\end{equation}
 The three densities are
\[
 {q_{\gamma,m}}(\tau)=
 \begin{cases}
 \displaystyle\int_0^1\exp\!\left(\frac{\gamma^2}{2}\bigl(\sum_j\eta_j K_\delta(\tau_j,\tau+i\pi\delta u)+W(\tau+i\pi\delta u)\bigr)\right)\mathrm du,& {m}=1,\\[4pt]
 \exp\!\left(\frac{\gamma^2}{4}\sum_j\eta_j K_\delta(\tau_j,\tau)+\frac{\gamma^2}{8}W(\tau)\right),&{m}=2,\\[3pt]
 \exp\!\left(\frac{\gamma^2}{4}\sum_j\eta_j K_\delta(\tau_j,\tau+i\pi\delta)+\frac{\gamma^2}{8}W(\tau+i\pi\delta)\right),&{m}=3 .
 \end{cases}
\]
For real $x$, the distance $d$ of \cref{lem_Neumann_estimate} is $d(x)=\min_{n\in\mathbb Z}|x-n|$. Since $d(x+iy)\ge d(x)$, item 1 gives, for $\tau\ne\tau'$ on the circle,
\begin{equation}\label{eq_gmc_K_estimate}
 -C\le K_\delta(\tau+is,\tau'+is')\le C+2\log\frac1{d(\tau-\tau')}.
\end{equation}
By \cref{eq_gmc_W_estimate}, \cref{eq_gmc_K_estimate} and $\gamma^2|\log\delta|=O(\gamma)$, we obtain, for $\tau\notin\{\tau_j\}_j$,
\begin{equation}\label{eq_gmc_logq}
 |\log {q_{\gamma,m}}(\tau)|\le C\gamma+C\gamma^2\sum_j|\eta_j|\log\frac1{d(\tau-\tau_j)} .
\end{equation}
The right-hand side increases with $\gamma$ and tends to zero as $\gamma\downarrow0$. Fix $\gamma_0\in(0,2)$ such that the exponential of the right-hand side at $\gamma=\gamma_0$ is square integrable. Thus ${q_{\gamma,m}}\to1$ in $L^1$ and $\|{q_{\gamma,m}}\|_2$ is bounded.}

{For $\|h\|_\infty\le1$, computing the covariance of GFF gives
\[
 \operatorname{Var}\!\left(\int h\,\mathrm d{\rho_m}\right)
 \le \int_0^1\!\!\int_0^1 {q_{\gamma,m}}(\tau){q_{\gamma,m}}(\tau')
 \sup_{s,s'\in[0,\pi\delta]}
 \left|e^{\gamma^2K_\delta(\tau+is,\tau'+is')}-1\right|
 \,\mathrm d\tau\,\mathrm d\tau'.
\]
By \cref{eq_gmc_K_estimate}, setting $x=\tau'-\tau$ on $\mathbb R/\mathbb Z$ and applying Cauchy--Schwarz, we obtain
\[
 \operatorname{Var}\!\left(\int h\,\mathrm d{\rho_m}\right)
 \le \|{q_{\gamma,m}}\|_2^2\int_0^1\left(e^{C\gamma^2}d(x)^{-2\gamma^2}-1\right)\,\mathrm dx .
\]
The right-hand side tends to zero by dominated convergence. Together with $\|{q_{\gamma,m}}-1\|_1\to0$, this proves item 1.}

{For item 2, choose a closed interval $J\subset I$ of positive length away from the insertions. By \cref{eq_gmc_logq}, there exists $c_J>0$ such that ${q_{\gamma,2}}\ge c_J$ on $J$ for every $0<\gamma<\gamma_0$. Hence
\[
 L_{\gamma,0}^\ast(I)\ge c_J\int_J {q_{\gamma,2}}(\tau)^{-1}\,L_{\gamma,0}^\ast(\mathrm d\tau).
\]
Now we want to apply Kahane's inequality to ${q_{\gamma,2}^{-1}}L_{\gamma,0}^\ast$ on $J$. The field covariance is $(\gamma^2/4)K_\delta=(\sigma^2/2)\delta K_\delta$, increasing in $\delta$ by \cref{lem_Neumann_estimate}, item 2. Thus for $0<\gamma<\gamma_0$,
\[
 \mathbb E\!\left(L_{\gamma,0}^\ast(I)^{-p}\right)
 \le c_J^{-p}\mathbb E\!\left(\left(\int_J {q_{\gamma_0,2}}(\tau)^{-1}\,L_{\gamma_0,0}^\ast(\mathrm d\tau)\right)^{-p}\right)
 <\infty
\]
by \cite[Theorems~2.1 and~2.12]{rhodes2014gaussian}. This proves item 2.}
\end{proof}

{\subsection{Convergence of Liouville correlation functions}}
{Recall the orbital measure \cref{eq_defn_orbital_measure} and the Liouville path integral \cref{eq_defn_LCFT_Adelta} from \cref{sec_intro}. {By \cite[eq.~(5.15)]{remy2018liouville} and \cite[eq.~23.18.5]{DLMF}, we have}
\begin{equation}\label{eq_defn_det}
    C_\delta=(\pi\delta)^{\frac12}e^{\frac{1}{24\delta}}\prod_{n\geq1}\left(1-e^{-\frac n\delta}\right)^{-1}.
\end{equation}}
{Throughout this subsection, we fix the data of \cref{thm_intro_path}. Namely, the $\tau_j\in\mathbb T_0$ are finitely many distinct points, the $\eta_j\in\mathbb R$ satisfy $\sum_j\eta_j>0$, and $\beta_j=\gamma\eta_j$. The boundary cosmological constant $\mu^{\mathrm b}>0$ is constant on $\mathbb T_0$, and $\mu^{\mathrm b'}\geq0$. The functional $F$ is bounded and measurable on the finite Borel measures on $\mathbb R/\mathbb Z$, and continuous for the weak topology at every measure without atoms. As in \cref{sec_intro}, $\delta=\gamma^2/(2\sigma^2)$ and $\mu=1/(\pi\gamma^2)$, and $\gamma$ is small enough. Recall the splitting $X_\delta=\sqrt{2/\delta}\,X^{(0)}+X^{>0}_\delta$ of \cref{eq_defn_X0_X>} into independent fields, and the standard Brownian bridge $B=X^{(0)}-X^{(0)}(0)$. For these $\tau_j$ and $\eta_j$, let $\overline{L^\ast_\gamma}$ and $L^\ast_{\gamma,t}$ be the measures of \cref{lem_main}, that is,
\begin{equation*}
\overline{L^\ast_\gamma}(\mathrm d\tau)
 =\frac1{\pi\delta}\int_0^{\pi\delta}
 e^{\frac{\gamma^2}{2}\sum_j\eta_j K_\delta(\tau_j,\tau+is)}
 M_\gamma(X_\delta^{>0},\mathrm d\tau\,\mathrm ds),\qquad
 L_{\gamma,t}^\ast(\mathrm d\tau)
 =e^{\frac{\gamma^2}{4}\sum_j\eta_j K_\delta(\tau_j,\tau+it)}
 L_\gamma\big(X_\delta^{>0}|_{\mathbb T_t},\mathrm d\tau\big),
\end{equation*}
for $t\in\{0,\pi\delta\}$, where $K_\delta$ is the covariance \cref{eq_defn_G} of $X^{>0}_\delta$. We claim that
\begin{equation}\label{eq_pathintegral}
\begin{aligned}
 &\Big\langle F\big(L_\gamma(c+X_\delta,\cdot)|_{\mathbb T_0}\big)\prod_jV_{\beta_j}(\tau_j)\Big\rangle^{\mathrm{LCFT}}_{\mathbb A_\delta}
 =C_\delta\,P_\gamma\int_{\mathbb R}e^{\frac\gamma2\sum_j\eta_jc}\,\mathbb E\Big[\prod_je^{\sigma\eta_jB(\tau_j)}\,F\big(e^{\frac\gamma2c}e^{\sigma B}L^\ast_{\gamma,0}\big)\\
 &\qquad\times\exp\Big\{-\frac{e^{\gamma c}}{2\sigma^2}\int e^{2\sigma B}\,\mathrm d\overline{L^\ast_\gamma}-\mu^{\mathrm b}e^{\frac\gamma2c}\int e^{\sigma B}\,\mathrm dL^\ast_{\gamma,0}-\mu^{\mathrm b'}e^{\frac\gamma2c}\int e^{\sigma B}\,\mathrm dL^\ast_{\gamma,\pi\delta}\Big\}\Big]\,\mathrm dc,
\end{aligned}
\end{equation}
where
\begin{equation}\label{eq_defn_Pgamma}
 P_\gamma:=\exp\Big(\frac{\gamma^2}{4}\sum_{j<k}\eta_j\eta_kK_\delta(\tau_j,\tau_k)+\frac{\gamma^2}{8}\sum_j\eta_j^2W(\tau_j)\Big),\qquad W(\tau):=\lim_{\tau'\to\tau}\big(K_\delta(\tau,\tau')+2\log|\tau-\tau'|\big).
\end{equation}
The limit defining $W$ exists by \cref{lem_Neumann_estimate}, item 1, and $W$ is the function used in the proof of \cref{lem_main}.

To prove \cref{eq_pathintegral}, we replace $c$ by $c-\sqrt{2/\delta}\,X^{(0)}(0)$, which leaves $\mathrm dc$ invariant. Then, by \cref{eq_emergence_BB}, the field $\frac\gamma2(c+X_\delta)$ becomes $\frac\gamma2c+\sigma B+\frac\gamma2X^{>0}_\delta$. Since $B$ is continuous and independent of $X^{>0}_\delta$, we apply the Girsanov transform to $X^{>0}_\delta$ only, which shifts it by $\frac\gamma2\sum_j\eta_jK_\delta(\tau_j,\cdot)$. Letting $\epsilon\downarrow0$ in \cref{eq_intro_defn_vertex} and using $\mu\pi\delta=1/(2\sigma^2)$ gives \cref{eq_pathintegral}.}

Now by the change of variable $\ell={e^{\frac\gamma2c}\int e^{\sigma B}\,\mathrm dL^*_{\gamma,0}}$, we rewrite {the right-hand side of} \cref{eq_pathintegral} {as}
\begin{equation}{\label{eq_pathintegral_ell}}
    \frac{2C_\delta P_\gamma}{\gamma}\int_0^\infty\ell^{\sum_j\eta_j-1}e^{-\mu^{\mathrm b}\ell}\,{J_\gamma(\ell)}\,\mathrm d\ell,
\end{equation}
{where}
\begin{equation}{\label{eq_defn_Jgamma}}
\begin{split}
    {J_\gamma(\ell):=}\;&\mathbb E\Big[\prod_je^{\sigma\eta_jB(\tau_j)}\Big(\int e^{\sigma B}\,\mathrm dL^*_{\gamma,0}\Big)^{-\sum_j\eta_j}F\Big(\frac{\ell\,e^{\sigma B}L^*_{\gamma,0}}{\int e^{\sigma B}\,\mathrm dL^*_{\gamma,0}}\Big)\\
    &\qquad\times\exp\Big\{-\frac{\ell^2}{2\sigma^2}\frac{\int e^{2\sigma B}\,\mathrm d\overline{L^*_\gamma}}{(\int e^{\sigma B}\,\mathrm dL^*_{\gamma,0})^2}-\mu^{\mathrm b'}\ell\,\frac{\int e^{\sigma B}\,\mathrm dL^*_{\gamma,\pi\delta}}{\int e^{\sigma B}\,\mathrm dL^*_{\gamma,0}}\Big\}\Big]{.}
\end{split}
\end{equation}
\begin{proof}[{Proof of \cref{thm_intro_path}}]
{Since $\delta=\gamma^2/(2\sigma^2)$, \cref{eq_defn_det} gives
\begin{equation*}
    \frac{\gamma}{2C_\delta}=\frac{\sigma}{\sqrt{2\pi}}\,e^{-\frac1{24\delta}}\prod_{n\geq1}\big(1-e^{-\frac n\delta}\big).
\end{equation*}
The product tends to $1$ as $\gamma\downarrow0$. Hence it suffices to prove \cref{eq_correspondence} with $e^{-1/(24\delta)}$ replaced by $\gamma/(2C_\delta)$ and without the factor $\sqrt{2\pi}/\sigma$. Let us first reduce the theorem to a limit at fixed $\ell$. By \cref{eq_pathintegral} and \cref{eq_pathintegral_ell}, we have
\begin{equation}\label{eq_thm1_reduction}
    \frac{\gamma}{2C_\delta}\Big\langle F\big(L_\gamma(c+X_\delta,\cdot)|_{\mathbb T_0}\big)\prod_jV_{\beta_j}(\tau_j)\Big\rangle^{\mathrm{LCFT}}_{\mathbb A_\delta}=P_\gamma\int_0^\infty\ell^{\sum_j\eta_j-1}e^{-\mu^{\mathrm b}\ell}J_\gamma(\ell)\,\mathrm d\ell.
\end{equation}
We claim that $P_\gamma\to1$ and that, for every $\ell>0$,
\begin{equation}\label{eq_fixed_ell}
    \lim_{\gamma\downarrow0}J_\gamma(\ell)=e^{-\mu^{\mathrm b'}\ell}\Big\langle F\big(\ell f'(\tau)\,\mathrm d\tau\big)\prod_jf'(\tau_j)^{\eta_j}\Big\rangle^{\mathrm{VO}}_{i\ell/2}.
\end{equation}

The first claim is easy. Since the $\tau_j$ are distinct, \cref{lem_Neumann_estimate}, item 1, gives $|K_\delta(\tau_j,\tau_k)|\leq C$ for $j\neq k$ and $W(\tau_j)=2\log\delta+O(1)$. Since $\gamma^2\log\delta\to0$, we get $P_\gamma\to1$.

Next, we bound the exponential in \cref{eq_defn_Jgamma} by $1$. Since $\sum_j\eta_j>0$ and $B$ is independent of $L^*_{\gamma,0}$, this gives
\begin{equation*}
    |J_\gamma(\ell)|\leq\|F\|_\infty\,\mathbb E\big[e^{2\sigma\sum_j|\eta_j|\max|B|}\big]\,\mathbb E\big[L^*_{\gamma,0}(\mathbb R/\mathbb Z)^{-\sum_j\eta_j}\big]\leq C,
\end{equation*}
where $C$ depends neither on $\ell>0$ nor on small $\gamma$, by the Gaussian tail of $\max|B|$ and \cref{lem_main}, item 2. Since $\sum_j\eta_j>0$ and $\mu^{\mathrm b}>0$, both sides of \cref{eq_correspondence} are finite. Hence, once \cref{eq_fixed_ell} is proved, dominated convergence in \cref{eq_thm1_reduction} gives \cref{eq_correspondence}.

Now we prove \cref{eq_fixed_ell}.}
{We claim that, for every bounded measurable function $h$ on $\mathbb R/\mathbb Z$ and $t\in\{0,\pi\delta\}$,
\begin{equation}\label{eq_masses_conv}
    \int he^{2\sigma B}\,\mathrm d\overline{L^*_\gamma}\to\int_0^1he^{2\sigma B}\,\mathrm d\tau,\qquad\int he^{\sigma B}\,\mathrm dL^*_{\gamma,t}\to\int_0^1he^{\sigma B}\,\mathrm d\tau
\end{equation}
in $L^2$ as $\gamma\to0$. Indeed, $B$ is independent of the measures of \cref{lem_main}. Conditionally on $B$, we apply \cref{lem_main}, item 1, to $he^{2\sigma B}$ and $he^{\sigma B}$ after dividing by their supremum norms. Since $\max|B|$ has Gaussian tails, this proves the claim.

Next, applying \cref{eq_masses_conv} to $h=1$ and to a countable dense subset of $C(\mathbb R/\mathbb Z)$, we see that $e^{\sigma B}L^*_{\gamma,0}\to e^{\sigma B}\,\mathrm d\tau$ weakly in probability. Since $\ell f'(\tau)\,\mathrm d\tau$ has no atoms, $F$ is weakly continuous at it. Hence, by the definition \cref{eq_intro_Brownian_reparametrization} of $f$, the random variable inside the expectation in \cref{eq_defn_Jgamma} converges in probability to
\begin{equation*}
    \prod_jf'(\tau_j)^{\eta_j}\,F\big(\ell f'(\tau)\,\mathrm d\tau\big)\exp\Big\{-\frac{\ell^2}{2\sigma^2}\int_0^1f'(\tau)^2\,\mathrm d\tau-\mu^{\mathrm b'}\ell\Big\}.
\end{equation*}
As in the bound on $J_\gamma(\ell)$, the random variable inside the expectation in \cref{eq_defn_Jgamma} is bounded in $L^2$ for small $\gamma$. Therefore $J_\gamma(\ell)$ converges to the expectation of the limit, which is the right-hand side of \cref{eq_fixed_ell} by the definition \cref{eq_defn_orbital_measure}. This proves \cref{eq_fixed_ell}.}
\end{proof}

\section{Convergence of the bootstrap formula}
{On a flat annulus $\Sigma=(\mathbb R/L\mathbb Z)\times[0,h]$, we define $\langle\cdot\rangle^{\mathrm{LCFT}}_\Sigma$ as in \cref{eq_defn_LCFT_Adelta}, that is, by \cite[eq.~(3.2)]{guillarmou2026bootstrapII} with the metric $|\mathrm dz|^2$. In this section, we write $\langle\cdot\rangle_\Sigma$ for $\langle\cdot\rangle^{\mathrm{LCFT}}_\Sigma$.}

  \subsection{Conformal bootstrap on the annulus}
We recall the results of \cite{guillarmou2026bootstrapI,guillarmou2026bootstrapII} that we use.

We work on $\delta^{-1}\mathbb A_{\delta}:=(\mathbb R/\delta^{-1}\mathbb Z)\times[0,\pi]$ equipped with the flat metric $|\mathrm{d}z|^2$. By the conformal anomaly and diffeomorphism invariance of LCFT \cite{guillarmou2026bootstrapI}, we get
\begin{equation}\label{eq_scale_cov}
    \left\langle \prod_j V_{\beta_j}(\tau_j)\right\rangle_{{\mathbb A_\delta}}=\delta^{-\sum_j\Delta_{\beta_j}} \left\langle \prod_j V_{\beta_j}(\delta^{-1}\tau_j)\right\rangle_{{\delta^{-1}\mathbb A_\delta}},
\end{equation}
where $Q=\frac{\gamma}{2}+\frac{2}{\gamma}$ and $\Delta_\beta:=\frac{\beta}{2}(Q-\frac{\beta}{2})$. Consider positions $0\leq\tau_1<\cdots<\tau_{N^{\mathrm b}}<1$. The charges $\beta_j$ are subject to {the Seiberg bounds $\sum_j\beta_j>0$ and $\beta_j<Q$}. Recall ${\mu^{\rm b}}$ is the boundary cosmological constant on $(\mathbb R/\mathbb Z)\times\{0\}${, and $\mu^{\rm b'}$ the (constant) one on $(\mathbb R/\mathbb Z)\times\{\pi\delta\}$}. Require that ${\mu^{\rm b}}$ is locally constant on $[0,1)\setminus\{\tau_j\}_{1\leq j\leq {N^{\mathrm b}}}$, and {denote by $\mu^{\rm b}_j$ its value on $(\tau_j,\tau_{j+1})$, where $\tau_{N^{\mathrm b}+1}:=\tau_1+1$ and indices are taken modulo $N^{\mathrm b}$ (so $\mu^{\rm b}_0=\mu^{\rm b}_{N^{\mathrm b}}$)}. Set $\Delta\tau_j:=\tau_{j+1}-\tau_j$. Fix $r>0$ such that $2r<\delta^{-1}\min_j\Delta\tau_j$. 

It is shown in \cite{guillarmou2026bootstrapI} that boundary Liouville CFT satisfies Segal's axioms. Let $\mathcal H^+$ be the boundary Hilbert space of \cite[Section~4.1]{guillarmou2026bootstrapII}, i.e. the $L^2$ space of functionals of the field $\widetilde{\varphi}:=c+\varphi$ living on a half-circle, with respect to the Lebesgue measure on $c$ times the probability measure of the GFF $\varphi$, denoted by $\mu_0^+$. 

  The only amplitudes used in the paper are rectangular ones. Denote by $\boldsymbol{\widetilde{\varphi}}:=(\widetilde{\varphi}_1,\widetilde{\varphi}_2)$ the boundary fields $\widetilde{\varphi}_1$ on the left (incoming) edge and $\widetilde{\varphi}_2$ on the right (outgoing) edge. Let $\mathcal R_{r}:=[-r,r]\times[0,\pi]$. Now the rectangular amplitude on $\mathcal R_{r}$ with insertion $V_{\gamma\eta_j}(0)$ is
\begin{equation}\label{eq_defn_square_amplitude}
    \mathcal A_{j}^{(r)}(\boldsymbol{\widetilde\varphi}):=Z_{\mathcal R_{r}}e^{-\frac12(\boldsymbol{\widetilde\varphi},(\mathbf D_{\mathcal R_{r}}-\mathbf D)\boldsymbol{\widetilde\varphi})_2}\mathbb E_{\boldsymbol{\widetilde\varphi}}[V_{\gamma\eta_j}(0)e^{-\mu M_{\gamma}(\phi,\mathcal R_{r})-{\mu^{\rm b}_{j-1}} L_\gamma(\phi,[-r,0])-{\mu^{\rm b}_{j}} L_\gamma(\phi,[0,r])-{\mu^{\rm b'}}L_\gamma(\phi,[-r,r]+\pi i)}]{,}
\end{equation}
where
\begin{itemize}
	\item $\phi:=X+P\boldsymbol{\widetilde{\varphi}}$, where $X$ is the GFF on $\mathcal R_{r}$ with Dirichlet condition on the vertical edges and Neumann condition on the horizontal ones, and $P\boldsymbol{\widetilde{\varphi}}$ the harmonic extension of $\boldsymbol{\widetilde{\varphi}}$ with Neumann condition on the horizontal edges;
    \item $Z_{\mathcal R_{r}}:=\det(\Delta_{\mathcal R_{r},\mathrm{m}})^{-\frac12}$ where $\Delta_{\mathcal R_{r},\mathrm{m}}$ is the Laplacian with these mixed boundary conditions;
    \item $(\boldsymbol{\widetilde\varphi},(\mathbf D_{\mathcal R_{r}}-\mathbf D)\boldsymbol{\widetilde\varphi})_2$ defined in \cite[eq.~(4.5)]{guillarmou2026bootstrapII} (which is not directly used in the paper);
    \item $M_\gamma$ and $L_\gamma$ are defined in \cref{eq_defn_GMC}, and $V_{\gamma\eta_j}(0)$ as in \cref{eq_intro_defn_vertex} with $\phi$ in place of $c+X_\delta$.
\end{itemize}
By \cite[eq.~(4.6)]{guillarmou2026bootstrapII}, $\mathcal A_{j}^{(r)}$ is Hilbert--Schmidt {as the integral operator on $\mathcal H^+$ with kernel $\mathcal A_j^{(r)}(\widetilde{\varphi}_1,\widetilde{\varphi}_2)$, integrated in $\widetilde\varphi_1$ against $\mu_0^+$,} as long as $\frac{\gamma\eta_j}2>0$. When $\eta_j=0$, ${\mu^{\rm b}_{j-1}}={\mu^{\rm b}_{j}}$ and $r=\frac{t}{2}$, we can write the rectangular amplitude as \cite[Section~6.4]{guillarmou2026bootstrapII}
\begin{equation*}
	(8\pi^3)^{\frac14}e^{\frac{1+6Q^2}{24}t}e^{-t\mathbf H^+_j},
\end{equation*}
where $ \mathbf H_j^+$, as in \cite[eq.~(6.23)]{guillarmou2026bootstrapII}, is the boundary Hamiltonian
\begin{equation}\label{eq_defn_half_Hamil}
    \mathbf H_j^+:=\mathbf H^{+,0}+\mu\, e^{\gamma c}V^{+,\cap}+{\mu^{\rm b'}}\,e^{\frac{\gamma c}2}V^{+,\mathrm{L}}+{\mu^{\rm b}_{j}}\,e^{\frac{\gamma c}2}V^{+,\mathrm{R}}.
\end{equation}
We will not define $\mathbf H^{+,0}, V^{+,\cap},V^{+,\mathrm{L}},V^{+,\mathrm{R}}$ and refer to \cite[Sections~6.2 and~6.4]{guillarmou2026bootstrapII}. Note that $ \mathbf H_j^+$ is unbounded, non-negative, and self-adjoint.

By the gluing theorem \cite[eqs.~(4.14), (4.17)]{guillarmou2026bootstrapII}, we can write the correlation function on $\delta^{-1}\mathbb A_{\delta}$ as the gluing of $2N^{\rm b}$ rectangles, which gives 
\begin{equation}\label{eq_corr_as_trace}
	 \left\langle \prod_j V_{\gamma\eta_j}(\delta^{-1}\tau_j)\right\rangle_{{\delta^{-1}\mathbb A_\delta}}=(2\pi)^{1-\frac{3N^{\rm b}}{4}}e^{\frac{1+6Q^2}{24}(\delta^{-1}-2rN^{\rm b})}\,\mathrm{Tr}(\prod_{j=1}^{N^{\rm b}}e^{-(\delta^{-1}\Delta\tau_j-2r)\mathbf H^+_j}\mathcal A_{j}^{(r)}).
\end{equation}
Here and below, an integral operator acts on the incoming variable, and a product of operators is ordered by decreasing index, i.e. $\prod_{l=m}^nA_l:=A_nA_{n-1}\cdots A_m$.
Similarly, the Hilbert--Schmidt norm of $\mathcal A_{j}^{(r)}$ satisfies
\begin{equation}\label{eq_Ajr_HS}
	\|\mathcal A_{j}^{(r)}\|_{\mathrm{HS}}^2=\sqrt{2\pi}\langle V_{\gamma\eta_j}(0)V_{\gamma\eta_j}(2r)\rangle_{{4r\mathbb A_{1/(4r)}}},
\end{equation}
with ${\mu^{\rm b}_{j}}$ on $(0,2r)$, ${\mu^{\rm b}_{j-1}}$ on $(2r,4r)$, and ${\mu^{\rm b'}}$ on the other circle. 

The Hamiltonian $ \mathbf H_j^+$ has primary eigenstates $\Psi_{Q+iP}^{+,j}$ (depending on ${\mu^{\rm b}_{j}}$) and descendant states obtained by acting with the Virasoro algebra on $\Psi_{Q+iP}^{+,j}$. We refer to \cite[Propositions~8.2 and~8.6]{guillarmou2026bootstrapII} for details. We will need
\begin{equation*}
	\mathbf H_j^+\Psi_{Q+iP}^{+,j}=(\frac{Q^2}{4}+\frac{P^2}{4})\Psi_{Q+iP}^{+,j},\quad \overline{\Psi_{Q+iP}^{+,j}}=\Psi_{Q-iP}^{+,j}.
\end{equation*}
Define $\Pi_{0,j}$ as the orthogonal projection onto the closed subspace of $\mathcal H^+$ spanned by the primary states $(\Psi_{Q+iP}^{+,j})_{P>0}$, using the Plancherel formula \cite[eq.~(8.8)]{guillarmou2026bootstrapII}. Also let $\Pi_{>0,j}:=1-\Pi_{0,j}$. As in \cite[eq.~(8.6)]{guillarmou2026bootstrapII}, the eigenvalues of the descendant states of $\Psi_{Q+iP}^{+,j}$ belong to $\frac{Q^2}{4}+\frac{P^2}{4}+\{1,2,\dots\}$. Hence, we have
\begin{equation}\label{eq_bound_proj_pri_desce}
	\|e^{-t\mathbf H^+_j}\Pi_{0,j}\|\leq e^{-\frac{Q^2}{4}t},\quad \|e^{-t\mathbf H^+_j}\Pi_{>0,j}\|\leq e^{-\frac{Q^2+4}{4}t}.
\end{equation}
Let $\Pi_{0,0}:=\Pi_{0,N^{\rm b}}$. 
\begin{lemma}\label{lemma_PAP_kernel}
As an integral operator on $L^2(\mathbb R_+,\frac{\mathrm{d}P}{4\pi})$, $\Pi_{0,j}\mathcal A_{j}^{(r)}\Pi_{0,j-1}$ has kernel
\begin{equation}\label{eq_3pt_A_j_r}
	\langle\Psi_{Q+iP}^{+,j},\mathcal A_{j}^{(r)}\Psi_{Q+iP'}^{+,j-1}\rangle_{\mathcal H^+}=(2\pi)^{\frac34}e^{-r(\frac{P^2}{4}-\frac{1}{24})}e^{-r(\frac{P'^2}{4}-\frac{1}{24})}\widetilde{\mathrm{H}}_{{\mu^{\rm b'}},{\mu^{\rm b}_{j-1}},{\mu^{\rm b}_{j}}}^{Q+iP',\gamma\eta_j,Q-iP},
\end{equation}
where $\widetilde{\mathrm{H}}$ is the boundary three-point structure constant (see \cref{sec_bdy3pt} for details).
\end{lemma}
\begin{proof}
Let $\Phi(z):=\frac{e^{z}-1}{e^{z}+1}$ which maps $\mathcal R_r$ to 
\begin{equation*}
	\mathcal P:=\{\infty\}\cup\mathbb H\setminus(\psi_1(\mathbb D\cap\mathbb H)\cup\psi_2(\mathbb D\cap\mathbb H)),
\end{equation*}
with
\begin{equation*}
	\psi_1(w)=\frac{e^{-r}w-1}{e^{-r}w+1},\quad\psi_2(w)=\frac{e^{r}+w}{e^{r}-w},\quad w\in\mathbb D\cap\mathbb H.
\end{equation*}
Let $g_1:=\Phi_*|\mathrm{d}z|^2$. By \cite[Lemma~10.1]{guillarmou2026bootstrapII} (see also \cite[eqs.~(10.10), (10.11)]{guillarmou2026bootstrapII}), the kernel of $\Pi_{0,j}\mathcal A_{j}^{(r)}\Pi_{0,j-1}$ is $C_r(P,P')\,\widetilde{\mathrm{H}}_{{\mu^{\rm b'}},{\mu^{\rm b}_{j-1}},{\mu^{\rm b}_{j}}}^{Q+iP',\gamma\eta_j,Q-iP}$, with $\widetilde{\mathrm H}$ as in \cref{sec_bdy3pt}, where $C_r(P,P'):=C_{\mathcal P,g_1}^{(\mathrm{A2}),2}(Q+iP',\gamma\eta_j,Q-iP)$. It remains to compute $C_r(P,P')$. By the computation for $C_*$ starting from \cite[eq.~(11.22)]{guillarmou2026bootstrapII} (with their $T$ equal to our $\pi/r$),
\begin{equation*}
	C_r(P,P')=(2\pi)^{\frac34}e^{\frac{1+6Q^2}{12}r} g_1(0)^{-\frac{\Delta_{\gamma\eta_j}}{2}}|\psi_{1}'(0)|^{\Delta_{Q+iP'}}|\psi_{2}'(0)|^{\Delta_{Q+iP}}\,2^{\Delta_{\gamma\eta_j}-\Delta_{Q+iP'}-\Delta_{Q+iP}},
\end{equation*}
where $g_1(0)=4$ and $|\psi_1'(0)|=|\psi_2'(0)|=2e^{-r}$. Therefore $C_r(P,P')$ is the constant in front of $\widetilde{\mathrm H}$ in \cref{eq_3pt_A_j_r}.
\end{proof}
By \cref{eq_3pt_A_j_r}, we obtain
\begin{equation}\label{eq_trace2primary_bootstrap}
\begin{split}
	 &(2\pi)^{1-\frac{3N^{\rm b}}{4}}e^{\frac{1+6Q^2}{24}(\delta^{-1}-2rN^{\rm b})}\,\mathrm{Tr}(\prod_{j=1}^{N^{\rm b}}e^{-(\delta^{-1}\Delta\tau_j-2r)\mathbf H^+_j}\mathcal A_{j}^{(r)}\Pi_{0,j-1})\\
	 &=\frac{2\pi e^{\frac{1}{24\delta}}}{(4\pi)^{N^{\rm b}}}\int_{\mathbb {R}_+^{N^{\rm b}}}\prod_{j=1}^{N^{\rm b}}e^{-\frac{\Delta\tau_jP^2_j}{4\delta}}\,\widetilde{\mathrm{H}}_{{\mu^{\rm b'}},{\mu^{\rm b}_{j-1}},{\mu^{\rm b}_{j}}}^{Q+iP_{j-1},\gamma\eta_j,Q-iP_{j}}\,\mathrm{d}P_j{,}
\end{split}
\end{equation}
{where $P_0:=P_{N^{\mathrm b}}$.}
\subsection{Proof of \texorpdfstring{\cref{thm_intro_bootstrap}}{Theorem 2}}
We first bound the Hilbert--Schmidt norm of $\mathcal A_{j}^{(r)}$ for $r$ of order $\gamma^{-2}$.
\begin{lemma}\label{lemma_asympt_amplitude}
    Fix $\mu=(\pi\gamma^2)^{-1}$. Assume ${\mu^{\rm b}_{j-1}} >0$ {and} ${\mu^{\rm b}_{j}}>0$. Fix ${\mu^{\rm b'}}\geq0$ and $\eta_j>0$. Fix $c_0>0$. Then there exists $\gamma_0>0$ such that
    \begin{equation*}
        \sup_{0<\gamma<\gamma_0}\gamma^{-4{\eta_j}} e^{-\frac {c_0}{6\gamma^{2}}}\| \mathcal A_{j}^{(c_0/\gamma^{2})}\|^2_{\mathrm{HS}}<\infty.
    \end{equation*}
\end{lemma}
\begin{proof}
Let ${\hat\delta}:={\frac{\gamma^2}{4c_0}}$. Denote by ${\hat\delta}^{-1}\mathbb A_{{\hat\delta}}$ the surface obtained by gluing the Dirichlet boundary of two $\mathcal R_{\frac {c_0}{\gamma^{2}}}$. So ${\hat\delta^{-1}\mathbb A_{\hat\delta}}=(\mathbb R/{\hat\delta^{-1}}\mathbb Z)\times[0,\pi]$. First, by \cref{eq_Ajr_HS}
\begin{equation*}
    \| \mathcal A_{j}^{(\frac{1}{4{\hat\delta}})}\|^2_{\mathrm{HS}}=\sqrt{2\pi}\left\langle V_{\gamma\eta_j}(0)V_{\gamma\eta_j}\left(\frac{1}{2{\hat\delta}}\right)\right\rangle_{{{\hat\delta}^{-1}\mathbb A_{{\hat\delta}}}}=\sqrt{2\pi} \left({\frac{\gamma^2}{4c_0}}\right)^{2\Delta_{\gamma\eta_j}}\left\langle V_{\gamma\eta_j}(0)V_{\gamma\eta_j}\left(\frac{1}{2}\right)\right\rangle_{{\mathbb A_{{\hat\delta}}}}.
\end{equation*}
Then we conclude the proof by the asymptotic of the determinant of Laplacian on $(\mathbb R/\mathbb Z)\times[0,{\frac{\gamma^2}{4c_0}}\pi]$ in \cref{eq_defn_det}, and {\cref{thm_intro_path}} with $\sigma^2=2c_0$ and an appropriate $F$.
\end{proof}

\begin{proof}[{Proof of \cref{thm_intro_bootstrap}}]
By \cref{eq_bound_proj_pri_desce},
\begin{equation*}
\begin{split}
	&\left|\mathrm{Tr}(\prod_{j=1}^{N^{\rm b}}e^{-(\delta^{-1}\Delta\tau_j-2r)\mathbf H^+_j}\mathcal A_{j}^{(r)})-\mathrm{Tr}(\prod_{j=1}^{N^{\rm b}}e^{-(\delta^{-1}\Delta\tau_j-2r)\mathbf H^+_j}\Pi_{0,j}\mathcal A_{j}^{(r)})\right|\\
&\leq e^{-\frac
                {Q^2}{4}(\delta^{-1}-2rN^{\rm b})}\left(\prod_{j=1}^{{N^{\mathrm b}}}\left(1+e^{-(\delta^{-1}\Delta\tau_j-2r)}\right)-1\right)\prod_{j=1}^{{N^{\mathrm b}}}\|\mathcal A_{j}^{(r)}\|_{\mathrm{HS}},
\end{split}
\end{equation*}
where we have used properties of the trace and the Cauchy--Schwarz inequalities. 

Now take $r:=\frac{c_0^{\prime}}{\delta}$ with $2c_0^{\prime}<\min_j\Delta\tau_j$.
Using this bound and \cref{lemma_asympt_amplitude} with $c_0:=2\sigma^2c_0'$, together with \cref{eq_scale_cov,eq_corr_as_trace}, we have as $\delta\to0$,
\begin{equation*}
	e^{-\frac{1}{24\delta}}\delta^{-\sum_j\Delta_{\gamma\eta_j}}\left|\left\langle \prod_j V_{\gamma\eta_j}(\delta^{-1}\tau_j)\right\rangle_{{\delta^{-1}\mathbb A_\delta}} -C_1(\delta)\,\mathrm{Tr}(\prod_{j=1}^{N^{\rm b}}e^{-\delta^{-1}(\Delta\tau_j-2c_0^{\prime})\mathbf H^+_j}\Pi_{0,j}\mathcal A_{j}^{(\frac{c_0^{\prime}}{\delta})})\right|\to0
\end{equation*}
with $C_1(\delta):=(2\pi)^{1-\frac{3N^{\rm b}}{4}}e^{\frac{1+6Q^2}{24\delta}(1-2{c_0^{\prime}}N^{\rm b})}$. According to \cref{eq_trace2primary_bootstrap}, we can now focus on the convergence of
\begin{equation}\label{eq_spectral_temp}
	\frac{2\pi }{\delta^{\sum_j\eta_j}(4\pi)^{N^{\rm b}}}\int_{\mathbb {R}_+^{N^{\rm b}}}\prod_{j=1}^{N^{\rm b}}e^{-\frac{\Delta\tau_jP^2_j}{4\delta}}\,\widetilde{\mathrm{H}}_{{\mu^{\rm b'}},{\mu^{\rm b}_{j-1}},{\mu^{\rm b}_{j}}}^{Q+iP_{j-1},\gamma\eta_j,Q-iP_{j}}\,\mathrm{d}P_j
\end{equation}
to the right-hand side of \cref{eq_conv_corr2integral}. We change the variable $P_j=\gamma k_j$, and we claim that
\begin{lemma}\label{lemma_primary_integral_tail}
Fix $\mu=(\pi\gamma^2)^{-1}$. Set $k_0:=k_{{N^{\mathrm b}}}$. Under the assumptions of \cref{thm_intro_bootstrap}, there exist $\gamma_0,C>0$ such that for all $\gamma\in(0,\gamma_0)$ and $R\geq0$,
    \begin{equation}\label{eq_lemma_can_take_limit}
        \gamma^{{N^{\mathrm b}}-2\sum_j\eta_j}\int_{\mathbb R_+^{{N^{\mathrm b}}}\setminus[0,R]^{{N^{\mathrm b}}}}\prod_{j=1}^{{N^{\mathrm b}}}e^{-\frac{\sigma^2\Delta\tau_j}{2} k_j^2}\,\left|\widetilde{\mathrm{H}}^{Q+i\gamma k_{j-1},\gamma\eta_j,Q-i\gamma k_{j}}_{{\mu^{\rm b'}},{\mu^{\rm b}_{j-1}},{\mu^{\rm b}_{j}}}\right|\,\mathrm{d}k_j\leq Ce ^{-R^2/C}.
    \end{equation}
\end{lemma}
\begin{proof}
Let
\begin{equation*}
        f_j(k,k'):=e^{-\frac{s}{2}k^2} \left|\widetilde{\mathrm{H}}^{Q+i\gamma k,\gamma\eta_j,Q-i\gamma k'}_{{\mu^{\rm b'}},{\mu^{\rm b}_{j-1}},{\mu^{\rm b}_{j}}}\right|e^{-\frac{s}{2}k'^2},
    \end{equation*}
    where $s:=\frac{\sigma^2}{4}\min_{j}\Delta\tau_j$. Since $N^{\rm b}\geq2$, the Cauchy--Schwarz inequality gives $\int_{\mathbb R_+^{N^{\rm b}}}\prod_{j}f_j(k_{j-1},k_j)\,\mathrm{d}k_j\leq\prod_{j}\big(\iint_{\mathbb R_+^2}f_j(k,k')^2\,\mathrm{d}k\mathrm{d}k'\big)^{1/2}$. Hence the left-hand side of \cref{eq_lemma_can_take_limit} equals
\begin{equation*}
\begin{split}
		&\gamma^{{N^{\mathrm b}}-2\sum_j\eta_j}\int_{\mathbb R_+^{{N^{\mathrm b}}}\setminus[0,R]^{{N^{\mathrm b}}}}\prod_{j=1}^{{N^{\mathrm b}}}e^{-\frac{\sigma^2\Delta\tau_j-2s}{2} k_j^2}\,f_j(k_{j-1},k_j)\,\mathrm{d}k_j\\
\leq& N^{\rm b}e^{-s R^2} \prod_{j=1}^{N^{\rm b}}\left(\gamma^{2-4\eta_j}\iint_{\mathbb R_+^2}f_j(k,k')^2\,\mathrm{d}k\mathrm{d}k'\right)^{\frac12},
\end{split}
\end{equation*}
since outside $[0,R]^{{N^{\mathrm b}}}$, we have at least one $k_j>R$, and $\sigma^2\Delta\tau_j-2s\geq 2s$ for every $j$. 

Since $\Pi_{0,j}$ is an orthogonal projection, \cref{lemma_PAP_kernel} gives 
\begin{equation*}
    \frac{(2\pi)^{\frac32}e^{\frac r6}}{(4\pi)^2}\iint_{\mathbb R_+^2}e^{-r\frac{P^2+P'^2}{2}}\left|\widetilde{\mathrm{H}}^{Q+iP,\gamma\eta_j,Q-iP'}_{{\mu^{\rm b'}},{\mu^{\rm b}_{j-1}},{\mu^{\rm b}_{j}}}\right|^2\,\mathrm{d}P\mathrm{d}P'=\|\Pi_{0,j}\mathcal A_j^{(r)}\Pi_{0,j-1}\|_{\mathrm{HS}}^2\leq\|\mathcal A_j^{(r)}\|_{\mathrm{HS}}^2.
\end{equation*}
Taking $r=\frac{s}{\gamma^2}$ and changing the variable $P=\gamma k$, we have
\begin{equation*}
	\gamma^{2-4\eta_j}\iint_{\mathbb R_+^2}f_j(k,k')^2\,\mathrm{d}k\mathrm{d}k'\leq C e^{-\frac{s}{6\gamma^2}}\gamma^{-4\eta_j}\|\mathcal A_j^{(\frac{s}{\gamma^2})}\|_{\mathrm{HS}}^2,
\end{equation*}
which is bounded as $\gamma\to0$ by \cref{lemma_asympt_amplitude}.
\end{proof}
By \cref{lemma_primary_integral_tail}, we can exchange the limit of $\gamma$ and the integral. Finally, we finish the proof with \cref{lemma_H_asmptotic}.
\end{proof}
\begin{remark}
We use $N^{\mathrm b}\geq2$ only to bound traces of products of Hilbert--Schmidt operators, in the first display of the proof of \cref{thm_intro_bootstrap} and in the proof of \cref{lemma_primary_integral_tail}.
\end{remark}

\subsection{The crossing kernel}\label{subsec_crossing_kernel}
In the expansion of bilocals, the vertices $\mathcal V^{(\eta)}_{u,v}$ have $v=u\pm(\eta+n)$ with $n\in\mathbb N$. When {$v=u+\eta+n$, the ${}_3F_2$ expression of \cref{lemma_contour2K} terminates and}
\begin{equation}\label{eq_K2S}
\begin{split}
	 \mathcal V^{(\eta)}_{u,u+\eta+n}(k,k')=&\frac{|\Gamma(u+\frac12+ik)|}{|\Gamma(u+\eta+n+\frac12+ik')|}\frac{\Gamma(\eta\pm ik\pm ik')}{\Gamma(2\eta+n)}\\ &\quad
\quad\mathcal{S}_n(k^2;\eta+ik',\eta-ik',u+\tfrac12),
\end{split}
\end{equation}
where 
\begin{equation*}
    \mathcal S_n(x^2;a,b,c):=(a+b)_n(a+c)_n\,{}_3F_2(-n,a+ix,a-ix;a+b,a+c;1)
\end{equation*}
is the continuous dual Hahn polynomial \cite[eq.~(9.3.1)]{KLS10}. 

For {$v=u-\eta-n\geq0$, we use the symmetry (\cref{lemma_K_reflection})}
\begin{equation}\label{eq_K2S_reflection}
    \mathcal V^{(\eta)}_{u,v}(k,k')=\mathcal V^{(\eta)}_{v,u}(k',k),
\end{equation}
{which reduces this case to \cref{eq_K2S} as well.}

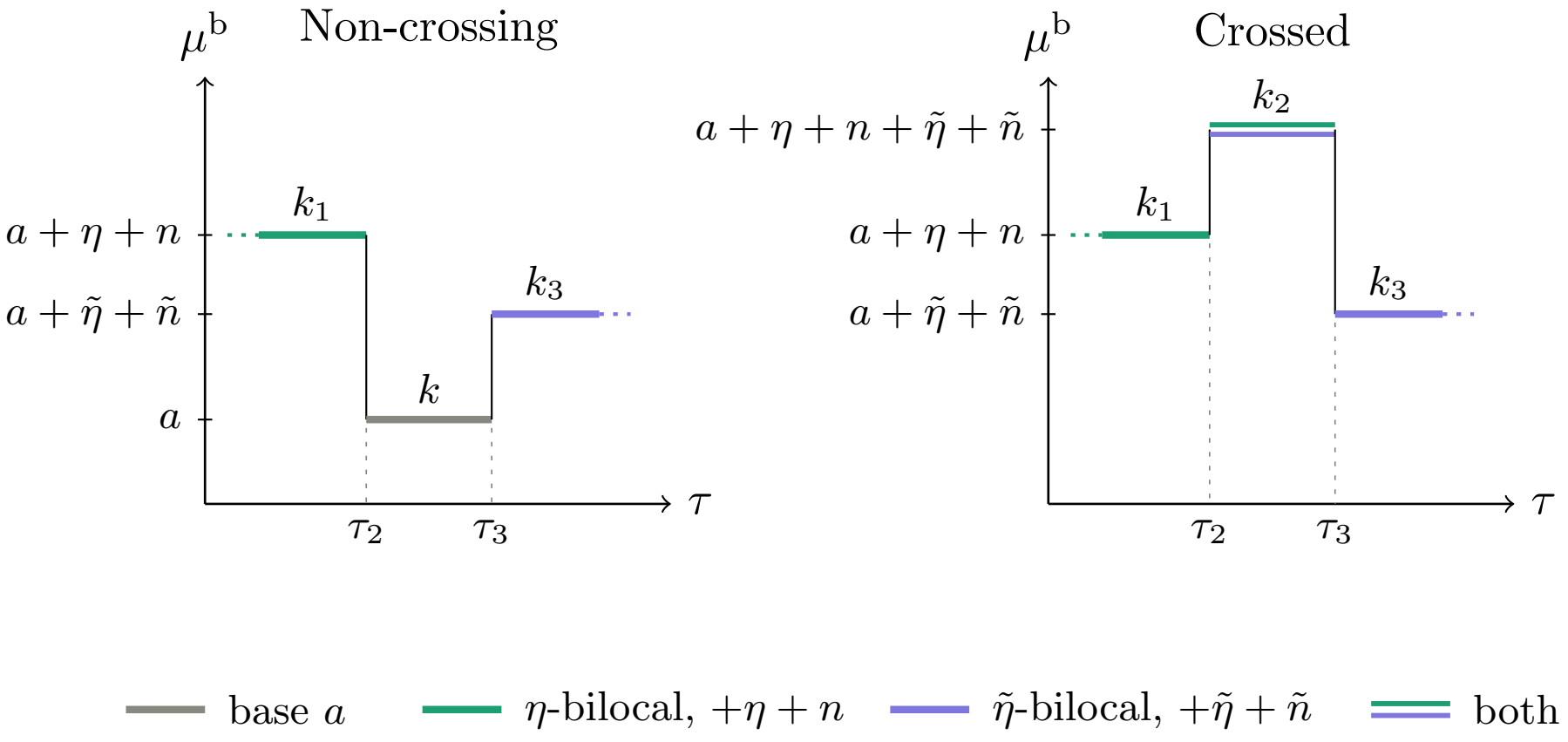
\begin{figure}[ht]
  \centering
\begin{tikzpicture}[
    x=0.68cm, y=0.8cm,
    arc/.style={line width=1.6pt},
    dbl/.style={line width=1.1pt},
    stepl/.style={line width=0.4pt},
    ends/.style={line width=0.8pt, dash pattern=on 1pt off 2pt},
    guide/.style={line width=0.3pt, dash pattern=on 1pt off 2pt, black!50},
    axis/.style={->, line width=0.5pt},
    lab/.style={font=\small},
  ]
  \def\La{0}\def\Lb{1}\def\Lc{1.75}\def\Ld{2.75}

  \begin{scope}
    \node at (2.5,3.7) {Non-crossing};
    \draw[axis] (0,-0.8) -- (0,3.25) node[above] {${\mu^{\mathrm b}}$};
    \draw[axis] (0,-0.8) -- (5.2,-0.8) node[right] {$\tau$};
    \foreach \yy/\lbl in {\La/a, \Lb/{a+\tilde\eta+\tilde n}, \Lc/{a+\eta+n}}
      \draw (-0.08,\yy) -- (0.08,\yy) node[at start, left, lab] {$\lbl$};

    \draw[ends, bilocA] (0.25,\Lc) -- (0.6,\Lc);
    \draw[arc,  bilocA] (0.6,\Lc) -- (1.8,\Lc);
    \draw[stepl]        (1.8,\Lc) -- (1.8,\La);
    \draw[arc,  baseC]  (1.8,\La) -- (3.2,\La);
    \draw[stepl]        (3.2,\La) -- (3.2,\Lb);
    \draw[arc,  bilocB] (3.2,\Lb) -- (4.4,\Lb);
    \draw[ends, bilocB] (4.4,\Lb) -- (4.75,\Lb);

    \draw[guide] (1.8,\La-0.08) -- (1.8,-0.8);
    \draw[guide] (3.2,\La-0.08) -- (3.2,-0.8);

    \node[lab] at (1.2,\Lc+0.3) {$k_1$};
    \node[lab] at (2.5,\La+0.3) {$k$};
    \node[lab] at (3.8,\Lb+0.3) {$k_3$};
    \node[lab, below] at (1.8,-0.8) {$\tau_2$};
    \node[lab, below] at (3.2,-0.8) {$\tau_3$};
  \end{scope}

  \begin{scope}[xshift=6.4cm]
    \node at (2.5,3.7) {Crossed};
    \draw[axis] (0,-0.8) -- (0,3.25) node[above] {${\mu^{\mathrm b}}$};
    \draw[axis] (0,-0.8) -- (5.2,-0.8) node[right] {$\tau$};
    \foreach \yy/\lbl in {\Lb/{a+\tilde\eta+\tilde n}, \Lc/{a+\eta+n}, \Ld/{a+\eta+n+\tilde\eta+\tilde n}}
      \draw (-0.08,\yy) -- (0.08,\yy) node[at start, left, lab] {$\lbl$};

    \draw[ends, bilocA] (0.25,\Lc) -- (0.6,\Lc);
    \draw[arc,  bilocA] (0.6,\Lc) -- (1.8,\Lc);
    \draw[stepl]        (1.8,\Lc) -- (1.8,\Ld);
    \draw[dbl,  bilocA] (1.8,\Ld+0.045) -- (3.2,\Ld+0.045);
    \draw[dbl,  bilocB] (1.8,\Ld-0.045) -- (3.2,\Ld-0.045);
    \draw[stepl]        (3.2,\Ld) -- (3.2,\Lb);
    \draw[arc,  bilocB] (3.2,\Lb) -- (4.4,\Lb);
    \draw[ends, bilocB] (4.4,\Lb) -- (4.75,\Lb);

    \draw[guide] (1.8,\Lc-0.08) -- (1.8,-0.8);
    \draw[guide] (3.2,\Lb-0.08) -- (3.2,-0.8);

    \node[lab] at (1.2,\Lc+0.3) {$k_1$};
    \node[lab] at (2.5,\Ld+0.32) {$k_2$};
    \node[lab] at (3.8,\Lb+0.3) {$k_3$};
    \node[lab, below] at (1.8,-0.8) {$\tau_2$};
    \node[lab, below] at (3.2,-0.8) {$\tau_3$};
  \end{scope}

  \begin{scope}[shift={(-0.6cm,-2.2cm)}]
    \draw[arc, baseC]  (0cm,0) -- (0.6cm,0);    \node[lab, right] at (0.65cm,0) {base $a$};
    \draw[arc, bilocA] (2.25cm,0) -- (2.85cm,0);  \node[lab, right] at (2.9cm,0) {$\eta$-bilocal, $+\eta+n$};
    \draw[arc, bilocB] (5.8cm,0) -- (6.4cm,0);  \node[lab, right] at (6.45cm,0) {$\tilde\eta$-bilocal, $+\tilde\eta+\tilde n$};
    \draw[dbl, bilocA] (9.45cm,0.045cm) -- (10.05cm,0.045cm);
    \draw[dbl, bilocB] (9.45cm,-0.045cm) -- (10.05cm,-0.045cm);
    \node[lab, right] at (10.1cm,0) {both};
  \end{scope}
\end{tikzpicture}
  \caption{Combined boundary cosmological constant ${\mu^{\mathrm b}}$ on each arc as a function of $\tau$. Dotted ends indicate the rest of the circle, which is arbitrary and identical in both panels. Fix $0\leq\tau_1<\cdots<\tau_4<1$. In the left panel, the $n$-th terms ($\tilde n$-th terms, resp.) in the expansion of $\mathcal O_{i\ell/2}\left(f;\tau_1,\tau_2\right)^{2\eta}$ ($\mathcal O_{i\ell/2}\left(f;\tau_3,\tau_4\right)^{2\tilde{\eta}}$ resp.) change the boundary cosmological constant from $a$ to $a+\eta+n$ ($a+\tilde\eta+\tilde n$ resp.). The variables $k_1,k,k_3$ are the momenta on the three arcs. In the right panel, we use $\mathcal O_{i\ell/2}\left(f;\tau_1,\tau_3\right)^{2\eta}$ and $\mathcal O_{i\ell/2}\left(f;\tau_2,\tau_4\right)^{2\tilde{\eta}}$, which creates a crossing on $[\tau_2,\tau_3]$. }
  \label{fig:crossing-move}
\end{figure}
Next, we want to understand the crossing of two bilocals. As demonstrated in \cref{fig:crossing-move}, for $a,\eta,\tilde\eta>0$ and $n,\tilde n\in\mathbb N$, we introduce the non-crossing ``amplitude''
\begin{equation*}
    C^{=}(k_1,k,k_3):={\mathcal V^{(\eta)}_{a+\eta+n,a}(k_{1},k)\,\mathcal V^{(\tilde\eta)}_{a,a+\tilde{\eta}+\tilde{n}}(k,k_3)},
\end{equation*}
and the crossed one
\begin{equation*}
     C^{\times}(k_1,k_2,k_3):={\mathcal V^{(\tilde\eta)}_{a+\eta+n,a+\eta+n+\tilde{\eta}+\tilde{n}}(k_{1},k_2)\,\mathcal V^{(\eta)}_{a+\eta+n+\tilde{\eta}+\tilde{n},a+\tilde\eta+\tilde n}(k_2,k_3)}.
\end{equation*}
\begin{prop}\label{prop_C=Cx_F}
    Fix $a,\eta,\tilde\eta>0$, $n,\tilde{n}\in\mathbb N$, and $k_1,k_3\in\mathbb R$. For $k,k'\in\mathbb R$, define
    \begin{equation*}
        \mathrm{F}(k,k'):=\frac{k'\sinh(2\pi k')}{\pi^2}\,\Gamma\left(\tilde\eta\pm ik_1\pm ik'\right)\,\Gamma\left(\eta\pm ik'\pm ik_3\right)\mathbb W(k_1,k_3;\eta+ik',\tilde\eta+ik,\tilde\eta-ik,\eta-ik'),
    \end{equation*}
where $\mathbb W$ is the Wilson function used in \cite[eq.~(B.20)]{mertens2017solving} (first introduced in \cite[eq.~(3.3)]{groenevelt2003wilson}; check \cref{eq_defn_Wilson_func} for the exact ${}_{4}F_3$ form).
    Then for $k_2\in\mathbb R$,
    \begin{equation*}
        \int_0^{\infty}k\sinh(2\pi k)\,C^{=}(k_1,k,k_3)\,\mathrm{F}(k,k_2)\,\mathrm{d}k=k_2\sinh(2\pi k_2)\, C^{\times}(k_1,k_2,k_3).
    \end{equation*}
 Moreover,
\begin{equation*}
	 \int_0^{\infty}|k\sinh(2\pi k)\,C^{=}(k_1,k,k_3)\,\mathrm{F}(k,k_2)|\,\mathrm{d}k\leq C(1+|k_2|)^M e^{2\pi |k_2|}
\end{equation*}
for some $C,M>0$ independent of $k_2$.
\end{prop}
The kernel $\mathrm{F}$ depends only on $\eta,\tilde{\eta},k_1,k_3$, and not on $a,n,\tilde{n}$.
\begin{proof}
Denote by
\begin{equation*}
    C_0:=\frac{1}{\Gamma(2\eta+n)\Gamma(2\tilde\eta+\tilde n){|\Gamma(a+\eta+n+\frac12+ik_1)|\,|\Gamma(a+\tilde\eta+\tilde n+\frac12+ik_3)|}},\quad G_{\eta}(k,k'):=\Gamma\left(\eta\pm ik\pm ik'\right),
\end{equation*}
and
\begin{equation*}
    \Lambda(k):=\frac{|\Gamma(a+\eta+n+\frac12+ik_1)|^2|\Gamma(a+\tilde\eta+\tilde n+\frac12+ik_3)|^2}{|\Gamma(a+\eta+n+\tilde\eta+\tilde n+\frac12+ik)|^2}.
\end{equation*}
And we use the shortcut $\mathcal S_n(x^2;\eta\pm ik,c)$ for $\mathcal S_n(x^2;\eta+ik,\eta-ik,c)$.

Using \cref{eq_K2S,eq_K2S_reflection}, we can rewrite $C^{=}$ and $C^{\times}$ as
    \begin{equation*}
        C^{=}(k_1,k,k_3)=C_0\,\left|\Gamma\left(a+\frac12+ik\right)\right|^2G_{\eta}(k,k_1)G_{\tilde\eta}(k,k_3)\mathcal S_n(k^2;\eta\pm ik_1,a+\frac12)\mathcal S_{\tilde n}(k^2;\tilde{\eta}\pm ik_3,a+\frac12),
    \end{equation*}
    and
    \begin{equation*}
        C^{\times}(k_1,k_2,k_3)=C_0\,G_{\tilde\eta}(k_1,k_2)G_{\eta}(k_2,k_3)\Lambda(k_2)\mathcal S_n(k_3^2;\eta\pm ik_2,a+\tilde\eta+\tilde n+\frac12)\mathcal S_{\tilde n}(k_1^2;\tilde{\eta}\pm ik_2,a+\eta+n+\frac12).
    \end{equation*}
Since $C_0$ does not depend on $k$, the proposition is equivalent to the following identity:
    \begin{equation}\label{eq_prop_kernel_temp1}
    \begin{split}
        &\int_0^{\infty}k\sinh(2\pi k)\,\left|\Gamma\left(a+\frac12+ik\right)\right|^2G_{\eta}(k,k_1)G_{\tilde\eta}(k,k_3)\\
        &\quad\times\mathcal S_n(k^2;\eta\pm ik_1,a+\frac12)\mathcal S_{\tilde n}(k^2;\tilde{\eta}\pm ik_3,a+\frac12) \mathrm{F}(k,k_2)\,\mathrm{d} k\\
        =&k_2\sinh(2\pi k_2)G_{\tilde\eta}(k_1,k_2)G_{\eta}(k_2,k_3)\Lambda(k_2)\mathcal S_n(k_3^2;\eta\pm ik_2,a+\tilde\eta+\tilde n+\frac12)\mathcal S_{\tilde n}(k_1^2;\tilde{\eta}\pm ik_2,a+\eta+n+\frac12).
    \end{split}
    \end{equation}
 Now let us focus on its proof. Following the convention of \cite[Section~5.1]{groenevelt2006wilson}, define the Wilson polynomial
    \begin{equation*}
        W_n(x;a_1,\dots,a_4):=(a_1+a_2)_n(a_1+a_3)_n(a_1+a_4)_n\,{}_4F_3\left(
\begin{matrix}
-n,\quad
n-1+\sum_{j=1}^4a_j,\quad
a_1+ix,\quad a_1-ix
\\
a_1+a_2,\quad
a_1+a_3, \quad a_1+a_4
\end{matrix}
;1
\right),
    \end{equation*}
    which is symmetric in $a_1,\cdots, a_4$ (\cite[Theorem~3.3.3]{AAR99} and \cite[Section~5.1]{groenevelt2006wilson}) and the  ${}_4F_3$ term terminates. Again we write $W_n(x;a_1,a_2,\eta\pm ik)$ for $W_n(x;a_1,a_2,\eta+ik,\eta-ik)$. 
    
    Using \cite[Theorem~7.8]{groenevelt2006wilson} (check \cite[Lemma~5.3(i) and eq.~(4.6)]{groenevelt2006wilson} for definitions, also check \cref{remark_different_Wilson_function}), for $a'\in(-a-\frac12,a+\frac32)$
    \begin{equation}\label{eq_prop_kernel_temp2}
        \begin{split}
            \int_0^{\infty}&k\sinh(2\pi k)\,\left|\Gamma\left(a+\frac12+ik\right)\right|^2G_{\eta}(k,k_1)G_{\tilde\eta}(k,k_3)\times\\ 
&W_n(k;a',a+\frac12,\eta\pm ik_1)W_{\tilde n}(k;1-a',a+\frac12,\tilde{\eta}\pm ik_3) \mathrm{F}(k,k_2)\,\mathrm{d} k\\
        =k_2&\,\sinh(2\pi k_2)G_{\tilde\eta}(k_1,k_2)G_{\eta}(k_2,k_3)\Lambda(k_2)\times\\ 
& W_n(k_3;a'-\tilde \eta-\tilde n,a+\tilde\eta+\tilde n+\frac12,\eta\pm ik_2)W_{\tilde n}(k_1;1-a'-\eta-n,a+\eta+n+\frac12,\tilde{\eta}\pm ik_2).
        \end{split}
    \end{equation}
    Denote by $[x^n]f(x)$ the coefficient of $x^n$ when $f$ is a finite-degree polynomial. Since $W_n(k;a',a'',\eta\pm ik')$ is a polynomial of degree at most $n$ in $a'$, the limit relation \cite[Section~2.1]{KS98} (after using the symmetry of $W_n$ to put $a'$ in the last slot) gives
    \begin{equation*}
        [a'^n]W_n(k;a',a'',\eta\pm ik')=\mathcal S_n(k^2;\eta\pm ik',a'').
    \end{equation*}
    For a polynomial of degree at most $n$, it is easy to see that $[x^n]f(x+c)=[x^n]f(x),c\in\mathbb R$ and $[x^n]f(1-x)=(-1)^n[x^n]f(x)$. Therefore, we can apply $[a'^{n+\tilde n}]$ to both sides of \cref{eq_prop_kernel_temp2} (the convergence can be argued similarly as below), and we get \cref{eq_prop_kernel_temp1}.

    Finally, we discuss the convergence of the integral. Using \cref{lemma_contour2W} and applying Stirling's formula (\cite[eq.~5.11.9]{DLMF}) several times to $C^=$, we have for some $C,M>0$
    \begin{equation*}
        |\mathrm{F}(k,k_2)|\leq C(1+|k|+|k_2|)^M e^{\pi |k|+2\pi|k_2|},\quad |k\sinh(2\pi k)C^{=}(k_1,k,k_3)|\leq C(1+|k|)^M e^{-3\pi |k|}.
    \end{equation*}
    Hence we finish the proof.
\end{proof}
\begin{remark}\label{remark_different_Wilson_function}
The Wilson function in this paper follows the convention in \cite[eq.~(B.20)]{mertens2017solving}. The Wilson function $\phi_{\lambda}(x)$ defined in \cite[eq.~(3.3)]{groenevelt2003wilson} is related to the one we use by
\begin{equation*}
	\mathbb W(x,y;A,B,C,D)=\phi_{x}(y;A,B,C,1-D).
\end{equation*}
We use \cite[Theorem~7.8]{groenevelt2006wilson} in the proof of \cref{prop_C=Cx_F}, and \cref{tab_dictionary_G06} compares its notation with ours.
\begin{table}[ht]
\centering
\renewcommand{\arraystretch}{1.3}
\begin{tabular}{@{}lccccccccc@{}}
\toprule
\cite[Theorem~7.8]{groenevelt2006wilson} & $\omega$ & $\tau$ & $k_1$ & $\rho$ & $k_4$ & $\zeta$ & $j_1$ & $j_2$ & $k_2,\ k_3$ \\
\midrule
This paper & $k$ & $k_2$ & $\eta$ & $k_1$ & $\tilde\eta$ & $k_3$ & $n$ & $\tilde n$ & $\frac{a+a'+\frac12}{2},\ \frac{a-a'+\frac32}{2}$ \\
\bottomrule
\end{tabular}
\caption{Dictionary between \cite[Theorem~7.8]{groenevelt2006wilson} and our notation.}
\label{tab_dictionary_G06}
\end{table}
Also by \cite[Lemma~5.3(i)]{groenevelt2006wilson},
\begin{equation*}
	\mathbb W(k_2,k;\eta+ik_1,\tilde\eta+ik_3,\tilde\eta-ik_3,\eta-ik_1)=\mathbb W(k_1,k_3;\eta+ik_2,\tilde\eta+ik,\tilde\eta-ik,\eta-ik_2).
\end{equation*}
One can also check that the $B(\omega)$ appearing in \cite[Theorem~7.8]{groenevelt2006wilson} equals
\begin{equation*}
	\frac{\left|\Gamma\left(a+\frac12+ik\right)\right|^2G_{\eta}(k,k_1)G_{\tilde{\eta}}(k,k_3)}{2\pi\Gamma(\pm 2i k)\Lambda(k_2)}.
\end{equation*}
Then the conditions of \cite[Theorem~7.8]{groenevelt2006wilson} are our conditions on $k_1,k_2,k_3,n,\tilde n$, together with $a\mathrel{>}-\frac12,a'\in(-a-\frac12,a+\frac32)$.
\end{remark}

\begin{remark}
\label{remark_liouville_fusion2crossing}
    In fact, the annulus Liouville CFT allows for an alternative route of getting the crossing kernel. Consider $0\leq\tau_1<\cdots<\tau_4<1$ and {$\eta_j>0$}. The Liouville correlations on $\delta^{-1}\mathbb A_\delta$ that we compare are
    \begin{equation*}
    \begin{split}
        L^\times:=\langle V_{{\gamma\eta_1}}(\delta^{-1}\tau_1)V_{{\gamma\eta_2}}(\delta^{-1}\tau_3)V_{{\gamma\eta_3}}(\delta^{-1}\tau_2+i\pi)V_{{\gamma\eta_4}}(\delta^{-1}\tau_4+i\pi)\rangle_{\delta^{-1}\mathbb A_\delta,{\mu^{\mathrm b,\times}}}, \\
        L^=:=\langle V_{{\gamma\eta_1}}(\delta^{-1}\tau_1)V_{{\gamma\eta_2}}(\delta^{-1}\tau_2)V_{{\gamma\eta_3}}(\delta^{-1}\tau_3+i\pi)V_{{\gamma\eta_4}}(\delta^{-1}\tau_4+i\pi)\rangle_{\delta^{-1}\mathbb A_\delta,{\mu^{\mathrm b,=}}},
    \end{split}
    \end{equation*}
    where ${\mu^{\mathrm b,\times}},{\mu^{\mathrm b,=}}$ are defined in \cref{tab:muB}. {In this remark only, we use four boundary cosmological constants $\mu^{\rm b}_1,\mu^{\rm b}_2,\mu^{\rm b}_3,\mu^{\rm b}_4$: on the bottom, $\mu^{\rm b}_1$ is on the arc from $V_{\gamma\eta_1}$ to $V_{\gamma\eta_2}$ and $\mu^{\rm b}_2$ is on the rest; on the top, $\mu^{\rm b}_3$ is on the arc from $V_{\gamma\eta_3}$ to $V_{\gamma\eta_4}$ and $\mu^{\rm b}_4$ is on the rest.}
   \begin{table}[ht]
\centering
\renewcommand{\arraystretch}{1.35}
\begin{tabular}{@{}llcccc@{}}
\toprule
& & $(\delta^{-1}\tau_1,\delta^{-1}\tau_2)$ & $(\delta^{-1}\tau_2,\delta^{-1}\tau_3)$ & $(\delta^{-1}\tau_3,\delta^{-1}\tau_4)$ & $(\delta^{-1}\tau_4,\delta^{-1}(\tau_1+1))$ \\
\midrule
\multirow{2}{*}{${\mu^{\mathrm b,\times}}$}
& {top} ($\operatorname{Im}=\pi$)    & ${\mu^{\rm b}_4}$ & ${\mu^{\rm b}_3}$ & ${\mu^{\rm b}_3}$ & ${\mu^{\rm b}_4}$ \\
& {bottom} ($\operatorname{Im}=0$)   & ${\mu^{\rm b}_1}$ & ${\mu^{\rm b}_1}$ & ${\mu^{\rm b}_2}$ & ${\mu^{\rm b}_2}$ \\
\midrule
\multirow{2}{*}{${\mu^{\mathrm b,=}}$}
& {top} ($\operatorname{Im}=\pi$)    & ${\mu^{\rm b}_4}$ & ${\mu^{\rm b}_4}$ & ${\mu^{\rm b}_3}$ & ${\mu^{\rm b}_4}$ \\
& {bottom} ($\operatorname{Im}=0$)   & ${\mu^{\rm b}_1}$ & ${\mu^{\rm b}_2}$ & ${\mu^{\rm b}_2}$ & ${\mu^{\rm b}_2}$ \\
\bottomrule
\end{tabular}
\caption{Boundary cosmological constants on $\delta^{-1}\mathbb A_\delta$.
Crossed configuration ${\mu^{\mathrm b,\times}}$: $V_{{\gamma\eta_1}}(\delta^{-1}\tau_1)$ and $V_{{\gamma\eta_2}}(\delta^{-1}\tau_3)$ on the bottom, $V_{{\gamma\eta_3}}(\delta^{-1}\tau_2+i\pi)$ and $V_{{\gamma\eta_4}}(\delta^{-1}\tau_4+i\pi)$ on the top.
Non-crossing configuration ${\mu^{\mathrm b,=}}$: $V_{{\gamma\eta_1}}(\delta^{-1}\tau_1)$ and $V_{{\gamma\eta_2}}(\delta^{-1}\tau_2)$ on the bottom, $V_{{\gamma\eta_3}}(\delta^{-1}\tau_3+i\pi)$ and $V_{{\gamma\eta_4}}(\delta^{-1}\tau_4+i\pi)$ on the top.
Intervals are read modulo $\delta^{-1}$. In the $(n,m)$ term of the bilocal expansion, where $\eta_1=\eta_2$ and $\eta_3=\eta_4$, {$\mu^{\rm b}_1=\mu^{\rm b}+\eta_2+n$, $\mu^{\rm b}_2=\mu^{\rm b}$, $\mu^{\rm b}_3=\mu^{\rm b'}+\eta_3+m$ and $\mu^{\rm b}_4=\mu^{\rm b'}$}.}
\label{tab:muB}
\end{table}

The argument of this section extends formally to insertions on both boundaries. It gives
\begin{equation*}
\begin{split}
     L^\times\sim e^{\frac{1}{24\delta}}\gamma^{4}\int_{\mathbb R_+^{4}}&
\widetilde{\mathrm H}^{Q+i\gamma k_4,\gamma\eta_1,Q-i\gamma k_1}_{\mu^{\rm b}_4,\mu^{\rm b}_2,\mu^{\rm b}_1}
\widetilde{\mathrm H}^{Q+i\gamma k_1,\gamma\eta_3,Q-i\gamma k_2}_{\mu^{\rm b}_1,\mu^{\rm b}_4,\mu^{\rm b}_3}\\
&\widetilde{\mathrm H}^{Q+i\gamma k_2,\gamma\eta_2,Q-i\gamma k_3}_{\mu^{\rm b}_3,\mu^{\rm b}_1,\mu^{\rm b}_2}
\widetilde{\mathrm H}^{Q+i\gamma k_3,\gamma\eta_4,Q-i\gamma k_4}_{\mu^{\rm b}_2,\mu^{\rm b}_3,\mu^{\rm b}_4}
\prod_{j=1}^{4}e^{-\frac{\sigma^2\Delta\tau_j}{2}k_j^2}\,\mathrm dk_j,
\end{split}
\end{equation*}
and
\begin{equation*}
\begin{split}
    L^=\sim  e^{\frac{1}{24\delta}}\gamma^{4}\int_{\mathbb R_+^{4}}&
\widetilde{\mathrm H}^{Q+i\gamma k_4,\gamma\eta_1,Q-i\gamma k_1}_{\mu^{\rm b}_4,\mu^{\rm b}_2,\mu^{\rm b}_1}
\widetilde{\mathrm H}^{Q+i\gamma k_1,\gamma\eta_2,Q-i\gamma k_2}_{\mu^{\rm b}_4,\mu^{\rm b}_1,\mu^{\rm b}_2}\\
&\widetilde{\mathrm H}^{Q+i\gamma k_2,\gamma\eta_3,Q-i\gamma k_3}_{\mu^{\rm b}_2,\mu^{\rm b}_4,\mu^{\rm b}_3}
\widetilde{\mathrm H}^{Q+i\gamma k_3,\gamma\eta_4,Q-i\gamma k_4}_{\mu^{\rm b}_2,\mu^{\rm b}_3,\mu^{\rm b}_4}
\prod_{j=1}^{4}e^{-\frac{\sigma^2\Delta\tau_j}{2} k_j^2}\mathrm{d}k_j,
\end{split}
\end{equation*}
where $\sim$ hides a factor that is the same for $L^\times$ and $L^=$.
The factors with $j=1,4$ coincide in both integrands, so we compare the factors with $j=2,3$. Specifically, let
\begin{equation*}
    \begin{split}        C_{{\mathrm{Liouville}}}^\times(k_1,k_2,k_3):=\widetilde{\mathrm{H}}^{Q+i\gamma k_{1},\gamma\eta_3,Q-i\gamma k_{2}}_{\mu^{\rm b}_1,\mu^{\rm b}_4,\mu^{\rm b}_3}\widetilde{\mathrm{H}}^{Q+i\gamma k_{2},\gamma\eta_2,Q-i\gamma k_{3}}_{\mu^{\rm b}_3,\mu^{\rm b}_1,\mu^{\rm b}_2},\\
        C_{{\mathrm{Liouville}}}^=(k_1,k_2,k_3):= \widetilde{\mathrm{H}}^{Q+i\gamma k_{1},\gamma\eta_2,Q-i\gamma k_{2}}_{\mu^{\rm b}_4,\mu^{\rm b}_1,\mu^{\rm b}_2}\widetilde{\mathrm{H}}^{Q+i\gamma k_{2},\gamma\eta_3,Q-i\gamma k_{3}}_{\mu^{\rm b}_2,\mu^{\rm b}_4,\mu^{\rm b}_3}.
    \end{split}
\end{equation*}
\begin{figure}[ht]
\centering
\begin{tikzpicture}[x=1cm,y=1cm,every node/.style={font=\small}]
  \node at (2.8,2.75) {$C_{{\mathrm{Liouville}}}^{=}(k_1,k,k_3)$};
  \draw[thick] (0,0) -- (5.6,0);
  \draw[thick] (0,2) -- (5.6,2);
  \draw[densely dotted] (0,0) -- (0,2);
  \draw[densely dotted] (5.6,0) -- (5.6,2);
  \draw[dashed] (2.8,0) -- (2.8,2);
  \node at (1.4,0) {$\times$};
  \node[above,fill=white,inner sep=1pt] at (1.4,0.05) {${V_{\gamma\eta_2}(\delta^{-1}\tau_2)}$};
  \node at (4.2,2) {$\times$};
  \node[below,fill=white,inner sep=1pt] at (4.2,1.95) {${V_{\gamma\eta_3}(\delta^{-1}\tau_3+i\pi)}$};
  \node[below] at (0.7,0) {$\mu^{\rm b}_1$};
  \node[below] at (3.5,0) {$\mu^{\rm b}_2$};
  \node[above] at (2.1,2) {$\mu^{\rm b}_4$};
  \node[above] at (4.9,2) {$\mu^{\rm b}_3$};
  \node[left] at (0,1) {$k_1$};
  \node[right] at (5.6,1) {$k_3$};
  \node[fill=white,inner sep=1pt] at (2.8,1) {$k$};
\end{tikzpicture}
\qquad\qquad
\begin{tikzpicture}[x=1cm,y=1cm,every node/.style={font=\small}]
  \node at (2.8,2.75) {$C_{{\mathrm{Liouville}}}^{\times}(k_1,k_2,k_3)$};
  \draw[thick] (0,0) -- (5.6,0);
  \draw[thick] (0,2) -- (5.6,2);
  \draw[densely dotted] (0,0) -- (0,2);
  \draw[densely dotted] (5.6,0) -- (5.6,2);
  \draw[dashed] (2.8,0) -- (2.8,2);
  \node at (1.4,2) {$\times$};
  \node[below,fill=white,inner sep=1pt] at (1.4,1.95) {${V_{\gamma\eta_3}(\delta^{-1}\tau_2+i\pi)}$};
  \node at (4.2,0) {$\times$};
  \node[above,fill=white,inner sep=1pt] at (4.2,0.05) {${V_{\gamma\eta_2}(\delta^{-1}\tau_3)}$};
  \node[below] at (2.1,0) {$\mu^{\rm b}_1$};
  \node[below] at (4.9,0) {$\mu^{\rm b}_2$};
  \node[above] at (0.7,2) {$\mu^{\rm b}_4$};
  \node[above] at (3.5,2) {$\mu^{\rm b}_3$};
  \node[left] at (0,1) {$k_1$};
  \node[right] at (5.6,1) {$k_3$};
  \node[fill=white,inner sep=1pt] at (2.8,1) {$k_2$};
\end{tikzpicture}
\caption{The part of the cylinder between the states $k_1$ (incoming, $Q+i\gamma k_1$) and $k_3$ (outgoing, $Q-i\gamma k_3$). Left: $C_{{\mathrm{Liouville}}}^{=}$, where ${\gamma\eta_2}$ (bottom) acts before ${\gamma\eta_3}$ (top) and the middle state is $k$. Right: $C_{{\mathrm{Liouville}}}^{\times}$, where ${\gamma\eta_3}$ acts before ${\gamma\eta_2}$ and the middle state is $k_2$.}
\label{fig_Ceq_Cx}
\end{figure}
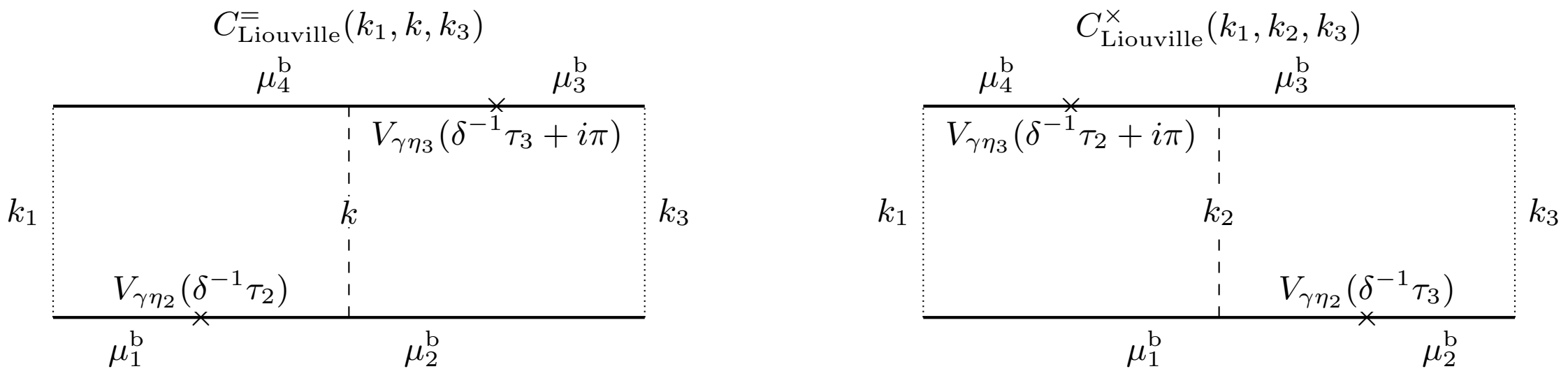
Then by \cite[eq.~(21)]{ponsot2002boundary} (see also \cite{ghosal2026analyticity} for the probabilistic approach)
\begin{equation*}
    C_{{\mathrm{Liouville}}}^\times(k_1,k_2,k_3)=\frac{\gamma}{2}\int_0^{\infty}C_{{\mathrm{Liouville}}}^=(k_1,k,k_3)\, F^{(\frac{\gamma}{2})}_{\frac{Q}{2}+\frac{i\gamma k}{2},\frac{Q}{2}+\frac{i\gamma k_2}{2}}\left[\begin{array}{cc}
      \frac{Q}{2}+\frac{i\gamma k_3}{2}   & \frac{{\gamma\eta_2}}{2} \\
      Q-\frac{{\gamma\eta_3}}{2}   &  \frac{Q}{2}+\frac{i\gamma k_1}{2}
    \end{array}\right]\,\mathrm{d} k,
\end{equation*}
where $F^{(\frac{\gamma}{2})}$ is the Ponsot--Teschner fusion kernel. This suggests that the crossing kernel can be obtained from this identity in the limit $\gamma\to0$.
\end{remark}
\section{Bilocal correlation functions}
{In this section, we compute bilocal correlation functions of the Virasoro orbital measure, first for non-crossing bilocals in \cref{prop_noncrossing}, and then for two crossing bilocals in {\cref{thm_intro_crossing}}.}

{Both proofs rest on two properties of $\mathcal V$. First, summing the expansion of one bilocal collapses its two vertices: by \cref{lemma_kernel_norm_trace} items 1 and 3, $\sum_n\frac{(2\eta)_n}{n!}\mathcal V^{(\eta)}_{b,b+\eta+n}(k,k')\,\mathcal V^{(\eta)}_{b+\eta+n,b}(k',k'')$ acts as the multiplication by $\frac{2\pi^2\Gamma(\eta\pm ik\pm ik')}{\Gamma(2\eta)}$. In short, this is a consequence of \cite[eq.~(9.3.2)]{KLS10}{.} This is where the vertex factors in \cref{prop_noncrossing} and {\cref{thm_intro_crossing}} come from. Summing the bilocals one at a time, from the innermost to the outermost, every bilocal collapses in this way, and in the end only the vertex of the auxiliary insertion at $\tau_0$ remains. 
 
 Second, this vertex enters only through its diagonal $\mathcal V^{(\eta_0)}_{a,a}(k,k)$, and a diagonal kernel is what we need to invert the Laplace transform in $a$: by \cref{lemma_diagonal_K}, $\mathcal V^{(\eta_0)}_{a,a}(k,k)\,2k\sinh(2\pi k)$ is a Laplace transform in $a$, and the inverse transform tends to $\pi\frac{\cos(k\ell)}{\sinh(\ell/2)}$ as $\eta_0\downarrow0$ (see the remark below for the choice of $\tau_0$). For crossing bilocals we also need \cref{prop_C=Cx_F}, which turns two crossed vertices into non-crossed ones.}

{Set $\nu(\mathrm dk):=2k\sinh(2\pi k)\,\mathrm dk$. 
}
\begin{remark}

\begin{enumerate}
    \item Summing the bilocal expansion in \cref{eq_correspondence} gives $\int_0^\infty e^{-(\mu^{\mathrm b}+\mu^{\mathrm b'})\ell}\langle\prod_j\mathcal O_{i\ell/2}(f;s_j,t_j)^{2\eta_j}\rangle^{\mathrm{VO}}_{i\ell/2}\frac{\mathrm d\ell}{\ell}$, which diverges. So in the proofs we first add an auxiliary insertion $V_{\gamma\eta_0}(0)$ on an arc outside all bilocals, and finally send $\eta_0\to0$. When the bilocals cover the whole circle there is no such arc, and our method does not apply. For the Schwarzian field theory ($\alpha=\pi$) this is not a restriction: the symmetry $\mathcal O_\pi(f;t,s+1)=\mathcal O_\pi(f;s,t)$ lets one replace a bilocal by the complementary arc. For $\alpha=i\ell/2$ there is no such symmetry, since $\sinh(\frac\ell2(1-x))\neq\sinh(\frac\ell2x)$.
    \item For $\alpha=\pi$, the non-crossing case is proved in \cite[Theorem~1]{losev2024correlation}. Our results concern $\alpha=i\ell/2$, where the outer region carries $\cos(k\ell)\,\mathrm dk$ instead \cite{mertens2019defects}, and the crossed case, which is left open in \cite{losev2024correlation}.
\end{enumerate}
\end{remark}
\begin{prop}\label{prop_noncrossing}
    Let $0\mathrel{{<}}s_j<t_j<1$ and $\eta_j>0$, $j=1,\dots,N$, with pairwise distinct endpoints, such that any two intervals $(s_j,t_j)$ are either disjoint or nested. Given $k_0,k_1,\dots,k_N\geq0$, let $k(\tau):=k_j$ if $(s_j,t_j)$ is the smallest interval containing $\tau$, and $k(\tau):=k_0$ if $\tau$ lies in no interval. Then for every $\ell>0$,
    \begin{equation*}
    \begin{split}
        \Big\langle\prod_{j}\mathcal O_{i\ell/2}(f;s_j,t_j)^{2\eta_j}\Big\rangle^{\mathrm{VO}}_{{i\ell/2}}=\frac{\sigma}{\sqrt{2\pi}}\frac{\ell}{\sinh(\ell/2)}\prod_j\frac{(\sigma^2/2)^{2\eta_j}}{2\pi^2\Gamma(2\eta_j)}\int_{\mathbb R_+^{N+1}}&\cos(k_0\ell)\,e^{-\frac{\sigma^2}{2}\int_0^1k(\tau)^2\mathrm d\tau}\\
        &\prod_j\Gamma\big(\eta_j\pm ik(s_j^-)\pm ik(s_j^+)\big)\,\nu(\mathrm dk_j)\,\mathrm dk_0.
    \end{split}
    \end{equation*}
\end{prop}
\begin{proof}
{{Set $\tau_0:=0$} and {fix} $\eta_0\in(0,\frac12]$. Order the endpoints $\{s_j,t_j\}_j$ as $\tau_1<\cdots<\tau_{2N}$. As in \cref{thm_intro_bootstrap}, set $\tau_{2N+1}:=1$ and $\Delta\tau_j:=\tau_{j+1}-\tau_j$ for $j=0,\dots,2N$. Set also $\Delta\tau_{-1}:=\Delta\tau_{2N}$. Denote by $\eta(\tau)$ the charge at an insertion point $\tau$, i.e. $\eta(\tau_0):=\eta_0$ and $\eta(s_j)=\eta(t_j):=\eta_j$.}
First, by the definitions of {the bilocal \cref{eq_defn_bilocal}} and {the orbital measure \cref{eq_defn_orbital_measure}}, we have
   \begin{equation*}
       \langle\prod_{{j=1}}^{{N}} \mathcal O_{i\ell/2}(f;s_j,t_j)^{2{\eta_j}}f'(\tau_0)^{\eta_0}\rangle^{\mathrm{VO}}_{{i\ell/2}}\leq  e^{-\ell^2/(2\sigma^2)}\mathbb E[e^{(1+4\sum_{{j=1}}^{{N}}{\eta_j})\sigma(\max B-\min B)}]\prod_{{j=1}}^{{N}}(t_j-s_j)^{-2{\eta_j}}.
   \end{equation*}
   Thus, for every $a>0$,
   \begin{equation}\label{eq_defn_Ieta_a}
       I_{\eta_0}(a):=\int_0^{\infty} e^{-a\ell} \ell^{\eta_0-1} \langle\prod_{{j=1}}^{{N}} \mathcal O_{i\ell/2}(f;s_j,t_j)^{2{\eta_j}}f'(\tau_0)^{\eta_0}\rangle^{\mathrm{VO}}_{{i\ell/2}}\,\mathrm{d}\ell
   \end{equation}
   is finite. Using bilocal expansion, i.e.
   \begin{equation*}
       \mathcal O_{i\ell/2}(f;s,t)^{2{\eta}}=\ell^{2{\eta} }(f'(s)f'(t))^{{\eta}}\sum_{n\geq0}\frac{(2{\eta})_n}{n!}e^{-({\eta}+n)\ell \int_s^t\mathrm{d}f},
   \end{equation*}
   we have
   \begin{equation*}
       I_{\eta_0}(a)=\sum_{\boldsymbol{n}\in\mathbb N^{N}}\prod_{j=1}^{N}\frac{(2{\eta_j})_{n_j}}{n_j!}I(a+{\mu_{\boldsymbol{n}}}),\quad {\mu_{\boldsymbol{n}}}(\tau):=\sum_{j:\tau\in(s_j,t_j)}({\eta_j}+n_j).
   \end{equation*}
{Here{, we apply \cref{thm_intro_path} with $F(\rho):=\exp\{-\int\mu_{\boldsymbol n}\,\mathrm d\rho\}$ and with constants $\mu^{\mathrm b},\mu^{\mathrm b'}>0$ such that $\mu^{\mathrm b}+\mu^{\mathrm b'}=a$. This $F$ is bounded by $1$. Since $\mu_{\boldsymbol n}$ is piecewise constant, $F$ is weakly continuous at every measure without atoms. Then the left-hand side of \cref{eq_correspondence} is the Liouville correlation function with the piecewise constant boundary cosmological constant $\mu^{\mathrm b}+\mu_{\boldsymbol n}$ on $\mathbb T_0$. Hence}, by {\cref{thm_intro_bootstrap}} and $\frac{\gamma}{2C_\delta}=\frac{\sigma}{\sqrt{2\pi}}e^{-\frac1{24\delta}}(1+o(1))$, which follows from \cref{eq_defn_det},}
    \begin{equation*}
    \begin{split}   I(a+\mu_{\boldsymbol{n}}):= &\int_0^{\infty} \ell^{\sum_{{j=0}}^{{2N}}\eta(\tau_j)-1}\Big\langle\prod_{{j=0}}^{{2N}}f'(\tau_j)^{\eta(\tau_j)}e^{-\ell\int_0^1(a+\mu_{\boldsymbol{n}})\, \mathrm{d}f}\Big\rangle^{\mathrm{VO}}_{{i\ell/2}}\,\mathrm{d}\ell\\
        =& C_{\eta_0}\int_{\mathbb R_+^{2N+1}}\prod_{{j=0}}^{{2N}}e^{-\frac{\sigma^2\Delta\tau_j}{2} k_j^2}\mathcal V^{(\eta(\tau_j))}_{a+\mu_{\boldsymbol{n}}(\tau_j^-),a+\mu_{\boldsymbol{n}}(\tau_j^+)}(k_{j-1},k_j)\,\nu(\mathrm{d}k_j),
    \end{split}
    \end{equation*}
where $k_{-1}:=k_{2N}$ and
\begin{equation*}
	 C_{\eta_0}:=\sqrt{2\pi}\,\sigma\left(\frac{\sigma^2}{2}\right)^{\sum_{{j=0}}^{{2N}}\eta(\tau_j)}{(2\pi^2)^{-(2N+1)}}.
\end{equation*}
{Recall $\mathcal V^{(\eta)}_{u,v}$ from \cref{eq_defn_V}.} 

  Let us consider the Hilbert space $\mathcal H:=L^2(\mathbb R_+,\nu)$. {Define the operator $\mathcal B_{\tau_j}$ on $\mathcal H$ as the integral operator with respect to $\nu$, acting on the incoming variable, with kernel}
  \begin{equation*}
      {\mathcal B_{\tau_j}}(k,k'):=e^{-\frac{\sigma^2\Delta\tau_{j-1}}{4} k^2}e^{-\frac{\sigma^2\Delta\tau_j}{4} k'^2}\mathcal V_{{a+\mu_{\boldsymbol{n}}(\tau^-_j),a+\mu_{\boldsymbol{n}}(\tau^+_j)}}^{({{\eta(\tau_j)}})}(k,k').
  \end{equation*}
According to \cref{lemma_kernel_norm_trace} item 2, ${\mathcal B_{\tau_j}}$ is trace class. Therefore,
\begin{equation*}      I(a+{\mu_{\boldsymbol{n}}})= C_{\eta_0}\,\mathrm{Tr}\Big({\prod_{l=1}^{2N}\mathcal B_{\tau_l}\,\mathcal B_{\tau_0}}\Big).
\end{equation*}
{As in \cref{eq_corr_as_trace}, a product of operators is ordered by decreasing index, i.e. $\prod_{l=m}^nA_l:=A_nA_{n-1}\cdots A_m$, and an empty product is $1$. We may relabel the bilocals by increasing length $t_j-s_j$, so that every bilocal inside $(s_j,t_j)$ has an index smaller than $j$. Set $\mathcal B^{(0)}_\tau:=\mathcal B_\tau$. For $j\geq1$, write $s_j=\tau_p$, $t_j=\tau_q$, and define
\begin{equation*}
\mathcal B^{(j)}_\tau:=\begin{cases}\mathcal B^{(j-1)}_\tau, & \tau\notin[s_j,t_j],\\ 1, & \tau\in(s_j,t_j],\end{cases}
\end{equation*}
and let $\mathcal B^{(j)}_{s_j}$ be the multiplication (as a function of $k$) by
\begin{equation*}
e^{-\frac{\sigma^2(\Delta\tau_{p-1}+\Delta\tau_q)}{4}k^2}\int_0^\infty\frac{2\pi^2\,\Gamma(\eta_j\pm ik\pm ik')}{\Gamma(2\eta_j)}\,e^{-\frac{\sigma^2(\Delta\tau_p+\Delta\tau_{q-1})}{4}k'^2}\Big(\prod_{l=p+1}^{q-1}\mathcal B^{(j-1)}_{\tau_l}\Big)(k')\,\nu(\mathrm dk').
\end{equation*}}{By Stirling's formula \cref{eq_stirling} and induction, $|\mathcal B^{(j)}_{s_j}(k)|\leq Ce^{-ck^2}$.}

Now we claim that, for $j=0,\dots,N$,
 \begin{equation*}
	\sum_{n_1,\dots,n_j\geq0}\prod_{l=1}^j\frac{(2\eta_l)_{n_l}}{n_l!}I(a+\mu_{\boldsymbol n})=C_{\eta_0}\,\mathrm{Tr}\Big({\prod_{l=1}^{2N}\mathcal B^{(j)}_{\tau_l}\,\mathcal B_{\tau_0}}\Big).
\end{equation*}
{For $j=0$ this is the definition of $I(a+\mu_{\boldsymbol n})$. Now assume it for $j-1$, and fix $n_{j+1},\dots,n_N$. Let $b:=a+\mu_{\boldsymbol{n}}(s_j^-)$. Since the intervals are disjoint or nested, $b=a+\mu_{\boldsymbol{n}}(t_j^+)$, and $b$ does not depend on $n_1,\cdots,n_j$. {By the definition of $\mathcal B_\tau$, the vertex at $s_j$ is $\mathcal V^{(\eta_j)}_{b,b+\eta_j+n_j}$ and the vertex at $t_j$ is $\mathcal V^{(\eta_j)}_{b+\eta_j+n_j,b}$. Since $\mathcal B^{(j-1)}_{s_j}=\mathcal B_{s_j}$, $\mathcal B^{(j-1)}_{t_j}=\mathcal B_{t_j}$, we have
\begin{equation*}
\begin{split}
&\Big(\prod_{l=p}^{q}\mathcal B^{(j-1)}_{\tau_l}\Big)(k,k'')=e^{-\frac{\sigma^2\Delta\tau_{p-1}}{4}k^2}\\
&\quad\times\Big[\int_0^\infty\mathcal V^{(\eta_j)}_{b,b+\eta_j+n_j}(k,k')\,e^{-\frac{\sigma^2(\Delta\tau_p+\Delta\tau_{q-1})}{4}k'^2}\Big(\prod_{l=p+1}^{q-1}\mathcal B^{(j-1)}_{\tau_l}\Big)(k')\,\mathcal V^{(\eta_j)}_{b+\eta_j+n_j,b}(k',k'')\,\nu(\mathrm dk')\Big]e^{-\frac{\sigma^2\Delta\tau_q}{4}k''^2}.
\end{split}
\end{equation*}
{We claim that
\begin{equation*}
\sum_{n_j\geq0}\frac{(2\eta_j)_{n_j}}{n_j!}\,\mathrm{Tr}\Big(\prod_{l=1}^{2N}\mathcal B^{(j-1)}_{\tau_l}\,\mathcal B_{\tau_0}\Big)=\mathrm{Tr}\Big(\mathcal T\int_0^\infty A(k')\,h(k')\,\nu(\mathrm dk')\Big),
\end{equation*}
where $A(k')$ is the multiplication by $\frac{2\pi^2\,\Gamma(\eta_j\pm ik\pm ik')}{\Gamma(2\eta_j)}$,
\begin{equation*}
\mathcal T:=e^{-\frac{\sigma^2\Delta\tau_{p-1}}{4}k^2}\Big(\prod_{l=1}^{p-1}\mathcal B^{(j-1)}_{\tau_l}\Big)\,\mathcal B_{\tau_0}\Big(\prod_{l=q+1}^{2N}\mathcal B^{(j-1)}_{\tau_l}\Big)\,e^{-\frac{\sigma^2\Delta\tau_q}{4}k^2},
\end{equation*}
and
\begin{equation*}
h(k'):=e^{-\frac{\sigma^2(\Delta\tau_p+\Delta\tau_{q-1})}{4}k'^2}\Big(\prod_{l=p+1}^{q-1}\mathcal B^{(j-1)}_{\tau_l}\Big)(k').
\end{equation*}
Indeed, $\mathcal T$ is trace class since it contains $\mathcal B_{\tau_0}$ (\cref{lemma_kernel_norm_trace} item 2) and $\int_0^\infty|h|\,\mathrm d\nu<\infty$ since the $\mathcal B^{(j-1)}_\tau$, $\tau\in(s_j,t_j)$, are bounded multiplications. Then \cref{lemma_kernel_norm_trace} item 3} and item 1 give the claim.

Finally, by the definition of $\mathcal B^{(j)}$, $e^{-\frac{\sigma^2(\Delta\tau_{p-1}+\Delta\tau_q)}{4}k^2}\int_0^\infty A(k')\,h(k')\,\nu(\mathrm dk')=\mathcal B^{(j)}_{s_j}$, and $\mathcal B^{(j)}_\tau=1$ for $\tau\in(s_j,t_j]$. So the right-hand side of the claim is $\mathrm{Tr}\big(\prod_{l=1}^{2N}\mathcal B^{(j)}_{\tau_l}\,\mathcal B_{\tau_0}\big)$, which is the claim for $j$.}
Since all terms are non-negative, summing over $n_1,\dots,n_N$ in this order gives the full sum by Tonelli's theorem. For $j=N$, only $\mathcal B_{\tau_0}$ and the multiplications $\mathcal B^{(N)}_{s_l}$ of the outermost bilocals remain in the trace. Computing this trace by \cref{lemma_kernel_norm_trace} item 2 and unfolding the recursion, we get}
\begin{equation}\label{eq_formula_temp1}
\begin{split}
     I_{\eta_0}(a)=C_{\eta_0}\int_{\mathbb R_+^{N+1}}&\mathcal V_{a,a}^{(\eta_0)}(k_0,k_0)\,e^{-\frac{\sigma^2}{2}\int_0^1k(\tau)^2\mathrm d\tau}\\
     &\prod_{j=1}^N\frac{2\pi^2\,\Gamma\big(\eta_j\pm ik(s_j^-)\pm ik(s_j^+)\big)}{\Gamma(2\eta_j)}\,\nu(\mathrm dk_j)\,\nu(\mathrm{d}k_{0}).
\end{split}
\end{equation}
{By the definition of $I_{\eta_0}(a)$ \cref{eq_defn_Ieta_a}, the left-hand side of \cref{eq_formula_temp1} is the Laplace transform in $a$ of the continuous function $\ell\mapsto\ell^{\eta_0-1}\langle\prod_{j=1}^N\mathcal O_{i\ell/2}(f;s_j,t_j)^{2\eta_j}f'(\tau_0)^{\eta_0}\rangle^{\mathrm{VO}}_{{i\ell/2}}$. On the other hand, the function of $k_0$
\begin{equation*}
    \int_{\mathbb R_+^N}e^{-\frac{\sigma^2}{2}\int_0^1k(\tau)^2\mathrm d\tau}\prod_{j=1}^N\frac{2\pi^2\,\Gamma\big(\eta_j\pm ik(s_j^-)\pm ik(s_j^+)\big)}{\Gamma(2\eta_j)}\,\nu(\mathrm dk_j)
\end{equation*}
satisfies the assumption of \cref{lemma_diagonal_K}, because of the Gaussian factor in $k_0$. Finally, we finish the proof by \cref{lemma_diagonal_K}{, letting $\eta_0\downarrow0$ by dominated convergence with the first bound of this proof}. }
\end{proof}
\begin{proof}[{Proof of \cref{thm_intro_crossing}}]
{The idea is to use \cref{prop_C=Cx_F} to replace the two crossed vertices at $s_2,t_1$ by non-crossed ones, so that the sums over $n_1,n_2$ can be computed as in the proof of \cref{prop_noncrossing}.

{With $\tau_0=0$, fix} $\eta_0\in(0,\frac12]$, and keep the notation of the proof of \cref{prop_noncrossing} with $N=2$. So $(\tau_1,\tau_2,\tau_3,\tau_4)=(s_1,s_2,t_1,t_2)$, $\Delta\tau_l:=\tau_{l+1}-\tau_l$ for $l=1,2,3$, {$\Delta\tau_4:=1-\tau_4$} and {$\Delta\tau_0:=\tau_1$}. Then
\begin{equation*}
I_{\eta_0}(a)=C_{\eta_0}\sum_{n_1,n_2\geq0}\frac{(2\eta_1)_{n_1}(2\eta_2)_{n_2}}{n_1!\,n_2!}\,\mathrm{Tr}\Big(\prod_{l=1}^4\mathcal B_{\tau_l}\,\mathcal B_{\tau_0}\Big),
\end{equation*}
where the level $a+\mu_{\boldsymbol n}$ is $a+\eta_1+n_1$ on $(\tau_1,\tau_2)$, $a+\eta_1+n_1+\eta_2+n_2$ on $(\tau_2,\tau_3)$, $a+\eta_2+n_2$ on $(\tau_3,\tau_4)$, and $a$ elsewhere. Since all terms are non-negative, the sum is the limit of its partial sums over $n_1,n_2\leq n$ as $n\to\infty$.

First, by the definition of $\mathcal B_\tau$,
\begin{equation*}
\begin{split}
\big(\mathcal B_{\tau_3}\mathcal B_{\tau_2}\big)(k_1,k_3)=e^{-\frac{\sigma^2(\Delta\tau_1k_1^2+\Delta\tau_3k_3^2)}{4}}\int_0^\infty&\mathcal V^{(\eta_2)}_{a+\eta_1+n_1,\,a+\eta_1+n_1+\eta_2+n_2}(k_1,k_2)\\
&\mathcal V^{(\eta_1)}_{a+\eta_1+n_1+\eta_2+n_2,\,a+\eta_2+n_2}(k_2,k_3)\,e^{-\frac{\sigma^2\Delta\tau_2}{2}k_2^2}\,\nu(\mathrm dk_2).
\end{split}
\end{equation*}
By \cref{prop_C=Cx_F}, with $\mathrm F^{\eta_1,\eta_2}$ as in \cref{eq_defn_F}, the two vertices times $\nu(\mathrm dk_2)$ are equal to
\begin{equation*}
\int_0^\infty\mathcal V^{(\eta_1)}_{a+\eta_1+n_1,a}(k_1,k)\,\mathcal V^{(\eta_2)}_{a,a+\eta_2+n_2}(k,k_3)\,\mathrm F^{\eta_1,\eta_2}(k,k_2;k_1,k_3)\,\nu(\mathrm dk)\,\mathrm dk_2.
\end{equation*}
Hence by the bound in \cref{prop_C=Cx_F} and Fubini's theorem,
\begin{equation}\label{eq_B2B3_crossing}
\big(\mathcal B_{\tau_3}\mathcal B_{\tau_2}\big)(k_1,k_3)=e^{-\frac{\sigma^2(\Delta\tau_1k_1^2+\Delta\tau_3k_3^2)}{4}}\int_0^\infty\mathcal V^{(\eta_1)}_{a+\eta_1+n_1,a}(k_1,k)\,\mathcal V^{(\eta_2)}_{a,a+\eta_2+n_2}(k,k_3)\,T_1(k;k_1,k_3)\,\nu(\mathrm dk),
\end{equation}
where
\begin{equation*}
T_1(k;k_1,k_3):=\int_0^\infty\mathrm F^{\eta_1,\eta_2}(k,k_2;k_1,k_3)\,e^{-\frac{\sigma^2\Delta\tau_2}{2}k_2^2}\,\mathrm dk_2.
\end{equation*}
By \cref{eq_defn_F}, $T_1$ does not depend on $a$, $n_1$ or $n_2$. By \cref{lemma_contour2W}, $|T_1(k;k_1,k_3)|\leq C(1+k+k_1+k_3)^Me^{\pi k}$.

Next, we put this back into the trace. Write $\mathbf k=(k_1,k_3)$ and $h(\mathbf k):=e^{-\frac{\sigma^2(\Delta\tau_1k_1^2+\Delta\tau_3k_3^2)}{2}}$. We stress that $\mathbf k$ is always the parameter of the following operators. Let $A_1(\mathbf k)$ and $A_2(\mathbf k)$ be the multiplications by $\frac{2\pi^2\Gamma(\eta_1\pm ik\pm ik_1)}{\Gamma(2\eta_1)}$ and $\frac{2\pi^2\Gamma(\eta_2\pm ik\pm ik_3)}{\Gamma(2\eta_2)}$. For $n\geq0$, let $A_{1,n}(\mathbf k)$ and $A_{2,n}(\mathbf k)$ be the operators with kernels
\begin{equation*}
\sum_{n_1=0}^{n}\frac{(2\eta_1)_{n_1}}{n_1!}\,\mathcal V^{(\eta_1)}_{a,a+\eta_1+n_1}(k,k_1)\,\mathcal V^{(\eta_1)}_{a+\eta_1+n_1,a}(k_1,k'),\qquad\sum_{n_2=0}^{n}\frac{(2\eta_2)_{n_2}}{n_2!}\,\mathcal V^{(\eta_2)}_{a,a+\eta_2+n_2}(k,k_3)\,\mathcal V^{(\eta_2)}_{a+\eta_2+n_2,a}(k_3,k').
\end{equation*}
By \cref{lemma_kernel_norm_trace} item 3, $A_{j,n}=A_j^{1/2}\Pi_{j,n}A_j^{1/2}$ for $j=1,2$, where $\Pi_{j,n}$ is an orthogonal projection and $\Pi_{j,n}\to1$ strongly as $n\to\infty$. By the definitions of $\mathcal B_{\tau_1}$ and $\mathcal B_{\tau_4}$, and by \cref{eq_B2B3_crossing},
\begin{equation*}
\sum_{n_1,n_2\leq n}\frac{(2\eta_1)_{n_1}(2\eta_2)_{n_2}}{n_1!\,n_2!}\prod_{l=1}^4\mathcal B_{\tau_l}=e^{-\frac{\sigma^2\Delta\tau_4}{4}k^2}\int_{\mathbb R_+^2}A_{2,n}T_1A_{1,n}\,h\,\nu(\mathrm d\mathbf k)\;e^{-\frac{\sigma^2\Delta\tau_0}{4}k^2}.
\end{equation*}
Let $\mathcal T:=e^{-\frac{\sigma^2\Delta\tau_0}{4}k^2}\mathcal B_{\tau_0}e^{-\frac{\sigma^2\Delta\tau_4}{4}k^2}$, which is trace class by \cref{lemma_kernel_norm_trace} item 2. Then
\begin{equation*}
\sum_{n_1,n_2\leq n}\frac{(2\eta_1)_{n_1}(2\eta_2)_{n_2}}{n_1!\,n_2!}\mathrm{Tr}\Big(\prod_{l=1}^4\mathcal B_{\tau_l}\,\mathcal B_{\tau_0}\Big)=\mathrm{Tr}\Big(\mathcal T\int_{\mathbb R_+^2}{A_{2,n}T_1A_{1,n}}\,h\,\nu(\mathrm d\mathbf k)\Big).
\end{equation*}

Now we check the assumption of \cref{lemma_kernel_norm_trace} item 1. By \cref{eq_stirling}, $\Gamma(\eta_1\pm ik\pm ik_1)\leq C(1+k+k_1)^Me^{-2\pi k}$, and similarly for $\Gamma(\eta_2\pm ik\pm ik_3)$. Together with the bound on $T_1$, we get
\begin{equation*}
\big\|A_2^{1/2}T_1A_1^{1/2}\big\|\leq C\sup_{k\geq0}(1+k+k_1+k_3)^Me^{-\pi k}\leq C(1+k_1+k_3)^M,
\end{equation*}
which is integrable against $h(\mathbf k)\,\nu(\mathrm d\mathbf k)$. Hence item 1 applies, and letting $n\to\infty$,
\begin{equation*}
I_{\eta_0}(a)=C_{\eta_0}\,\mathrm{Tr}\Big(\mathcal T\int_{\mathbb R_+^2}{A_2T_1A_1}\,h\,\nu(\mathrm d\mathbf k)\Big).
\end{equation*}

Finally, by definition of $T_1$ and $\mathrm F^{\eta_1,\eta_2}$,
\begin{equation*}
\begin{split}
I_{\eta_0}(a)=\frac{2\pi^2\,C_{\eta_0}}{\Gamma(2\eta_1)\Gamma(2\eta_2)}\int_{\mathbb R_+^4}&\mathcal V^{(\eta_0)}_{a,a}(k_0,k_0)\,e^{-\frac{\sigma^2}{2}\int_0^1k(\tau)^2\mathrm d\tau}\\
&\times{\Gamma(\eta_1\pm ik_0\pm ik_1)\Gamma(\eta_1\pm ik_2\pm ik_3)\Gamma(\eta_2\pm ik_1\pm ik_2)\Gamma(\eta_2\pm ik_3\pm ik_0)}\\
&\times\mathbb W(k_1,k_3;{\eta_1+ik_2,\eta_2+ik_0,\eta_2-ik_0,\eta_1-ik_2})\,\nu(\mathrm dk_0)\,\nu(\mathrm dk_1)\,\nu(\mathrm dk_2)\,\nu(\mathrm dk_3),
\end{split}
\end{equation*}
and we finish the proof by \cref{lemma_diagonal_K}.}
\end{proof}
\appendix
{
\section{The Neumann GFF on the annulus}\label{sec_app_GFF}
{Recall that $\mathbb A_\delta=(\mathbb R/\mathbb Z)\times[0,\pi\delta]$, with points $z=\tau+is$, and $\mathbb T_t:=(\mathbb R/\mathbb Z)\times\{t\}$.} Denote by $\lambda_{n,m}=\frac{n^2}{\delta^2}+4\pi^2m^2,n\in\mathbb N,m\in\mathbb Z$ the eigenvalues of the Laplacian on $\mathbb A_{\delta}$ {with Neumann boundary conditions. The normalized eigenfunctions are $\sqrt{\frac{1}{\pi\delta}}e^{2\pi im\tau}$ for $n=0$ and $\sqrt{\frac{2}{\pi\delta}}\cos(\frac{ns}{\delta})e^{2\pi im\tau}$ for $n\geq1$.} The GFF $X_\delta$ on $\mathbb A_{\delta}$ with Neumann boundary conditions on $\mathbb T_0$ and $\mathbb T_{\pi\delta}$ is {$X_\delta:=\sqrt{\frac{2}{\delta}} X^{(0)}+X^{>0}_{\delta}$}, with
\begin{equation}\label{eq_defn_X0_X>}
    \begin{split}
        &X^{(0)}(\tau):=\sum_{m\not=0}\frac{a_{0,m}}{\sqrt{\lambda_{0,m}}}e^{2\pi i m \tau},\\
        &X_\delta^{>0}(\tau+is):=\sqrt{\frac{4}\delta}\sum_{n>0,m\in\mathbb Z}\frac{a_{n,m}}{\sqrt{\lambda_{n,m}}}\cos(\frac{n s}{\delta})e^{2\pi i m \tau},
    \end{split}
\end{equation}
where for $m>0$ $a_{n,m}:=\frac{a_{n,m,1}+i a_{n,m,2}}{\sqrt{2}}$ and $a_{n,-m}:=\overline{a_{n,m}}$, with $a_{n,m,1},a_{n,m,2}$ i.i.d. standard Gaussian. For $m=0$, $a_{n,0}$ are i.i.d. real standard Gaussian.

\begin{lemma}\label{lem_GFF_cov}
The fields $X^{(0)}$ and $X^{>0}_\delta$ are independent centered Gaussian fields. {The covariance of $X^{(0)}$ is $\mathbb E[X^{(0)}(\tau)X^{(0)}(\tau')]=\frac{1}{12}-\frac{|\tau-\tau'|}{2}+\frac{(\tau-\tau')^2}{2}$ for $\tau,\tau'\in[0,1]$ (see \cref{eq_cov_centerBB}). For $z=\tau+is$ and $z'=\tau'+is'$ with $\tau,\tau'\in[0,1]$, the covariance of $X^{>0}_\delta$ is}
\begin{equation}\label{eq_defn_G}
    K_\delta(z,z')=\sum_{n\geq1}\frac{\cos\frac{n(s-s')}{\delta}+\cos\frac{n(s+s')}{\delta}}{n}\,\frac{e^{-\frac{n|\tau-\tau'|}{\delta}}+e^{-\frac{n(1-|\tau-\tau'|)}{\delta}}}{1-e^{-\frac n\delta}}.
\end{equation}
\end{lemma}
\begin{proof}
By definition \cref{eq_defn_X0_X>}, we have
\begin{equation*}
    \mathbb E[X^{(0)}(\tau)X^{(0)}(\tau')]=\sum_{m\neq0}\frac{e^{2\pi im(\tau-\tau')}}{4\pi^2m^2}.
\end{equation*}
One can check that the Fourier coefficients of $x\mapsto\frac1{12}-\frac x2+\frac{x^2}2$ on $[0,1]$ are $\frac1{4\pi^2m^2}$ for $m\neq0$ and $0$ for $m=0$. This proves \cref{eq_cov_centerBB}. In the same way,
\begin{equation*}
    \mathbb E[X^{>0}_\delta(z)X^{>0}_\delta(z')]=\frac4\delta\sum_{n\geq1}\cos\frac{ns}{\delta}\cos\frac{ns'}{\delta}\sum_{m\in\mathbb Z}\frac{e^{2\pi im(\tau-\tau')}}{\frac{n^2}{\delta^2}+4\pi^2m^2}.
\end{equation*}
For $a>0$ and $x\in[0,1]$, one can check by computing Fourier coefficients that
\begin{equation*}
    \sum_{m\in\mathbb Z}\frac{e^{2\pi imx}}{a^2+4\pi^2m^2}=\frac{e^{-ax}+e^{-a(1-x)}}{2a(1-e^{-a})}.
\end{equation*}
We apply it with $a=\frac n\delta$ and $x=|\tau-\tau'|$. Then using $2\cos\frac{ns}{\delta}\cos\frac{ns'}{\delta}=\cos\frac{n(s-s')}{\delta}+\cos\frac{n(s+s')}{\delta}$ gives \cref{eq_defn_G}.
\end{proof}

{For $w\in\mathbb C$, let $d(w):=\min_{k,j\in\mathbb Z}|w+k+2\pi i\delta j|$ be the distance from $w$ to the lattice $\mathbb Z+2\pi i\delta\mathbb Z$. }
\begin{lemma}\label{lem_Neumann_estimate}
Let $\delta\in(0,1]$ and let $z,z'$ be distinct points of $\mathbb A_\delta$.
\begin{enumerate}
    \item There is $C>0$, independent of $\delta,z,z'$, such that
    \begin{equation*}
        \Big|K_\delta(z,z')+\log\frac{\delta\wedge d(z-z')}{\delta}+\log\frac{\delta\wedge d(\bar z-z')}{\delta}\Big|\leq C.
    \end{equation*}
    \item For fixed $\tau\neq\tau'$, the function $\delta\mapsto\delta\,K_\delta(\tau,\tau')$ is increasing.
\end{enumerate}
\end{lemma}
\begin{proof}
For item 1, write a point of the doubled torus $\mathbb C/(\mathbb Z+2\pi i\delta\mathbb Z)$ as $w=u+iv$ with $|u|\leq\frac12$ and $|v|\leq\pi\delta$. For $w\neq0$, let
\begin{equation*}
    K_\delta^\#(w):=\sum_{n\geq1}\frac{\cos(nv/\delta)}{n}\,
    \frac{e^{-n|u|/\delta}+e^{-n(1-|u|)/\delta}}{1-e^{-n/\delta}}.
\end{equation*}
By \cref{eq_defn_G}, we have
\begin{equation}\label{eq_K_reflection}
    K_\delta(z,z')=K_\delta^\#(z-z')+K_\delta^\#(\bar z-z').
\end{equation}
We sum the terms $\frac1n e^{-n|u|/\delta}\cos(nv/\delta)$ to obtain
\begin{equation*}
    K_\delta^\#(w)=-\log\big|1-e^{(-|u|+iv)/\delta}\big|+R,\qquad
    |R|\leq\frac{2}{1-e^{-1/\delta}}\sum_{n\geq1}\frac{e^{-n/(2\delta)}}n\leq C,
\end{equation*}
where we used $1-|u|\geq\frac12$ and $\delta\leq1$. Since $e^{(-|u|+iv)/\delta}$ lies in the closed unit disk and $|v|\leq\pi\delta$, we have
\[
    \big|1-e^{(-|u|+iv)/\delta}\big|\asymp 1\wedge\frac{|u+iv|}{\delta}.
\]
It follows that
\begin{equation*}
    K_\delta^\#(w)=-\log\frac{\delta\wedge d(w)}{\delta}+O(1).
\end{equation*}
Applying this estimate to the two terms in \cref{eq_K_reflection} proves item 1.

For item 2, take $s=s'=0$ in \cref{eq_defn_G}. Each summand is positive, its numerator increases with $\delta$, and its denominator decreases. Hence $\delta K_\delta(\tau,\tau')$ is increasing in $\delta$.
\end{proof}
}

\section{Boundary three-point structure constant}\label{sec_bdy3pt}
{The minisuperspace limit of the boundary three-point function was computed by Apresyan and Sarkissian \cite[eq.~(27)]{apresyan2017minisuperspace}.}
Recall that $Q=\frac{\gamma}{2}+\frac{2}{\gamma}$. The boundary cosmological constant is usually reparametrized as
\begin{equation*}
    \mu_j=\sqrt{\frac{\mu}{\sin(\pi \gamma^2/4)}}\cos(\pi\gamma(\sigma_j-Q/2)),\ \  \ j=1,2,3.
\end{equation*}
For positive real $\mu_j$, the branch is chosen as
\begin{equation*}
    \sigma_j\in\left\{\begin{array}{cc}
        [\frac Q2,\frac Q2+\frac{1}{2\gamma}), &  0<\mu_j\leq\sqrt{\frac{\mu}{\sin(\pi \gamma^2/4)}},\\
         \frac Q2+i(0,\infty),& \mu_j>\sqrt{\frac{\mu}{\sin(\pi \gamma^2/4)}}.
    \end{array}\right.
\end{equation*}
We will mostly deal with $ \sigma_j\in [\frac Q2,\frac Q2+\frac{1}{2\gamma})$. Let the double gamma function $\Gamma_{\frac{\gamma}{2}}$ and double sine function $S_{\frac{\gamma}{2}}$ be as in \cite[eqs.~(A.3), (A.5)]{guillarmou2026bootstrapII}. Then (A.3) and (A.5) give, for $0<\Re z<Q$, 
\begin{equation}\label{eq_integral_S}
	\log S_{\frac{\gamma}{2}}(z)=\int_0^{\infty}\frac{\mathrm{d}t}{t}\left(\frac{\sinh((\frac{Q}{2}-z)t)}{2\sinh(\frac{\gamma t}{4})\sinh(\frac{t}{\gamma})}-\frac{Q-2z}{t}\right).
\end{equation}
Recall that $\widetilde{\mathrm{H}}^{\beta_1,\beta_2,\beta_3}_{\mu_1,\mu_2,\mu_3}$ is the boundary three-point structure constant with $\beta_1,\beta_2,\beta_3$ at $0,1,\infty$ and $\mu_1,\mu_2,\mu_3$ on $(-\infty,0),(0,1),(1,\infty)$ (see \cite[eq.~(5.5) and Appendix~A.4]{guillarmou2026bootstrapII}). Its formula was derived by Ponsot and Teschner \cite{ponsot2002boundary} and proved by Ang, Remy, Sun and Zhu \cite[Theorem~1.1]{ang2023derivation}.
The Ponsot–Teschner formula {(in the form \cite[eq.~(A.13)]{guillarmou2026bootstrapII}, where $l(x):=\frac{\Gamma(x)}{\Gamma(1-x)}$)} is
\begin{equation*}
\begin{split}
\widetilde{\mathrm{H}}^{\beta_1,\beta_2,\beta_3}_{\mu_{1},\mu_{2},\mu_{3}}=2\pi &\left(\pi\mu \left(\frac{\gamma}{2}\right)^{2-\gamma^2/2}l\left(\frac{\gamma^2}{4}\right)\right)^{\frac{2Q-\beta_1-\beta_2-\beta_3}{2\gamma}}\\
\times&\frac{\Gamma_{\frac{\gamma}{2}}\left(Q-\frac{\beta_2}{2}\pm\frac{Q-\beta_1}{2}\pm\frac{Q-\beta_3}{2}\right)}{\Gamma_{\frac{\gamma}{2}}(Q)\prod_j\Gamma_{\frac{\gamma}{2}}(Q-\beta_j)}\frac{1}{S_{\frac{\gamma}{2}}(\frac{\beta_3}{2}-\sigma_1+\frac{Q}{2}\pm(\frac{Q}{2}-\sigma_3))\,S_{\frac{\gamma}{2}}(\frac{\beta_1}{2}+\sigma_1-\frac{Q}{2}\pm(\frac{Q}{2}-\sigma_2))}\\
\times&\int_{\mathcal C}\frac{S_{\frac{\gamma}{2}}(\frac{Q-\beta_2}{2}+\sigma_3\pm(\frac{Q}{2}-\sigma_2)+r)S_{\frac{\gamma}{2}}(\frac{Q}{2}\pm \frac{Q-\beta_3}{2}+\sigma_3-\sigma_1+r)}{S_{\frac{\gamma}{2}}(\frac{3Q}{2}\pm \frac{Q-\beta_1}{2}-\frac{\beta_2}{2}+\sigma_3-\sigma_1+r)S_{\frac{\gamma}{2}}(2\sigma_3+r)S_{\frac{\gamma}{2}}(Q+r)}\,\frac{\mathrm{d} r}{i},
\end{split}
\end{equation*}
where the contour $\mathcal C$ goes from $-i\infty$ to $i\infty$ and separates the poles of the numerator double sines from the poles arising from zeros of the denominator double sines.

We first prove the asymptotics of the special functions.
\begin{lemma}\label{lem_specialFunction}
Uniformly for $z$ in compact subsets of $\mathbb C$, we have
    \begin{enumerate}
    \item \begin{equation}\label{eq_lemma_DbGamma1}
\lim_{\gamma\downarrow0}(\pi\gamma)^{z/2}\frac{\Gamma_{\frac{\gamma}{2}}(Q-\frac{\gamma}{2}z)}{\Gamma_{\frac{\gamma}{2}}(Q)}=1;
    \end{equation}
    \item \begin{equation}\label{eq_lemma_DbGamma2}
\lim_{\gamma\downarrow0}\frac{(\pi\gamma^2/2)^{z-\frac12}}{\sqrt{2\pi}S_{\frac{\gamma}{2}}(\frac\gamma2 z)}=\frac1{\Gamma(z)};
    \end{equation}
    \item \begin{equation}\label{eq_lemma_DbGamma3}
\lim_{\gamma\downarrow0}2^{\frac12-z}S_{\frac\gamma2}\left(\frac{1}{\gamma}+\frac{\gamma}{2}z\right)=1.
    \end{equation}
    \end{enumerate}
\end{lemma}
\begin{proof}
  Let us start with a small argument used later on. Suppose $K\subset \mathbb C$ is a compact and convex set, and let $z_0,z_0+1\in K\cap \mathbb R$. Suppose $f_\gamma$ is holomorphic near $K$, and as $\gamma\to0$: $f_{\gamma}''\to0$ uniformly on $K$; $f_{\gamma}(z_0)\to0$; $f_{\gamma}(z_0+1)-f_{\gamma}(z_0)\to0$. Then $f_{\gamma}\to0$ uniformly on $K$. One can see the statement is true by using the Taylor expansion with integral form of the error term.

   Next, we list some facts for special functions.
   \begin{itemize}
   \item \cite[eqs.~(A.5), (A.6)]{guillarmou2026bootstrapII} Definition: $ S_{\frac{\gamma}{2}}(z) =\frac{\Gamma_{\frac{\gamma}{2}}(z)}{\Gamma_{\frac{\gamma}{2}}(Q-z)}$ and $\frac{S_{\frac{\gamma}{2}}(z+\frac{\gamma}{2}) }{S_{\frac{\gamma}{2}}(z) }=2\sin(\frac{\gamma\pi}{2}z)$ meromorphic with $z\in\mathbb C$.
       \item \cite[eq.~(A.4)]{guillarmou2026bootstrapII}  For $z\in\mathbb C$, the shift identities for $\Gamma_{\frac{\gamma}{2}}$: 
\begin{equation}\label{eq_DbGamma_shift}
    \Gamma_{\frac{\gamma}{2}}(z+\frac{\gamma}{2})=\sqrt{2\pi} \left(\frac{\gamma}{2}\right)^{\frac{\gamma}{2}z-\frac{1}{2}}\frac{\Gamma_{\frac{\gamma}{2}}(z)}{\Gamma(\frac{\gamma}{2}z)},\ \ \Gamma_{\frac{\gamma}{2}}(z+\frac{2}{\gamma})=\sqrt{2\pi} \left(\frac{2}{\gamma}\right)^{\frac{2}{\gamma}z-\frac{1}{2}}\frac{\Gamma_{\frac{\gamma}{2}}(z)}{\Gamma(\frac{2}{\gamma}z)}.
\end{equation}
\item \cite[eq.~(A.3)]{guillarmou2026bootstrapII}  Differentiating twice the integral formula for $\log\Gamma_{\frac{\gamma}{2}}$, we get
\begin{equation*}
    \begin{split}
      (\log \Gamma_{\frac{\gamma}2})''(z)=\int_0^{\infty}\left(\frac{t e^{-zt}}{(1-e^{-\frac{\gamma}{2}t})(1-e^{-\frac{2}{\gamma}t})}-\frac{e^{-t}}{t}\right)\,\mathrm{d}t,\ \ \ \Re z>0.
    \end{split}
\end{equation*}
   \end{itemize}
\begin{enumerate}
    \item Denote by $R_{\frac\gamma2}(z):=(\pi\gamma)^{z/2}\frac{\Gamma_{\frac{\gamma}{2}}(Q-\frac{\gamma}{2}z)}{\Gamma_{\frac{\gamma}{2}}(Q)}$. Using the shift identity of $\Gamma_{\frac{\gamma}{2}}$, one has $R_{\frac\gamma2}(0)=R_{\frac\gamma2}(1)$. Moreover,
\begin{equation*}
    (\log R_{\frac\gamma2})''(z)=\frac{\gamma^2}{4}(\log \Gamma_{\frac{\gamma}{2}})''(Q-\frac{\gamma}{2}z).
\end{equation*}
Observe that $Q-\frac{\gamma}{2}\Re z$ is large when $\gamma$ small. Using $t^{-1}\leq(1-e^{-t})^{-1}\leq 1+t^{-1}$ for $t>0$, and Frullani's integral $\int_0^{\infty}(e^{-zt}-e^{-t})\frac{\mathrm{d}t}{t}=-\log z,\Re z>0$, we get $ (\log R_{\frac\gamma2})''(z)=O(\gamma^2|\log\gamma|)$ for $z\in K$.
\item By the definition of $S_{\frac{\gamma}{2}}$ and shift identities of $\Gamma_{\frac{\gamma}{2}}$, we have
\begin{equation*}
    S_{\frac{\gamma}{2}}(\frac{\gamma}{2}z)=\frac{(\pi\gamma^2/2)^{z-\frac12}}{\sqrt{2\pi}}\Gamma(z)\left(\frac{\gamma}{2}\right)^{-\frac{\gamma^2}{4}z}\Gamma\left(1+\frac{\gamma^2}{4}z\right)\frac{R_{\frac\gamma2}(-z)}{R_{\frac\gamma2}(z)}.
\end{equation*}
Then the convergence follows from item 1.
\item Define $F_{\frac\gamma2}(z):=2^{\frac12-z}S_{\frac\gamma2}\left(\frac{1}{\gamma}+\frac{\gamma}{2}z\right)$. Note that $F_{\frac\gamma2}(\frac12)=1$, and $F_{\frac\gamma2}(z+1)/F_{\frac\gamma2}(z)=\cos( \frac{\pi\gamma^2}{4}z)\to1$. Also by definition of $S_{\frac\gamma2}$ and integral formula of $\Gamma_{\frac{\gamma}2}$, we have
\begin{equation*}
    (\log S_{\frac{\gamma}2})''(z)=\int_0^{\infty}\frac{2t\,\sinh((Q-2z)t)}{\sinh(\frac{\gamma}{2}t)\sinh(\frac{2}{\gamma}t)}\,\mathrm{d}t,\ \ \ 0<\Re z<Q.
\end{equation*}
Then (by letting $s=\frac{2t}{\gamma}$)
\begin{equation*}
     (\log S_{\frac{\gamma}2})''\left(\frac{1}{\gamma}+\frac{\gamma}{2}z\right)=\frac{\gamma^2}{4}\int_0^{\infty}\frac{2s}{\sinh s}
    \frac{\sinh((1-2z)\frac{\gamma^2}{4}s)}{\sinh(\frac{\gamma^2}{4}s)}\,\mathrm{d}s,
\end{equation*}
where $\frac{\sinh((1-2z)\frac{\gamma^2}{4}s)}{\sinh(\frac{\gamma^2}{4}s)}$ is bounded by $Ce^{s/2}$ for $z\in K$ and $\gamma$ small. Thus the second derivative also converges to zero and we finish the proof.

\end{enumerate}
\end{proof}

\begin{prop}\label{lemma_H_asmptotic}
    Fix $\eta,\mu_1,\mu_2,\mu_3>0$ and let $\mu=(\pi\gamma^2)^{-1}$. Choose $0<d<\min(\eta,\frac12)$. For $R>0$, we have uniformly over $0\leq k_1,k_2\leq R$ that
    \begin{equation*}  
    \begin{split}
        \lim_{\gamma\downarrow0}&\left(\frac{\gamma}{2}\right)^{1-2\eta-2i(k_1-k_2)}\,\widetilde{\mathrm{H}}^{Q+i\gamma k_{1},\gamma\eta,Q-i\gamma k_{2}}_{\mu_{1},\mu_{2},\mu_{3}}\\
        &=\frac{\Gamma(-ik_1+\mu_1+\mu_2+\frac12)}{\Gamma(-2ik_1)\Gamma(2ik_2)\Gamma(-ik_2+\mu_1+\mu_3+\frac12)}\int_{d+i\mathbb R}\frac{\Gamma(w\pm ik_2)\Gamma(\eta-w\pm ik_1)\Gamma(\frac12+\mu_1+\mu_3-w)}{\Gamma(\frac12+\eta+\mu_1+\mu_2-w)}\,\frac{\mathrm{d} w}{2\pi i}.
    \end{split}
    \end{equation*}
\end{prop}
\begin{proof}
Let us handle $\widetilde{\mathrm{H}}$ part by part. First,
\begin{equation*}
   P_1:= \left(\pi\mu \left(\frac{\gamma}{2}\right)^{2-\gamma^2/2}l\left(\frac{\gamma^2}{4}\right)\right)^{\frac{i\gamma(k_2-k_1)-\gamma\eta}{2\gamma}}=\gamma^{\eta+i(k_1-k_2)}(1+o(1)).
\end{equation*}
Using \cref{eq_lemma_DbGamma1,eq_lemma_DbGamma2}, we have
\begin{equation*}
    \frac{\Gamma_{\frac{\gamma}{2}}(\frac{\gamma}{2}z)}{\Gamma_{\frac{\gamma}{2}}(Q)}=(2\pi)^{\frac z2-1}\left(\frac{\gamma}{2}\right)^{\frac{3z}2-1}\Gamma(z)(1+o(1)).
\end{equation*}
Therefore, using \cref{eq_lemma_DbGamma1} and the asymptotic above,
\begin{equation*}
   P_2:= \frac{\Gamma_{\frac{\gamma}{2}}\left(Q-\frac{\gamma\eta}{2}\pm\frac{i\gamma k_1}{2}\pm\frac{i\gamma k_2}{2}\right)}{\Gamma_{\frac{\gamma}{2}}(Q)\Gamma_{\frac{\gamma}{2}}(-i\gamma k_1 )\Gamma_{\frac{\gamma}{2}}(Q-\gamma\eta)\Gamma_{\frac{\gamma}{2}}(i\gamma k_2 )}=\frac{(\pi\gamma)^{2-\eta+i(k_1-k_2)}(\frac\gamma2)^{2i(k_1-k_2)}}{\Gamma(-2ik_1)\Gamma(2ik_2)}(1+o(1)).
\end{equation*}
From now on we need to deal with $\sigma_j$. For fixed $\mu_j$, 
\begin{equation}\label{eq_asymp_sigma}
    \sigma_j=\frac Q2+\frac{1}{2\gamma}-\frac{\gamma}{2}\mu_j+O(\gamma^5).
\end{equation}
\begin{equation*}
\begin{split}
    P_3&:=\frac{1}{S_{\frac{\gamma}{2}}(\frac{Q}{2}-\frac{i\gamma k_{2}}{2}-\sigma_1+\frac{Q}{2}\pm(\frac{Q}{2}-\sigma_3))\,S_{\frac{\gamma}{2}}(\frac{Q}{2}+\frac{i\gamma k_{1}}{2}+\sigma_1-\frac{Q}{2}\pm(\frac{Q}{2}-\sigma_2))}\\
    &=\frac{S_{\frac{\gamma}{2}}(\frac{\gamma}{2}(-ik_1+\mu_1+\mu_2+\frac12))(1+o(1))}{S_{\frac{\gamma}{2}}(\frac{\gamma}{2}(-ik_2+\mu_1+\mu_3+\frac12))S_{\frac{\gamma}{2}}(\frac1\gamma+\frac{\gamma}{2}(-ik_2+\mu_1-\mu_3+\frac12))S_{\frac{\gamma}{2}}(\frac{1}{\gamma}+\frac{\gamma}{2}(ik_1+\mu_2-\mu_1+\frac12))}\\
    &=\left(\frac{\pi\gamma^2}4\right)^{\mu_2-\mu_3}(\pi\gamma^2)^{i(k_2-k_1)}\frac{\Gamma(-ik_1+\mu_1+\mu_2+\frac12)}{\Gamma(-ik_2+\mu_1+\mu_3+\frac12)}(1+o(1)),
\end{split}
\end{equation*}
where we use $S_{\frac{\gamma}{2}}(z) S_{\frac{\gamma}{2}}(Q-z)=1 $ and \cref{eq_asymp_sigma} for the second equality and \cref{eq_lemma_DbGamma2,eq_lemma_DbGamma3} in \cref{lem_specialFunction} for the third one.

Next, let us study the contour integral
\begin{equation*}
    I:=\int_{\mathcal C}\frac{S_{\frac{\gamma}{2}}(\frac{Q-\gamma\eta}{2}+\sigma_3\pm(\frac{Q}{2}-\sigma_2)+r)S_{\frac{\gamma}{2}}(\frac{Q}{2}\pm \frac{i\gamma k_2}{2}+\sigma_3-\sigma_1+r)}{S_{\frac{\gamma}{2}}(\frac{3Q}{2}\pm \frac{i\gamma k_1}{2}-\frac{\gamma\eta}{2}+\sigma_3-\sigma_1+r)S_{\frac{\gamma}{2}}(2\sigma_3+r)S_{\frac{\gamma}{2}}(Q+r)}\, \frac{\mathrm{d}r}{i}.
\end{equation*}
First let us study the contour $\mathcal C$. Specifically, consider sets of poles $\mathcal P^-$ and $\mathcal P^+$ (check \cite[Section~2.1]{ang2023derivation} for example)
\begin{equation*}
\begin{split}
     &\mathcal P^{-}:=\bigg\{\xi-n\frac{\gamma}{2}-m\frac{2}{\gamma}\bigg|n,m\in\mathbb N,\xi\in\{\frac{\gamma\eta}2-\sigma_2-\sigma_3,\frac{\gamma\eta}2-Q+\sigma_2-\sigma_3,\\
     &\qquad\qquad-\frac{Q}{2}+\frac{i\gamma k_2}{2}-\sigma_3+\sigma_1,-\frac{Q}{2}-\frac{i\gamma k_2}{2}-\sigma_3+\sigma_1\}\bigg\},\\
     &\mathcal P^{+}:=\bigg\{\xi+n\frac{\gamma}{2}+m\frac{2}{\gamma}\bigg|n,m\in\mathbb N,\xi\in\{-\frac Q2-\frac{i\gamma k_1}{2}+\frac{\gamma\eta}{2}-\sigma_3+\sigma_1,\\
     &\qquad\qquad-\frac{Q}{2}+\frac{i\gamma k_1}{2}+\frac{\gamma\eta}{2}-\sigma_3+\sigma_1,-2\sigma_3+Q,0\}\bigg\}
\end{split}
\end{equation*}
We take the contour $\mathcal C=-\frac{Q}{2}+\sigma_1-\sigma_3+\frac{\gamma}{2}(d+i\mathbb R)$, with $0<d<\min(\eta,\frac12)$ when $\gamma$ is small. One can check that this contour separates $\mathcal P^{-}$ from $\mathcal P^{+}$, as required in the Ponsot--Teschner formula. Now let $\frac{\gamma}{2}m_j:=\frac Q2+\frac1{2\gamma}-\sigma_j$. By the change of variable $r=-\frac{Q}{2}+\sigma_1-\sigma_3+\frac{\gamma}{2}w$ in $I$, we have
\begin{equation*}
\begin{split}
    I&=\frac{\gamma}{2}\int_{d+i\mathbb R}\frac{S_{\frac{\gamma}{2}}(-\frac{\gamma\eta}{2}+\sigma_1\pm(\frac{Q}{2}-\sigma_2)+\frac{\gamma}{2}w)S_{\frac{\gamma}{2}}(\frac{\gamma}{2}w\pm \frac{i\gamma k_2}{2})}{S_{\frac{\gamma}{2}}(Q\pm \frac{i\gamma k_1}{2}-\frac{\gamma\eta}{2}+\frac{\gamma}{2}w)S_{\frac{\gamma}{2}}(-\frac{Q}{2}+\sigma_1+\sigma_3+\frac{\gamma}{2}w)S_{\frac{\gamma}{2}}(\frac{Q}{2}+\sigma_1-\sigma_3+\frac{\gamma}{2}w)}\, \frac{\mathrm{d}w}{i}\\
    &=\frac{\gamma}{2}\int_{d+i\mathbb R}\frac{S_{\frac{\gamma}{2}}(\frac1\gamma+\frac{\gamma}{2}(m_2-m_1+w-\eta+\frac12))}{S_{\frac{\gamma}{2}}(\frac1\gamma+\frac\gamma2(\frac12+m_3-m_1+w))}\\
    &\qquad\times\frac{S_{\frac{\gamma}{2}}(\frac{\gamma}{2}(w\pm ik_2))S_{\frac{\gamma}{2}}(\frac{\gamma}{2}(\eta-w\pm ik_1))S_{\frac{\gamma}{2}}(\frac{\gamma}{2}(\frac12+m_1+m_3-w))}{S_{\frac\gamma2}(\frac\gamma2(m_1+m_2+\eta-w+\frac12))}\, \frac{\mathrm{d}w}{i},
\end{split}
\end{equation*}
Write
\begin{equation*}
    P_4(w;m_j):=\frac{\Gamma(w\pm ik_2)\Gamma(\eta-w\pm ik_1)\Gamma(\frac12+m_1+m_3-w)}{\Gamma(\frac12+\eta+m_1+m_2-w)}
\end{equation*}
and
\begin{equation*}
    P_5(w):=\frac{F_{\gamma,2}(m_2-m_1+w-\eta+\frac12)F_{\gamma,1}(w\pm ik_2)F_{\gamma,1}(\eta-w\pm ik_1)F_{\gamma,1}(\frac12+m_1+m_3-w)}{F_{\gamma,2}(\frac12+m_3-m_1+w)F_{\gamma,1}(m_1+m_2+\eta-w+\frac12)},
\end{equation*}
where
\begin{equation*}
F_{\gamma,1}(z):=\frac{\sqrt{2\pi}\,S_{\frac{\gamma}{2}}(\frac\gamma2 z)}{(\pi\gamma^2/2)^{z-\frac12}\Gamma(z)},\ \ \ F_{\gamma,2}(z):=2^{\frac12-z}S_{\frac\gamma2}\left(\frac{1}{\gamma}+\frac{\gamma}{2}z\right).
\end{equation*}

By \cref{lem_specialFunction}, it is clear that $F_{\gamma,1}\to1$ locally uniformly on $\Re z>0$ and $F_{\gamma,2}\to1$ locally uniformly on $\mathbb C$. By the definitions of $F_{\gamma,1}$ and $F_{\gamma,2}$, we have
\begin{equation*}
    I=\frac{(\pi\gamma^2/4)^{\eta+m_3-m_2}}{\pi^3\gamma^3}\int_{d+i\mathbb R} P_4(w;m_j)P_5(w)\,\frac{\mathrm{d} w}{2\pi i}{.}
\end{equation*}
We have the locally uniform convergences in $w,k_1,k_2$ of $P_4(w;m_j)$ to $P_4(w;\mu_j)$ since $m_j\to\mu_j$ and of $P_5(w)\to1$ because of \cref{lem_specialFunction}.

To bound $P_5$, we need the following estimate.
\begin{lemma}\label{lemma_in_H_estimateF}
    Let $K_1\subset(0,\infty)$ and $K_2\subset\mathbb R$ be compact intervals. There are $C,\gamma_0>0$ such that for $0<\gamma<\gamma_0$ and all $t\in\mathbb R$,
    \begin{equation*}
        |\log |F_{\gamma,1}(z+it)||\leq C(1+\gamma^2|t|),\ \ z\in K_1;\ \ \ |\log |F_{\gamma,2}(z+it)||\leq C(1+\gamma^2|t|),\ \ z\in K_2.
    \end{equation*}
\end{lemma}
\begin{proof}
    Let $\theta_1(u):=e^{-2u/\gamma^2}$ and $\theta_2(u):=1$. Then (using \cref{eq_integral_S} and \cite[eq.~5.9.12]{DLMF})
    \begin{equation}\label{eq_lem_in_H_temp1}
        \partial_z \log|F_{\gamma,j}(z+it)|-\partial_z \log F_{\gamma,j}(z)=\int_0^{\infty}(1-\cos tu)\,\theta_j(u)\frac{\cosh((z-\frac12)u)}{2\sinh(\frac u2)\sinh(\frac {2u}{\gamma^2})}\,\mathrm{d}u.
    \end{equation}
 Choose $M\geq\sup_{z\in K_1\cup K_2}|z-\frac12|$. For $u>0$, use $\cosh((z-\frac12)u)\leq e^{Mu}$, $\frac{1}{2\sinh(\frac u2)}\leq\frac1u$, and $\frac{1}{\sinh(\frac {2u}{\gamma^2})}\leq(2+\frac{\gamma^2}{2u})e^{-\frac{2u}{\gamma^2}}$. When $M\leq \frac{1}{\gamma^2}$, these give
    \begin{equation}\label{eq_lem_in_H_temp2}
        \frac{\cosh((z-\frac12)u)}{2\sinh(\frac u2)\sinh(\frac {2u}{\gamma^2})}\leq \frac{2\gamma^2}{u^2}.
    \end{equation}
    Also observe that for $t\in\mathbb R$, $|F_{\gamma,j}(\frac12+it)|=1$. Indeed, for $F_{\gamma,2}$, use $S_{\frac{\gamma}{2}}(\frac{Q}{2}+it)S_{\frac{\gamma}{2}}(\frac{Q}{2}-it)=1$, and $\overline{S_{\frac{\gamma}{2}}(z)}=S_{\frac{\gamma}{2}}(\bar z)$ (from \cref{eq_integral_S}); for $F_{\gamma,1}$, use $|\Gamma(\frac12+it)|^2=\frac{\pi}{\cosh(\pi t)}$ (\cite[eq.~5.4.4]{DLMF}), $S_{\frac{\gamma}{2}}(\frac{\gamma}{4}+it)S_{\frac{\gamma}{2}}(Q-\frac{\gamma}{4}-it)=1$, $S_{\frac{\gamma}{2}}(z+\frac2\gamma)=2\sin(\frac{2\pi z}{\gamma})S_{\frac{\gamma}2}(z)$ (\cite[eq.~(A.6)]{guillarmou2026bootstrapII}), and $\overline{S_{\frac{\gamma}{2}}(z)}=S_{\frac{\gamma}{2}}(\bar z)$.

Hence
\begin{equation*}
        \log\frac{|F_{\gamma,j}(z+it)|}{F_{\gamma,j}(z)}=\int_{\frac12}^z\partial_w\log\frac{|F_{\gamma,j}(w+it)|}{F_{\gamma,j}(w)}\,\mathrm{d}w.
    \end{equation*}
    Together with \cref{eq_lem_in_H_temp1,eq_lem_in_H_temp2}, also the fact that $F_{\gamma,j}\to1$ locally uniformly, we can bound $ |\log |F_{\gamma,j}(z+it)||$ with $|\log F_{\gamma,j}(z)|+|z-\frac12|C\gamma^2|t|$. This proves the lemma.
\end{proof}
Finally, according to \cref{lemma_in_H_estimateF}, there exists some $C>0$ such that for $t\in\mathbb R$,
\begin{equation*}
    |P_5(d+it)|\leq C e^{C\gamma^2(|t|+|k_1|+|k_2|)}.
\end{equation*}
For $P_4(w;m_j)$, \cref{eq_stirling} gives $|P_4(d+it;m_j)|\leq C (1+|t|)^{\eta+m_3-m_2-2} e^{-2\pi |t|}$. Altogether, we have the desired locally uniform in $k_1,k_2$ convergence
\begin{equation*}
    I=\frac{(\pi\gamma^2/4)^{\eta+\mu_3-\mu_2}}{\pi^3\gamma^3}\left(\int_{d+i\mathbb R} P_4(w;\mu_j)\,\frac{\mathrm{d} w}{2\pi i}+o(1)\right).
\end{equation*}
Multiplying $2\pi P_1$, $P_2$, $P_3$ and $I$, the powers of $\pi$ cancel, and the powers of $\gamma$ give $(\frac{\gamma}{2})^{2\eta-1+2i(k_1-k_2)}$. This completes the proof.
\end{proof}
\section{Properties of the kernel \texorpdfstring{$\mathcal V$}{V}}
{Recall from \cref{eq_defn_V} that, for $\eta>0$, $u,v\geq0$ and $0<d<\min(\eta,\frac12)$,
\begin{equation*}
  \mathcal V^{(\eta)}_{u,v}(k,k')=\frac{|\Gamma(u+\frac12+ik)|}{|\Gamma(v+\frac12+ik')|}\int_{d+i\mathbb R}\frac{\Gamma(w\pm ik')\Gamma(\eta-w\pm ik)\Gamma(\frac12+v-w)}{\Gamma(\frac12+\eta+u-w)}\,\frac{\mathrm{d} w}{2\pi i}.
\end{equation*}} The definition of hypergeometric function ${}_{p}F_q$ can be found in \cite[eq.~16.2.1]{DLMF}, for example.
By Stirling's formula (\cite[eq.~5.11.9]{DLMF}), we have
    \begin{equation}\label{eq_stirling}
        |\Gamma(a+it)|\asymp (1+|t|)^{a-\frac{1}{2}}e^{-\pi |t|/2},\quad a>0,\ t\in\mathbb R,
    \end{equation}
uniformly for $a$ in compact subsets of $(0,\infty)$.
\begin{lemma}\label{lemma_contour2K}
{Fix $\eta>0$, $u,v\geq0$ and $k,k'\in\mathbb R$. Then
    \begin{equation}\label{eq_V_via_K}
    \begin{split}
        \mathcal V^{(\eta)}_{u,v}(k,k')=&\frac{|\Gamma(u+\frac12+ik)|}{|\Gamma(v+\frac12+ik')|}\frac{\Gamma(\eta\pm ik\pm ik')}{\Gamma(2\eta)}\\
        &\times\frac{\Gamma(\frac12+v+ik')}{\Gamma(\frac12+u+ik'+\eta)}\, {}_3F_2\left(
\begin{matrix}
\eta+i(k'+k),\quad
\eta+i(k'-k),\quad
\eta+u-v
\\
2\eta,\quad
\frac12+u+ik'+\eta
\end{matrix}
;1
\right).
    \end{split}
    \end{equation}}
\end{lemma}
\begin{proof}
    {Fix $0<d<\min(\eta,\frac12)$. By \cref{eq_defn_V}, it suffices to show
    \begin{equation}\label{eq_lemma_contour2K_goal}
        \frac{\Gamma(2\eta)}{\Gamma(\eta\pm ik\pm ik')}\int_{d+i\mathbb R}\frac{\Gamma(w\pm ik')\Gamma(\eta-w\pm ik)\Gamma(\frac12+v-w)}{\Gamma(\frac12+\eta+u-w)}\,\frac{\mathrm{d} w}{2\pi i}=\frac{\Gamma(\frac12+v+ik')}{\Gamma(\frac12+u+ik'+\eta)}\,{}_3F_2(\cdots;1),
    \end{equation}
    with the ${}_3F_2$ of \cref{eq_V_via_K}.}
    Recall Gauss's summation formula \cite[eq.~15.4.20]{DLMF}, 
    \begin{equation*}
        _2F_1(a,b;c;1)=\frac{\Gamma(c)\Gamma(c-a-b)}{\Gamma(c-a)\Gamma(c-b)}, \ \ \ \Re(c-a-b)>0.
    \end{equation*}
    Then by the definition of $_2F_1$, we have
   \begin{equation}\label{eq_lem_contour2K_temp1}
         \frac{\Gamma(c-a-b)}{\Gamma(c-b)}=\frac{\Gamma(c-a)}{\Gamma(c)}\sum_{n\geq0}\frac{(a)_n(b)_n}{(c)_n\, n!}.
     \end{equation}
Now set
    \begin{equation*}
        a:=\eta+{u-v},\ \ \ b:= w+ik',\ \ \ c:=\frac12+\eta+{u}+ik'.
    \end{equation*}
     On the contour (the left-hand side of \cref{eq_lemma_contour2K_goal}), we have $\Re(c-a-b)=\Re(\frac12+{v}-w)>0$. Put \cref{eq_lem_contour2K_temp1} back into the contour integral and use $\Gamma(b)\,(b)_n=\Gamma(b+n)$ (\cite[eq.~5.2.5]{DLMF}). On the other hand, for fixed $n$, by Barnes' beta integral \cite[eq.~5.13.3]{DLMF}, we have
     \begin{equation}\label{eq_lem_contour2K_temp2}
         \int_{d+i\mathbb R}\Gamma\left(w+ik'+n\right)\Gamma\left(w-ik'\right)\Gamma\left(\eta-w\pm ik\right)\,\frac{\mathrm{d} w}{2\pi i}=\frac{\Gamma(\eta\pm ik\pm ik')}{\Gamma(2\eta)}\frac{(\eta+i(k'+k))_n\,(\eta+i(k'-k))_n}{(2\eta)_n}.
     \end{equation}
     When summing over $n\geq0$, the right-hand side above together with \cref{eq_lem_contour2K_temp1} gives the right-hand side of \cref{eq_lemma_contour2K_goal}. It remains to justify exchanging the sum over $n$ and the contour integral.

Suppose $w=d+it,t\in\mathbb R$. Then $|\Gamma(w+ik'+n)|\leq \Gamma(d+n)$ (\cite[eq.~5.6.6]{DLMF}), and by Stirling's formula (\cite[eq.~5.11.9]{DLMF}) as $t\to\infty$
\begin{equation*}
	|\Gamma\left(w-ik'\right)\Gamma\left(\eta-w\pm ik\right)|=O\big(|t|^{2\eta-\frac32-d}e^{-3\pi|t|/2}\big)
\end{equation*}
is integrable. Thus 
   \begin{equation*}
       \int_{d+i\mathbb R}\left|\frac{(a)_n\,\Gamma\left(w+ik'+n\right)\Gamma\left(w-ik'\right)\Gamma\left(\eta-w\pm ik\right)}{|(c)_n|\, n!}\right|\,|\mathrm{d}w|=O(n^{a-\Re c+d-1})\leq O(n^{-\frac32+d}),
   \end{equation*}
where we used \cite[eq.~5.11.12]{DLMF}. Since the above term is summable in $n$, we can use Fubini's theorem to exchange the sum and integral.

For $a\in-\mathbb N$, the bound holds trivially, since $(a)_{n}=0$ for $n>-a$. Thus we finish the proof.
\end{proof}
\begin{lemma}\label{lemma_K_reflection}
    For {$\eta>0$, $u,v\geq0$} and $k,k'\in\mathbb R$,
    \begin{equation*}
        {\mathcal V^{(\eta)}_{u,v}(k,k')=\mathcal V^{(\eta)}_{v,u}(k',k).}
    \end{equation*}
\end{lemma}
\begin{proof}
    Use Thomae's transformation \cite[eq.~16.4.11]{DLMF} in the form
    \begin{equation}\label{eq_reflection_V_temp1}
        {}_3F_2\left(
\begin{matrix}
A,B,
C
\\
D,
E
\end{matrix}
;1
\right)=\frac{\Gamma(E)\Gamma(E+D-A-B-C)}{\Gamma(E-A)\Gamma(E+D-B-C)}{}_3F_2\left(
\begin{matrix}
A,D-B,
D-C
\\
D,
E+D-B-C
\end{matrix}
;1
\right).
    \end{equation}
    The formula is valid when
    \begin{equation*}
        \Re(E-A),\Re(E+D-A-B-C)>0.
    \end{equation*}
    Choose
    \begin{equation*}
        A=\eta+i(k'+k),\quad B=\eta+i(k'-k),\quad C=\eta+{u-v},\quad D=2\eta,\quad E=\eta+{u+\tfrac12}+ik',
    \end{equation*}
    {so that $E-A=u+\frac12-ik$, $E+D-B-C=\eta+v+\frac12+ik$ and $E+D-A-B-C=v+\frac12-ik'$. Then the ${}_3F_2$ on the right-hand side of \cref{eq_reflection_V_temp1} is the one of \cref{eq_V_via_K} for $\mathcal V^{(\eta)}_{v,u}(k',k)$ since $u,v$ and $k,k'$ have switched position. We get the claim by putting \cref{eq_reflection_V_temp1} into \cref{eq_V_via_K}.}
\end{proof}
The Wilson function is defined as
\begin{equation}\label{eq_defn_Wilson_func}
\begin{split}
	\mathbb W(x,y;A,B,C,D):=&\frac{\Gamma(D-A)}{\Gamma(A+B)\Gamma(A+C)\Gamma(D\pm iy)\Gamma(\tilde{D}\pm ix)}\,{}_4F_3\left(
\begin{matrix}
A\pm iy,\quad \tilde{A}\pm ix
\\
A+B,\quad A+C,\quad 1+A-D
\end{matrix}
;1
\right)\\
+&\frac{\Gamma(A-D)}{\Gamma(D+B)\Gamma(D+C)\Gamma(A\pm iy)\Gamma(\tilde{A}\pm ix)}\,{}_4F_3\left(
\begin{matrix}
D\pm iy,\quad \tilde{D}\pm ix
\\
D+B,\quad D+C,\quad 1+D-A
\end{matrix}
;1
\right),
\end{split}
\end{equation}
where $\tilde{A}=\frac{A+B+C-D}{2}$ and $\tilde{D}=\frac{D+B+C-A}{2}$. 

Next we define the crossing kernel
\begin{equation}\label{eq_defn_F}
	\mathrm{F}^{\eta,\tilde\eta}(k,k';k_1,k_3):=\frac{k'\sinh(2\pi k')}{\pi^2}\,\Gamma\left(\tilde\eta\pm ik_1\pm ik'\right)\,\Gamma\left(\eta\pm ik'\pm ik_3\right)\mathbb W(k_1,k_3;\eta+ik',\tilde\eta+ik,\tilde\eta-ik,\eta-ik').
\end{equation}

\begin{lemma}\label{lemma_contour2W}
    Let $\eta,\tilde{\eta}>0$, let $k,k',k_1,k_3\in\mathbb R$, and let $0<d<\min(\eta,\tilde{\eta})$. Then the kernel
    \begin{equation}\label{eq_lemma_contour2Wilson_goal}
  \mathrm{F}^{\eta,\tilde\eta}(k,k';k_1,k_3)= \frac{k'\sinh(2\pi k')}{\pi^2}\int_{-d+i\mathbb R}\frac{\Gamma(\tilde{\eta}+z\pm ik_1)\Gamma({\eta}+z\pm ik_3)\Gamma(-z\pm ik')}{\Gamma(\eta+\tilde{\eta}+z\pm ik)}\,\frac{\mathrm{d}z}{2\pi i}
\end{equation}
where the integral converges absolutely. Consequently, there exist $C,M>0$ depending on $\eta,\tilde\eta$ only such that
\begin{equation*}
	 |\mathrm{F}^{\eta,\tilde\eta}(k,k';k_1,k_3)|\leq C(1+|k|+|k'|+|k_1|+|k_3|)^M e^{\pi|k|}e^{2\pi|k'|}.
\end{equation*}
\end{lemma}
\begin{proof}
    For $z\in-d+i\mathbb R$, the six numerator Gammas have positive real parts. Then, by \cref{eq_stirling}, the integral converges absolutely. It does not depend on $d$, since moving the contour within $0<d<\min(\eta,\tilde{\eta})$ crosses no poles.

  From now on, assume $k'\not=0$. Only $\Gamma(-z\pm ik')$ has simple poles when $\Re z>-d$, specifically at $z=\pm ik'+\mathbb N$. Consider the contour 
  \begin{equation*}
      \mathcal C_r^{N,T}:=[-d+iT,N+iT]\cup[N+iT,N-iT]\cup [N-iT,-d-iT],\quad N-\frac{1}{2}\in\mathbb N.
  \end{equation*}
  Then $[-d-iT,-d+iT]\cup \mathcal C_r^{N,T}$ becomes a rectangle. By the reflection formula of Gamma function (\cite[eq.~5.5.3]{DLMF}), the integrand becomes
  \begin{equation*}
      \frac{\Gamma(\tilde{\eta}+z\pm ik_1)\Gamma({\eta}+z\pm ik_3)\Gamma(-z\pm ik')}{\Gamma(\eta+\tilde{\eta}+z\pm ik)}=\frac{\pi^2\,\Gamma(\tilde{\eta}+z\pm ik_1)\Gamma({\eta}+z\pm ik_3)}{\sin(\pi(-z\pm ik'))\Gamma(1+z\pm ik')\Gamma(\eta+\tilde{\eta}+z\pm ik)}{.}
  \end{equation*}
By \cite[eq.~5.11.12]{DLMF}, the Gamma quotient behaves like $O((1+|z|)^{-2})$ in $\Re z\geq0$. For the horizontal segments of $\mathcal C_r^{N,T}$, the sine products grow like $e^{2\pi T}$ and thus the integral on the horizontal segments vanish as $T\to\infty$. For the $[N+iT,N-iT]$ part, we have $|\sin\pi(N+it)|^2\geq \sin^2\pi N+\sinh^2\pi t\geq1$ since we choose $N$ as a half-integer. Together with the contribution from the Gamma quotient, the integral on $[N+iT,N-iT]$ is bounded by $\int_\mathbb R\frac{C\,\mathrm{d}y}{N^2+y^2}\to0$ when $N\to\infty$. Therefore, by the residue theorem, the integral in \cref{eq_lemma_contour2Wilson_goal} equals
  \begin{equation*}
      -\sum_{\epsilon=\pm1}\sum_{j\geq0}\mathrm{Res}_{z=\epsilon ik'+j}\left(\frac{\Gamma(\tilde{\eta}+z\pm ik_1)\Gamma({\eta}+z\pm ik_3)\Gamma(-z\pm ik')}{\Gamma(\eta+\tilde{\eta}+z\pm ik)}\right).
  \end{equation*}
  Because $-\mathrm{Res}_{z=ik'+j}\Gamma(-z+ ik')=(-1)^j/j!$ (\cite[\S 5.2(i)]{DLMF}), $\Gamma(-ik'-j-ik')=\Gamma(-2ik')(-1)^j/(1+2ik')_j$ and $\Gamma(w+j)=\Gamma(w)\,  (w)_j$ (\cite[eq.~5.2.5]{DLMF}), 
  \begin{equation}   \label{eq_contour2W_temp1}
  \begin{split}
    -&\sum_{j\geq0}\mathrm{Res}_{z=ik'+j}\left(\frac{\Gamma(\tilde{\eta}+z\pm ik_1)\Gamma({\eta}+z\pm ik_3)\Gamma(-z\pm ik')}{\Gamma(\eta+\tilde{\eta}+z\pm ik)}\right)\\
      =&\frac{\Gamma(-2ik')\Gamma(\tilde{\eta}+ik'\pm ik_1)\Gamma({\eta}+ik'\pm ik_3)}{\Gamma(\eta+\tilde{\eta}+ik'\pm ik)}\sum_{j\geq0}\frac{(\tilde{\eta}+ik'\pm ik_1)_j\,({\eta}+ik'\pm ik_3)_j}{(\eta+\tilde{\eta}+ik'\pm ik)_j\,(1+2ik')_j\, j!}.
  \end{split}
  \end{equation}
  The right-hand side above is a ${}_4F_3$ and has excess $1$ (\cite[eq.~16.2.2]{DLMF}) so it converges absolutely \cite[\S 16.2(iii)]{DLMF}. Let
  \begin{equation*}
     (x,y;A,B,C,D):= (k_1,k_3;\eta+ik',\tilde\eta+ik,\tilde\eta-ik,\eta-ik'),
  \end{equation*}
  then $\tilde{A}=\tilde{\eta}+ik'$ and $\tilde{D}=\tilde{\eta}-ik'$. And
  \begin{equation*}
      A+B=\eta+\tilde{\eta}+i(k'+k),\quad A+C=\eta+\tilde{\eta}+i(k'-k),\quad 1+A-D=1+2ik',\quad D-A= -2ik'.
  \end{equation*}
One can check that \cref{eq_contour2W_temp1} is $\Gamma(\tilde\eta\pm ik_1\pm ik')\,\Gamma(\eta\pm ik'\pm ik_3)$ times the first line of \cref{eq_defn_Wilson_func}. After similar analysis when $\epsilon=-1$, we get the expression of \cref{eq_lemma_contour2Wilson_goal}. Then $k'=0$ is obtained by continuity.

Finally, the bound on $\mathrm{F}$ follows by applying \cref{eq_stirling} to each Gamma factor in \cref{eq_lemma_contour2Wilson_goal}.
\end{proof}
\begin{lemma}\label{lemma_diagonal_K}
{Fix $\eta\in(0,\frac12]$ and a function $h$ on $\mathbb R_+$ with $\int_0^\infty(1+k)^2|h(k)|\,\mathrm dk<\infty$. Then there is a unique continuous function $G_\eta$ on $(0,\infty)$ such that for every $a>0$,
\begin{equation*}
    \int_0^\infty\mathcal V^{(\eta)}_{a,a}(k,k)\,h(k)\,2k\sinh(2\pi k)\,\mathrm{d}k=\int_0^\infty e^{-a\ell}\,G_\eta(\ell)\,\mathrm d\ell,
\end{equation*}
where both integrals converge absolutely. Moreover, for every $\ell>0$,
\begin{equation*}
    \lim_{\eta\downarrow0}G_\eta(\ell)=\frac{\pi}{\sinh(\ell/2)}\int_0^\infty\cos(k\ell)\,h(k)\,\mathrm dk.
\end{equation*}}
\end{lemma}
\begin{proof}
    By {\cref{eq_V_via_K} and $\Gamma(\eta\pm ik\pm ik)=\Gamma(\eta)^2|\Gamma(\eta+2ik)|^2$},
    \begin{equation*}
       {\mathcal V^{(\eta)}_{a,a}(k,k)=\frac{\Gamma(\eta)^2|\Gamma(\eta+2ik)|^2}{\Gamma(2\eta)}}  \frac{\Gamma(a+\frac12+ik)}{\Gamma(a+\frac12+ik+\eta)}{}_3F_2(\eta+2ik,\eta,\eta;2\eta,a+\frac12+ik+\eta;1).
    \end{equation*}
    Using Euler's integral (\cite[eq.~16.5.2]{DLMF}), we write ${}_3F_2$ as a Beta integral of ${}_2F_1$ and
    \begin{equation*}
       \mathcal V^{(\eta)}_{a,a}(k,k)=\frac{\Gamma(\eta)|\Gamma(\eta+2ik)|^2}{\Gamma(2\eta)}   \int_0^1 x^{\eta-1} (1-x)^{a+ik-\frac12}\,{}_2F_1(\eta,\eta+2ik;2\eta;x)\,\mathrm{d}x.
    \end{equation*}
    {After the change of variable $x=1-e^{-\ell}$, we get $\mathcal V^{(\eta)}_{a,a}(k,k)\,2k\sinh(2\pi k)=\int_0^\infty e^{-a\ell}g_\eta(k,\ell)\,\mathrm d\ell$, where
    \begin{equation*}
        g_\eta(k,\ell):=\frac{\Gamma(\eta)|\Gamma(\eta+2ik)|^2}{\Gamma(2\eta)}\,2k\sinh(2\pi k)\,e^{-(\frac12+ik)\ell}(1-e^{-\ell})^{\eta-1}\,{}_2F_1(\eta,\eta+2ik;2\eta;1-e^{-\ell}).
    \end{equation*}

    Next we bound $g_\eta$. By Euler's integral \cite[eq.~15.6.1]{DLMF},
    \begin{equation*}
        {}_2F_1(\eta,\eta+2ik;2\eta;x)=\frac{\Gamma(2\eta)}{\Gamma(\eta)^2}\int_0^1t^{\eta-1}(1-t)^{\eta-1}(1-xt)^{-\eta-2ik}\,\mathrm dt.
    \end{equation*}
Since $|(1-xt)^{-\eta-2ik}|\leq(1-x)^{-\eta}$ for $0<x<1$, we get $|{}_2F_1(\eta,\eta+2ik;2\eta;1-e^{-\ell})|\leq e^{\eta\ell}$. Also $|\Gamma(\eta+2ik)|^2=|\Gamma(1+\eta+2ik)|^2/(\eta^2+4k^2)$ and $\sinh(2\pi k)\leq2\pi ke^{2\pi k}$, so by \cref{eq_stirling}, uniformly for $\eta\in(0,\frac12]$,
    \begin{equation*}
        |\Gamma(\eta+2ik)|^2\,2k\sinh(2\pi k)\leq\pi e^{2\pi k}|\Gamma(1+\eta+2ik)|^2\leq C(1+k)^2.
    \end{equation*}
    Together with $\frac{\Gamma(\eta)}{\Gamma(2\eta)}\leq C$ and $\eta\leq\frac12$, this gives
    \begin{equation*}
        |g_\eta(k,\ell)|\leq C(1+k)^2(1-e^{-\ell})^{\eta-1}.
    \end{equation*}
    Hence by Fubini's theorem the identity in the statement holds with
    \begin{equation*}
        G_\eta(\ell):=\int_0^\infty g_\eta(k,\ell)\,h(k)\,\mathrm dk.
    \end{equation*}
     It is unique by the uniqueness of the Laplace transform of continuous functions (Lerch's theorem).

    Finally, let $\eta\downarrow0$. For $n\geq1$, $\frac{(\eta)_n}{(2\eta)_n}\to\frac12$, and the series of ${}_2F_1$ is dominated by $\sum_n(1+2k)_nx^n/n!$ for $x=1-e^{-\ell}<1$, so by binomial expansion,
    \begin{equation*}
        {}_2F_1(\eta,\eta+2ik;2\eta;1-e^{-\ell})\to1+\frac12\sum_{n\geq1}\frac{(2ik)_n}{n!}(1-e^{-\ell})^n=\frac12\left(1+e^{2ik\ell}\right).
    \end{equation*}
    Since moreover $\frac{\Gamma(\eta)}{\Gamma(2\eta)}\to2$ and $|\Gamma(2ik)|^2\,2k\sinh(2\pi k)=\pi$ \cite[eq.~5.4.3]{DLMF}, we get for every $k>0$ that $g_\eta(k,\ell)\to\frac{\pi\cos(k\ell)}{\sinh(\ell/2)}$. The bound on $g_\eta$ and dominated convergence in $k$ give the limit of $G_\eta(\ell)$.}
\end{proof}
We recall two standard notions. Let $\nu$ be a measure on a set, and for each $\mathbf k$ in this set let $X(\mathbf k)$ be a bounded operator on a Hilbert space $\mathcal H$. The family $X$ is weakly measurable if $\mathbf k\mapsto\langle x,X(\mathbf k)y\rangle$ is measurable for all $x,y\in\mathcal H$. If moreover $\int\|X(\mathbf k)\|\,\nu(\mathrm d\mathbf k)<\infty$, its weak integral is the bounded operator $\int X(\mathbf k)\,\nu(\mathrm d\mathbf k)$ defined by
\begin{equation*}
\Big\langle x,\Big(\int X(\mathbf k)\,\nu(\mathrm d\mathbf k)\Big)y\Big\rangle:=\int\langle x,X(\mathbf k)y\rangle\,\nu(\mathrm d\mathbf k),\qquad x,y\in\mathcal H.
\end{equation*}
It exists by the Riesz representation theorem.
\begin{lemma}\label{lemma_kernel_norm_trace}
Consider $\mathcal H=L^2(\mathbb R_+,\nu)$ with $\nu(\mathrm{d}k):={2}k\sinh(2\pi k)\,\mathrm{d}k$. {A function of $k$ inside a product of operators means the multiplication by it.}
\begin{enumerate}
    \item {Let $m\geq1$. For $\mathbf k=(k_1,\dots,k_m)\in\mathbb R_+^m$ and $j=1,\dots,m$, let $A_j(\mathbf k)$ be the multiplication on $\mathcal H$ by a positive function of $k\in\mathbb R_+$, depending measurably on the parameter $\mathbf k$, with $\sup_{\mathbf k}\|A_j(\mathbf k)\|<\infty$. Let
\begin{equation*}
A_{j,n}(\mathbf k):=A_j^{1/2}\,\Pi_{j,n}\,A_j^{1/2},\quad n\in\mathbb N,
\end{equation*}
where $\Pi_{j,n}(\mathbf k)$ is an orthogonal projection, and $\Pi_{j,n}\to1$ strongly as $n\to\infty$. Take $T_1(\mathbf k),\dots,T_{m-1}(\mathbf k)$ to be multiplications on $\mathcal H$ by functions of $k$, and $h$ a function on $\mathbb R_+^m$, such that
\begin{equation*}
\int_{\mathbb R_+^m}|h(\mathbf k)|\prod_{j=1}^{m-1}\big\|A_{j+1}^{1/2}T_jA_j^{1/2}\big\|\,\nu(\mathrm d\mathbf k)<\infty,\qquad \nu(\mathrm d\mathbf k):=\nu(\mathrm dk_1)\cdots\nu(\mathrm dk_m).
\end{equation*}
Assume also that $h$ is measurable, and that $\Pi_{j,n}$ and $A_{j+1}^{1/2}T_jA_j^{1/2}$ are weakly measurable. In \cref{eq_trace_limit_goal}, each $A_{j+1}^{1/2}T_jA_j^{1/2}$ is grouped as one operator, and the integrals are weak.
Then for every trace class operator $\mathcal T$ on $\mathcal H$,
\begin{equation}\label{eq_trace_limit_goal}
\begin{split}
&\lim_{n_1,\dots,n_m\to\infty}\mathrm{Tr}\Big(\mathcal T\int_{\mathbb R_+^m}{A_{m,n_m}T_{m-1}\cdots A_{2,n_2}T_1A_{1,n_1}}\,h(\mathbf k)\,\nu(\mathrm d\mathbf k)\Big)\\
&=\mathrm{Tr}\Big(\mathcal T\int_{\mathbb R_+^m}{A_mT_{m-1}\cdots A_2T_1A_1}\,h(\mathbf k)\,\nu(\mathrm d\mathbf k)\Big).
\end{split}
\end{equation}
}
\item {Fix $\eta>0$ and $u,v\geq0$, and let $h_1,h_2$ be functions on $\mathbb R_+$ with $|h_1(k)|,|h_2(k)|\leq Ce^{-ck^2}$ for some $C,c>0$. Then the operator
\begin{equation*}
    \mathcal B(k,k'):=h_1(k)\,\mathcal V_{u,v}^{(\eta)}(k,k')\,h_2(k')
\end{equation*}
is trace class, and
\begin{equation*}
    \mathrm{Tr}\,\mathcal B=\int_0^\infty\mathcal B(k,k)\,\nu(\mathrm dk).
\end{equation*}}
\item {Fix $\eta>0$, $a\geq0$ and $k'\geq0$, and let $A$ be the multiplication by $\frac{2\pi^2\,\Gamma(\eta\pm ik\pm ik')}{\Gamma(2\eta)}$. Then $\|A\|\leq2\pi^2\Gamma(\eta)^4/\Gamma(2\eta)$, and the operator with kernel
\begin{equation*}
\sum_{j=0}^n\frac{(2\eta)_j}{j!}\,\mathcal V^{(\eta)}_{a,a+\eta+j}(k,k')\,\mathcal V^{(\eta)}_{a+\eta+j,a}(k',k'')
\end{equation*}
equals $A^{1/2}\Pi_nA^{1/2}$, where $\Pi_n$ is an orthogonal projection of rank $n+1$, and $\Pi_n\to1$ strongly as $n\to\infty$.}
\end{enumerate}
\end{lemma}
\begin{proof}
\begin{enumerate}
    \item {Fix $\mathbf k$, and let $C(\mathbf k):=\big(\sup_{\mathbf k'}\|A_1(\mathbf k')\|\,\|A_m(\mathbf k')\|\big)^{1/2}\prod_{j=1}^{m-1}\|A_{j+1}^{1/2}T_jA_j^{1/2}\|$. By the definition of $A_{j,n_j}$,
    \begin{equation}\label{eq_ATTA_rank_cutoff}
        A_{m,n_m}T_{m-1}\cdots T_1A_{1,n_1}=A_m^{1/2}\,\Pi_{m,n_m}\big(A_m^{1/2}T_{m-1}A_{m-1}^{1/2}\big)\Pi_{m-1,n_{m-1}}\cdots\big(A_2^{1/2}T_1A_1^{1/2}\big)\Pi_{1,n_1}\,A_1^{1/2},
    \end{equation}
which has operator norm at most $C(\mathbf k)$. Similarly $A_mT_{m-1}\cdots T_1A_1$ has operator norm at most $C(\mathbf k)$. Hence the assumption gives $\int C(\mathbf k)|h(\mathbf k)|\,\nu(\mathrm{d} \mathbf k)<\infty$. Since $\mathcal T$ is trace class, by Fubini's theorem, we can exchange the trace with the integral on both sides of \cref{eq_trace_limit_goal} before we take the limit. 
   
  As $n_1,\dots,n_m\to\infty$, the operator in \cref{eq_ATTA_rank_cutoff} converges strongly to $A_mT_{m-1}\cdots T_1A_1$, since $\Pi_{j,n_j}\to1$ strongly and $\|\Pi_{j,n_j}\|\leq1$. Its operator norm stays at most $C(\mathbf k)$. Since $\mathcal T$ is trace class, the traces against $\mathcal T$ converge for each $\mathbf k$, and they are bounded by $C(\mathbf k)\mathrm{Tr}|\mathcal T|$. By assumption, $C(\mathbf k)|h(\mathbf k)|$ is integrable. So \cref{eq_trace_limit_goal} follows from the dominated convergence theorem in $\mathbf k$.}
    \item {Fix $0<d<\min(\eta,\frac12)$. By \cref{eq_defn_V},
\begin{equation}\label{eq_integral_B_temp}
    \mathcal B(k,k')=\int_{d+i\mathbb R}\frac{\Gamma(\frac12+v-w)}{\Gamma(\frac12+\eta+u-w)}\,\chi_w(k)\,\tilde\chi_w(k')\,\frac{\mathrm dw}{2\pi i},
\end{equation}
where
\begin{equation*}
    \chi_w(k):=h_1(k)|\Gamma(u+\tfrac12+ik)|\,\Gamma(\eta-w\pm ik),\qquad\tilde\chi_w(k'):=h_2(k')\frac{\Gamma(w\pm ik')}{|\Gamma(v+\frac12+ik')|}.
\end{equation*}
For each $w$, the operator with kernel $\chi_w(k)\tilde\chi_w(k')$ has rank one and trace norm $\|\chi_w\|\,\|\tilde\chi_w\|$. Its trace is $\int_0^\infty\chi_w\tilde\chi_w\,\mathrm d\nu$, which is bounded by $\|\chi_w\|\,\|\tilde\chi_w\|$. So it suffices to show that
\begin{equation}\label{eq_lem_kernel_trace_temp1}
    \int_{d+i\mathbb R}\Big|\frac{\Gamma(\frac12+v-w)}{\Gamma(\frac12+\eta+u-w)}\Big|\,\|\chi_w\|\,\|\tilde\chi_w\|\,|\mathrm dw|<\infty.
\end{equation}
Indeed, then the integral \cref{eq_integral_B_temp} converges in trace norm, and by Fubini's theorem, its kernel is $\mathcal B(k,k')$ and we have the formula for $\mathrm{Tr}\,\mathcal B$.

Now let us show \cref{eq_lem_kernel_trace_temp1}. Write $w=d+it$. By \cref{eq_stirling}, $|\Gamma(\eta-w\pm ik)|$ and $|\Gamma(w\pm ik)|$ are at most $C(1+|t|)^M(1+k)^Me^{-\pi|t|}$. The ratio $\Gamma(\frac12+v-w)/\Gamma(\frac12+\eta+u-w)$ is at most $C(1+|t|)^M$. The remaining factors in $\chi_w$ and $\tilde\chi_w$, together with $\nu(\mathrm dk)$, are at most $Ce^{Ck}\,\mathrm dk$. Since $|h_1(k)|,|h_2(k)|\leq Ce^{-ck^2}$, this gives
\begin{equation*}
    \|\chi_w\|\,\|\tilde\chi_w\|\leq C(1+|t|)^Me^{-2\pi|t|},
\end{equation*}
which proves \cref{eq_lem_kernel_trace_temp1}. This finishes the proof of item 2.}
    \item {The bound on $\|A\|$ follows from $|\Gamma(x+iy)|\leq \Gamma(x)$ for $x>0$, $y\in\mathbb R$.} By \cref{eq_K2S,eq_K2S_reflection}, we know that $\mathcal V_{u,v}^{(\eta)}(k,k')=\mathcal V_{v,u}^{(\eta)}(k',k)$, and
    \begin{equation*}
        \mathcal V_{a,a+\eta+j}^{(\eta)}(k,k')=\frac{|\Gamma(a+\frac12+ik)|}{|\Gamma(a+\eta+j+\frac12+ik')|}\frac{\Gamma(\eta\pm ik\pm ik')}{\Gamma(2\eta+j)} S_j(k),
    \end{equation*}
    where $  S_j(k):=\mathcal S_j(k^2;\eta+ik',\eta-ik',a+\frac12)$ is the continuous dual Hahn polynomial. By \cite[eq.~(9.3.2)]{KLS10},
    \begin{equation*}
    \begin{split}
          &\int_0^{\infty}  S_j(k)  S_l(k)\left|\Gamma\left(a+\frac12+ik\right)\right|^2\Gamma\left(\eta\pm ik\pm ik'\right)\,\nu(\mathrm{d}k)\\
          =&{2\pi^2} j!\Gamma(2\eta+j)\left|\Gamma\left(a+\eta+j+\frac12+ik'\right)\right|^2\textbf{1}_{j=l}.
    \end{split}
    \end{equation*}
    In other words, the functions
    \begin{equation*}
e_j(k;k'):=\frac{\left|\Gamma\left(a+\frac12+ik\right)\right|\sqrt{\Gamma\left(\eta\pm ik\pm ik'\right)}}{{\sqrt2\,\pi}\sqrt{j!\Gamma(2\eta+j)}\left|\Gamma\left(a+\eta+j+\frac12+ik'\right)\right|}  S_j(k)
    \end{equation*}
    are orthonormal in $\mathcal H$. {They are also complete: $S_j$ is a polynomial in $k^2$ of degree $j$, and polynomials in $k^2$ are dense in $L^2(\mathbb R_+,\rho)$, where $\rho(\mathrm dk):=|\Gamma(a+\frac12+ik)|^2\Gamma(\eta\pm ik\pm ik')\,\nu(\mathrm dk)$, since $\rho$ has an exponential moment.} Consequently, {since $\frac{(2\eta)_j}{j!}\frac{2\pi^2j!}{\Gamma(2\eta+j)}=\frac{2\pi^2}{\Gamma(2\eta)}$, the kernel in the claim equals
    \begin{equation*}
        \Big(\frac{2\pi^2\,\Gamma(\eta\pm ik\pm ik')}{\Gamma(2\eta)}\Big)^{\frac12}\sum_{j=0}^ne_j(k;k')\,e_j(k'';k')\Big(\frac{2\pi^2\,\Gamma(\eta\pm ik''\pm ik')}{\Gamma(2\eta)}\Big)^{\frac12},
    \end{equation*}
    which is $A^{1/2}\Pi_nA^{1/2}$ with $\Pi_n$ the orthogonal projection onto the span of $e_0(\cdot;k'),\dots,e_n(\cdot;k')$. By completeness, $\Pi_n\to1$ strongly.}
\end{enumerate}

\end{proof}
\bibliographystyle{amsplain}
\bibliography{LCFT2VO}
\end{document}